\documentclass[11pt]{article}
\usepackage[T1]{fontenc}
\usepackage{textcomp}
\usepackage[utf8]{inputenc}
\usepackage[a4paper]{geometry}
\usepackage{color}
\usepackage{units}
\usepackage{mathtools}
\usepackage{enumitem}
\usepackage{amsmath}
\usepackage{amsthm}
\usepackage{amssymb}
\usepackage[authoryear,round,authoryear]{natbib}
\usepackage{microtype}
\usepackage[bookmarks=false,
 breaklinks=false,pdfborder={0 0 0},pdfborderstyle={},backref=section,colorlinks=true]
 {hyperref}
\hypersetup{pdftitle={A direct approach to transferring Poincare inequalities from diffusions to Markov chains},
 pdfsubject={Applications to Metropolis and Markov chains with a local minorisation},
 linkcolor=blue!50!green,citecolor=blue!50!red,urlcolor=blue!50!black}

\makeatletter
\newcommand{\lyxaddress}[1]{
	\par {\raggedright #1
	\vspace{1.4em}
	\noindent\par}
}
\theoremstyle{plain}
\newtheorem{thm}{\protect\theoremname}
\theoremstyle{definition}
\newtheorem{example}[thm]{\protect\examplename}
\theoremstyle{remark}
\newtheorem{rem}[thm]{\protect\remarkname}
\theoremstyle{plain}
\newtheorem{lem}[thm]{\protect\lemmaname}
\theoremstyle{plain}
\newtheorem{cor}[thm]{\protect\corollaryname}
\theoremstyle{plain}
\newtheorem{prop}[thm]{\protect\propositionname}

\usepackage{enumitem}
\usepackage{xcolor}
\usepackage{xfrac}
\usepackage{graphicx}
\newlist{statementassumptions}{enumerate}{1}
\newlist{statementconclusions}{enumerate}{1}
\setlist[statementassumptions]{label=(\roman*),ref=\roman*,leftmargin=2.5em,
  topsep=3pt,itemsep=4pt,parsep=0pt,partopsep=0pt}
\setlist[statementconclusions]{label=(\alph*),ref=\alph*,leftmargin=2em,
  topsep=3pt,itemsep=4pt,parsep=0pt,partopsep=0pt}

\theoremstyle{remark}
\DeclareMathOperator{\Var}{Var}
\DeclareMathOperator{\Cov}{Cov}
\DeclareMathOperator{\gap}{gap}
\DeclareMathOperator{\osc}{osc}
\newcommand{\R}{\mathbb R}
\newcommand{\cE}{\mathcal E}
\newcommand{\cQ}{\mathcal Q}
\newcommand{\cD}{\mathcal D}
\newcommand{\dd}{\mathrm d}
\newcommand{\ind}{\mathbf 1}
\newcommand{\Bb}{B_b(\R^d)}

\makeatother

\providecommand{\corollaryname}{Corollary}
\providecommand{\examplename}{Example}
\providecommand{\lemmaname}{Lemma}
\providecommand{\propositionname}{Proposition}
\providecommand{\remarkname}{Remark}
\providecommand{\theoremname}{Theorem}

\begin{document}
\title{A direct approach to transferring\\
 Poincaré inequalities\\
 from diffusions to Markov chains\\[0.5em] {\large\textit{Applications
to Metropolis and Markov chains}}\\
{\large\textit{ with a local minorisation}}}
\author{Christophe Andrieu and Sam Power}
\maketitle

\lyxaddress{University of Bristol, Bristol, U.K.}

\nocite{Muck72,KW21,BL97,BGL,DMPS,LC,RW,ALPWweak,ALPWlyapunov,ALPWtheory,ALPW,HL25,GM1991,RGG,ZBK,GDK,LT,DPM,DSC93,LM10,DLM11,GM11,RRuniform,JRheavy,Livingstone,SD,DD,KNdikin,SVdikin,KVdikin,Huguet} 
\begin{abstract}
For a probability distribution $\pi$, we develop a direct method
for transferring strong and weak Poincaré inequalities from the $\pi$-invariant
overdamped Langevin diffusion to a $\pi$-invariant Markov kernel
$P$, with explicit constants. The method resolves the incompatibility
preventing a direct comparison of Dirichlet forms by introducing a
smoothing kernel $S$ and the decomposition $f=Sf+(f-Sf)$ of functions.
The diffusion inequality is applied to $Sf$, a Fisher-information
bound on $S$ controls its gradient, while a domination condition
of the form $S\leq D\cdot P$ ensures control of the approximation
error. For random walk Metropolis algorithms, we obtain explicit bounds
that recover established parameter scalings under common assumptions
and extend their scope to additional classes of targets. We also treat
reversible Markov chains that locally dominate a ball random walk,
with an application to a Gibbs sampler whose increments vanish near
a cusp, for which we establish sharpness of the resulting bounds.
We compare our estimates with existing results and examine the quantitative
losses incurred by approaches based on isoperimetry and conductance.

\newpage{}
\end{abstract}
\tableofcontents{}

\newpage{}

\section{Introduction}\label{sec:introduction}

Let $\pi$ be a probability measure on $\big(\R^{d},\mathcal{B}(\R^{d})\big)$,
for some integer $d\geq1$, and let $P$ be a Markov transition kernel
with invariant measure $\pi$, that is $\pi P=\pi$. In this contribution
we are interested in understanding how a Poincaré inequality for the
Langevin diffusion associated with $\pi$ can be used to establish
a Poincaré inequality for $P$, weak or strong. This work is motivated
by the scenario where $P$ is a random walk Metropolis kernel or dominates
a random-walk, in a sense to be made precise, but the ideas developed
here apply beyond these scenarios.

The link between Metropolis and the Langevin diffusion has long been
identified, with diffusion limits for small-step random-coordinate
chains \citep{GM1991,KikuchiYoshidaMaekawaWatanabe1991} and for high-dimensional
product-target Metropolis chains \citep{RGG,ZBK}. Diffusion limits
alone however do not supply a Poincaré inequality for $P$ at a fixed
proposal scale. More recently, isoperimetric methods have been shown
to provide another connection between diffusion and Markov chain functional
inequalities, establishing informative lower bounds on the spectral
gap of Metropolis. Indeed, the geometric isoperimetric profile is
linked, through the coarea formula and Cheeger-type inequalities,
to the gradient energy of the associated diffusion~\citep{BGL,DPM}.
Under additional geometric assumptions, diffusion functional inequalities
can conversely yield isoperimetric bounds, which may then be transferred
to Markov chains as in \citet{ALPW,GDK,LT}. Our approach transfers
the diffusion Poincaré inequality directly through a smoothing operator,
avoiding the intermediate construction of an isoperimetric or conductance
profile. In the applications we consider, the proposed approach proves
competitive, recovering known scaling results in certain settings
while extending them to a broader class of scenarios. 

The organisation of the manuscript is given at the end of Subsection~\ref{subsec:smoothing-idea},
but we start with an overview of the main ideas developed in the manuscript.
Notation not introduced in the text, including the definition of function
spaces and conventions, is given in Subsection~\ref{subsec:notation}.

\subsection{The transfer problem}\label{subsec:transfer-problem}

We would like to establish the Markov chain Poincaré inequality 
\begin{equation}
\Var_{\pi}(f)\leq C\cE_{P}(f),\qquad f\in L^{2}(\pi)\,,\label{eq:chain-strong}
\end{equation}
where $C>0$ and the Dirichlet form is defined in operator form by
\begin{equation}
\cE_{P}(f):=\langle f,({\rm Id}-P)f\rangle_{L^{2}(\pi)}\,,\qquad f\in L^{2}(\pi)\,.\label{eq:markov-energy}
\end{equation}
Here $Pf(x)=\int f(y)P(x,\dd y)$, and ${\rm Id}$ is the identity
operator. 

Such an inequality is useful for estimating rates of convergence to
equilibrium \citep{Fill1991,ALPWlyapunov}. For reversible kernels
with nonnegative spectrum, including lazy kernels, the constant $C$
controls geometric convergence in $L^{2}(\pi)$ and hence convergence
in total variation from initial distributions with square-integrable
densities relative to $\pi$; see \citet[Chapter~22]{DMPS}. Our starting
point is the diffusion Poincaré inequality 
\begin{equation}
\Var_{\pi}(h)\leq C_{{\rm P}}\int|\nabla h|^{2}\,\dd\pi,\qquad h\in H^{1}(\pi),\label{eq:reference-strong}
\end{equation}
where $C_{{\rm P}}>0$. We seek to deduce \eqref{eq:chain-strong}
from \eqref{eq:reference-strong}, with $C$ expressed explicitly
in terms of $C_{{\rm P}}$ and quantitative properties of $P$. 

The same question can be asked when the reference diffusion satisfies
only a weak Poincaré inequality. For a finite nonincreasing function
$\beta:(0,\infty)\to[0,\infty)$, this takes the form 
\begin{equation}
\Var_{\pi}(h)\leq\beta(r)\int|\nabla h|^{2}\,\dd\pi+r\osc_{\pi}(h)^{2},\qquad h\in H^{1}(\pi)\cap L^{\infty}(\pi),\quad r>0.\label{eq:reference-weak}
\end{equation}
We then seek an explicit finite nonincreasing profile $\beta_{P}:(0,\infty)\to[0,\infty)$
for which 
\[
\Var_{\pi}(f)\leq\beta_{P}(t)\cE_{P}(f)+t\osc_{\pi}(f)^{2},\qquad f\in L^{\infty}(\pi),\quad t>0.
\]
The passage from weak Poincaré inequalities to subgeometric convergence
bounds is treated in the classical work \citet{RW} and, for Markov
chains, in the more recent work of \citet{ALPWweak,ALPWtheory}. Here
we focus on establishing the functional inequalities and refer the
reader to these works and references for their consequences for convergence.

Theorem~\ref{thm:transfer} is the main result of this manuscript
and gives both the strong and the weak diffusion-to-chain transfers,
under the same hypotheses. We now briefly discuss the idea behind
our approach.

\subsection{Why a direct comparison fails}\label{subsec:direct-comparison}

We focus here on the strong transfer, the same conclusions apply to
the weak scenario. A tempting route from \eqref{eq:reference-strong}
to \eqref{eq:chain-strong} could be a direct comparison of the type
$\cD(f)\leq C\cE_{P}(f)$ for all $f\in H^{1}(\pi)$, where $\cD(f):=\int|\nabla f|^{2}\,\dd\pi$
is the diffusion Dirichlet form defined in Subsection~\ref{subsec:notation}.
This cannot hold in general.
\begin{example}[Direct comparison is impossible]
\label{ex:oscillatory-functions} Take $\pi$ to be the standard
Gaussian law on $\R^{d}$, with density $\varphi_{d}(x)$. Write $\varphi=\varphi_{1}$
for the one-dimensional standard normal density. Let $P$ be any $\pi$-invariant
Markov kernel, and for any $n\in\mathbb{N}$ set 
\[
f_{n}(x):=\sin(nx_{1})\,.
\]
These functions belong to $C^{\infty}(\R^{d})\cap H^{1}(\pi)\cap L^{\infty}(\pi)$
and standard Fourier analysis shows that
\begin{equation}
\pi(f_{n})=0,\qquad\Var_{\pi}(f_{n})=\frac{1-e^{-2n^{2}}}{2},\qquad\cD(f_{n})=\frac{n^{2}}{2}(1+e^{-2n^{2}})\,,\label{eq:sine-example}
\end{equation}
while for any $P$,
\[
\cE_{P}(f_{n})\leq2\Var_{\pi}(f_{n})=1-e^{-2n^{2}}\leq1\,.
\]
Therefore there cannot be a $C>0$ such that $\cD(f)\leq C\cE_{P}(f)$
for all $f\in H^{1}(\pi)$. 
\end{example}

The main observation of this paper is that, while a direct comparison
is generally unavailable, a decomposition of the functions of interest
into a smooth component and a residual enables the diffusion inequality
to be applied to the smooth part, with the residual remaining amenable
to control.

\subsection{How smoothing transfers the inequality}\label{subsec:smoothing-idea}

The aim of this subsection is to introduce informally the main ideas
behind our approach, in the strong scenario for simplicity. A rigorous
treatment is given in Theorem~\ref{thm:transfer}. 

Choose a Markov averaging kernel $S\colon\R^{d}\times\mathcal{B}(\R^{d})\rightarrow[0,1]$
with corresponding integral operator $S\colon\Bb\rightarrow\Bb$ such
that $Sf(x)=\int f(y)S(x,\dd y)$ for $f\in\Bb$. We do not assume
that the kernel $S$ leaves $\pi$ invariant. For $f\in C_{c}^{\infty}(\R^{d})$
consider the decomposition $f=Sf+(f-Sf)$; our strategy is then to
apply the Poincaré inequality \eqref{eq:reference-strong} to the
smoothed function $Sf$ of $f$, assuming this to be possible for
the moment, and hence control its variance. The covariance representation
of $\nabla Sf$, together with a uniform bound on the directional
score variances, yields the second inequality below by Cauchy--Schwarz,
\[
\Var_{\pi}(Sf)\leq C_{{\rm P}}\int|\nabla Sf|^{2}\,\dd\pi\leq JC_{{\rm P}}\int\Var_{S(x,\cdot)}(f)\pi(\dd x)\,.
\]
It is not difficult to show that the triangle inequality combined
with this inequality yields,
\begin{align*}
\Var_{\pi}(f) & \leq\left(\sqrt{\Var_{\pi}(Sf)}+\|f-Sf\|_{L^{2}(\pi)}\right)^{2}\\
 & \leq2\left\{ \Var_{\pi}(Sf)+\|f-Sf\|_{L^{2}(\pi)}^{2}\right\} \\
 & \leq2\left\{ JC_{{\rm P}}\int\Var_{S(x,\cdot)}(f)\pi(\dd x)+\|f-Sf\|_{L^{2}(\pi)}^{2}\right\} \\
 & \leq2(1+JC_{{\rm P}})\left\{ \int\Var_{S(x,\cdot)}(f)\pi(\dd x)+\|f-Sf\|_{L^{2}(\pi)}^{2}\right\} \,.
\end{align*}
Simple manipulations establish
\[
\int\Var_{S(x,\cdot)}(f)\pi(\dd x)+\|f-Sf\|_{L^{2}(\pi)}^{2}=\int\pi(\dd x)\int(f(y)-f(x))^{2}S(x,\dd y)=:2\cQ_{\pi,S}(f)\,.
\]
The quadratic-form $\cQ_{\pi,S}(f)$ is similar to the polarised expression
for the Dirichlet form $\mathcal{E}_{P}(f)$, but we retain separate
notation as $S$ is not assumed to preserve $\pi$, and $\cQ_{\pi,S}(f)$
differs from $\langle f,({\rm Id}-S)f\rangle_{L^{2}(\pi)}$ in general.
Now we remark that dominance $\cQ_{\pi,S}(f)\leq D\cdot\cE_{P}(f)$
for $f\in C_{c}^{\infty}(\R^{d})$, with $D>0$, establishes the desired
Poincaré inequality for the Markov chain $P$ with $C=4D(1+JC_{\mathrm{P}})$;
density of $C_{c}^{\infty}(\R^{d})$ in $L^{2}(\pi)$ will complete
the argument. The quadratic form dominance is implied by the pointwise
dominance i.e. for $D\geq1$ and any $(x,A)\in\R^{d}\times\mathcal{B}(\R^{d})$,
$P(x,A)\geq D^{-1}S(x,A)$. For $D>1$ this leads to the decomposition
interpretation $P=D^{-1}S+(1-D^{-1})R$, with $R$ a Markov remainder;
for $D=1$, $S=P$. However, while off diagonal pointwise domination
is sufficient for quadratic form ordering, the preceding mixture representation
requires full kernel domination. In other words the smoothness not
present in an arbitrary $f\in L^{2}(\pi)$ may be obtained from a
smooth component of $P$. Remark that domination off diagonal is sufficient.

Theorem~\ref{thm:transfer}, in Section~\ref{sec:transfer}, provides
a rigorous treatment of these ideas, both in the strong and weak setup,
together with a factor two improvement of the constants thanks to
a standard device. Section~\ref{sec:weak-differentiation} provides
standard arguments useful for establishing $\nabla Sf(x)=\Cov_{S(x,\cdot)}(f,s_{x})$
for a score function $s_{x}$, essential to establishing the Cramér--Rao
information-inequality. Section~\ref{met:sec:metropolis} is our
application to the Metropolis algorithm. In the scenario where the
gradient of the log-density of $\pi$ is uniformly bounded, quantitative
Poincaré inequalities can rapidly be established (Subsection~\ref{met:sec:simple}).
The unbounded case requires additional technical developments, most
notably the construction of a smoothing kernel satisfying all the
assumptions of Theorem~\ref{thm:transfer}. Nevertheless, in both
the bounded and unbounded settings, we derive explicit bounds that
recover existing scaling results for product targets and strongly
log-concave smooth targets, while substantially extending the range
of distributions to which they apply. In Section~\ref{sec:local-random-walk}
we apply Theorem~\ref{thm:transfer} to the scenario where $P$ dominates
a ball random walk and use the result to analyse a two-stage Gibbs
sampler with vanishing increments. We recover a known convergence
rate obtained using other techniques, but also show that the bounds
obtained are sharp. In Section~\ref{sec:discussion} we discuss links
to existing literature. In Section~\ref{sec:AI-methods-declaration}we
explain how AI was used to develop this work. The appendices contain
complementary material interested readers may find useful.

\subsection{Notation}\label{subsec:notation}

\paragraph{Various.}
\begin{itemize}
\item Scalar functions are real valued. $\mathbb{N}=\{1,2,\ldots\}$, $\R_{+}=[0,\infty)$,
$a\wedge b=\min\{a,b\}$, $a\vee b=\max\{a,b\}$ and $a_{+}=a\vee0$.
\item $a\gtrsim b$ (resp.\ $a\lesssim b$) means $a\ge cb$ (resp. $a\le cb$)
for a universal constant $c>0$; $a\asymp b$ means both hold, with
constants independent of the asymptotic parameter at hand. $O(\cdot)$
and $o(\cdot)$ are the usual Landau symbols. 
\end{itemize}

\paragraph{Sets, Euclidean space and matrices.}
\begin{itemize}
\item $|\cdot|$ is the Euclidean norm and $a\cdot b$ the Euclidean inner
product. 
\item $B(x,r)=\{y:|y-x|<r\}$, 
\item $v_{d}$ is the volume of the unit ball, 
\item for two sets $A,B$, $d(A,B)=\inf\{|a-b|:a\in A,\ b\in B\}$, 
\item for a set $A$,
\begin{itemize}
\item $A^{\complement}$ is the complement of $A$, 
\item $\ind_{A}$ its indicator, and $|A|=\mathrm{Leb}_{d}(A)$ its Lebesgue
measure. 
\end{itemize}
\item For a real matrix $B$: 
\begin{itemize}
\item $B^{\top}$ is its transpose, 
\item $\|B\|_{{\rm op}}=\sup_{|u|=1}|Bu|$, 
\item ${\rm Ran}(B)$ its range
\item $B^{+}$ its Moore--Penrose pseudoinverse; for symmetric $B$, 
\item $\lambda_{\min}(B)$ and $\lambda_{\max}(B)$ are its extreme eigenvalues. 
\end{itemize}
\item $I_{d}$ is the $d\times d$ identity matrix and ${\rm Id}$ the identity
operator. 
\item For two matrices $A$ and $B$,$A\preceq B$ is the Loewner order
(i.e. $B-A$ is positive semidefinite). 
\end{itemize}

\paragraph{Derivatives and function spaces.}
\begin{itemize}
\item $\nabla$, $\nabla^{2}$ and $\partial_{i}$ denote gradient, Hessian
and partial derivatives; 
\item $\partial_{u}=u\cdot\nabla$ is the directional derivative; 
\item A subscript, as in $\nabla_{x}$ or $\partial_{u,x}$, indicates the
variable when several are present. 
\item For a function $V$ we will use the notation 
\[
\underline{L}I_{d}\preceq\nabla^{2}V\preceq\bar{L}I_{d},\qquad L=\max\{|\underline{L}|,|\bar{L}|\},
\]
\item For open $U\subset\R^{n}$, $A\subset\R^{m}$ and $k\in\{0,1,\ldots\}\cup\{\infty\}$, 
\begin{itemize}
\item $C^{k}(U;A)$ is the class of maps $U\to A$ whose components have
continuous partial derivatives of order at most $k$;
\item $C^{k}(U)=C^{k}(U;\R)$;
\item $C_{c}^{\infty}(U)$ consists of the functions in $C^{\infty}(U)$
with compact support in $U$; 
\item $C_{{\rm loc}}^{1,1}$ consists of $C^{1}$ functions with locally
Lipschitz gradient. 
\end{itemize}
\item $\Bb$ is the space of (actual, not equivalence classes of) bounded
Borel functions $f:\R^{d}\to\R$, with $\|f\|_{\infty}=\sup_{y}|f(y)|$. 
\item For a Borel measure $\mu$ on a Euclidean space, $1\le p<\infty$
and $m\ge1$, $L^{p}(\mu;\R^{m})$ is the space of $\mu$-equivalence
classes of measurable $h$ with $\|h\|_{L^{p}(\mu;\R^{m})}=(\int|h|^{p}\dd\mu)^{1/p}<\infty$;
$L^{\infty}(\mu;\R^{m})$ consists of the essentially bounded classes,
with $\|h\|_{L^{\infty}(\mu;\R^{m})}=\mathop{{\rm ess\,sup}}_{\mu}|h|$.
The range is omitted when $m=1$, and $\langle f,g\rangle_{L^{2}(\mu)}=\int fg\,\dd\mu$.
Every class in $L^{\infty}(\pi)$ has a bounded Borel representative. 
\item For an open $U\subset\R^{n}$, 
\begin{itemize}
\item $L_{{\rm loc}}^{p}(U;\R^{m})$ consists of measurable maps, modulo
Lebesgue-null sets, that are $p$-integrable on every compact subset
of $U$, 
\item $W_{{\rm loc}}^{1,p}(U)$ consists of $h\in L_{{\rm loc}}^{p}(U)$
with weak derivatives $\partial_{i}h\in L_{{\rm loc}}^{p}(U)$, defined
by $\int_{U}h\,\partial_{i}\theta\,\dd x=-\int_{U}\partial_{i}h\,\theta\,\dd x$
for all $\theta\in C_{c}^{\infty}(U)$; $\nabla h$ is the weak gradient.
All weak derivatives are taken with respect to Lebesgue measure. 
\end{itemize}
\item For a probability measure $\mu$, $H^{1}(\mu)=\{h\in W_{{\rm loc}}^{1,1}(\R^{d}):h\in L^{2}(\mu),\ \nabla h\in L^{2}(\mu;\R^{d})\}$,
with $\|h\|_{H^{1}(\mu)}^{2}=\|h\|_{L^{2}(\mu)}^{2}+\cD(h)$. If $\mu(\dd x)=\mu(x)\,\dd x$
and $\mu$ satisfies the local two-sided bounds in Lemma~\ref{lem:smooth-approximation}\ref{enu:c},
then $C_{c}^{\infty}(\R^{d})$ is dense in $H^{1}(\mu)$. 
\end{itemize}

\paragraph{Measures, kernels and functionals.}
\begin{itemize}
\item $\delta_{x}$ is the unit point mass at $x$; $\mu\otimes\nu$ and
$\mu^{\otimes d}$ denote product measures; $\|\mu-\nu\|_{{\rm TV}}=\sup_{A}|\mu(A)-\nu(A)|$.
 
\item A Markov kernel $K$ acts on functions by $Kf(x)=\int f(y)K(x,\dd y)$
and on measures by $\mu K(A)=\int K(x,A)\mu(\dd x)$; $K$ is $\pi$-invariant
if $\pi K=\pi$ and $\pi$-reversible if $\pi(\dd x)K(x,\dd y)=\pi(\dd y)K(y,\dd x)$. 
\item $\mu(f)=\int f\,\dd\mu$, $\Var_{\mu}(f)=\mu\big((f-\mu(f))^{2}\big)$
and $\osc_{\pi}(f)=\mathop{{\rm ess\,sup}}_{\mu}f-\mathop{{\rm ess\,inf}}_{\mu}f$.
\item Diffusion energy and generator: $\cD(h)=\int|\nabla h|^{2}\dd\mu$
for $h\in H^{1}(\mu)$ and, when $\mu\propto\exp\big(-V(x)\big)\dd x$
is $C^{1}$, $\mathcal{L}h=\Delta h-\nabla V\cdot\nabla h$. 
\item Dirichlet form and quadratic form: for $\mu$-invariant $P$, $\cE_{P}(f)=\langle f,({\rm Id}-P)f\rangle_{L^{2}(\mu)}=\tfrac{1}{2}\iint(f(y)-f(x))^{2}\mu(\dd x)P(x,\dd y)$;
for any Markov kernel $S$ and $f\in\Bb$, $\cQ_{\mu,S}(f)=\tfrac{1}{2}\iint(f(y)-f(x))^{2}\mu(\dd x)S(x,\dd y)=\langle f,({\rm Id}-S)f\rangle_{L^{2}(\mu)}+\tfrac{1}{2}\int\big(S(f^{2})-f^{2}\big)\dd\mu$. 
\item The ``right spectral gap'' is $\gap(P)=\inf\{\cE_{P}(f)/\Var_{\mu}(f):f\in L^{2}(\mu),\ \Var_{\mu}(f)>0\}$. 
\item $C_{{\rm P}}$ denotes any constant for which \eqref{eq:reference-strong}
holds and $C_{{\rm P}}^{\star}\in(0,\infty]$ the optimal one; $\beta$
and $\beta_{P}$ denote nonincreasing weak Poincaré profiles for the
diffusion and for $P$. 
\end{itemize}

\paragraph{Standard laws.}
\begin{itemize}
\item $\varphi_{d}(x)=(2\pi)^{-d/2}e^{-|x|^{2}/2}$ is the standard Gaussian
density on $\R^{d}$, $\varphi=\varphi_{1}$, and $\Phi$ is the standard
normal distribution function; $\mathcal{N}(m,\Sigma)$ is the Gaussian
law with mean $m$ and covariance $\Sigma$, and $Z_{d}\sim\mathcal{N}(0,I_{d})$.
For $\sigma>0$, $q_{\sigma}(z)=(2\pi\sigma^{2})^{-d/2}e^{-|z|^{2}/(2\sigma^{2})}$. 
\item $\mathcal{U}(a,b)$ is the uniform law on $(a,b)$, and $U_{r}(x,A)=|A\cap B(x,r)|/(v_{d}r^{d})$
is the uniform law on $B(x,r)$. 
\end{itemize}

\section{Smoothing and transfer theorem}\label{sec:transfer}

The main result of this paper is:
\begin{thm}
\label{thm:transfer} Assume that 
\begin{enumerate}[label=(\roman*)]
\item  $\pi$ is a probability measure on $(\R^{d},\mathcal{B}(\R^{d}))$
with continuous and strictly positive density w.r.t. the Lebesgue
measure.
\item $P$ is a Markov kernel on $(\R^{d},\mathcal{B}(\R^{d}))$ such that
$\pi P=\pi$.
\item $S$ is a Markov kernel on $(\R^{d},\mathcal{B}(\R^{d}))$ and there
exists a constant $D\in(0,\infty)$ such that the quadratic-form comparison
holds:
\begin{equation}
\cQ_{\pi,S}(f)\leq D\,\cE_{P}(f),\qquad f\in C_{c}^{\infty}(\R^{d}).\label{eq:form-comparison}
\end{equation}
\item for any $f\in\Bb$, the function 
\[
Sf(x)=\int f(y)S(x,\dd y)\,,
\]

\begin{enumerate}[label=(\Alph*)]
\item has a representative in $W_{{\rm loc}}^{1,1}(\R^{d})$,
\item satisfies the covariance identity
\begin{equation}
\nabla Sf(x)=\int(f(y)-Sf(x))s_{x}(y)S(x,\dd y)\quad\text{for \ensuremath{\pi}-almost every }x\in\R^{d}\,,\label{eq:covariance-identity}
\end{equation}
where, 
\begin{enumerate}
\item $s:\R^{d}\times\R^{d}\to\R^{d}$ is a jointly Borel field, written
$s_{x}(y):=s(x,y)$, 
\item $s_{x}\in L^{2}(S(x,\cdot);\R^{d})$ for $\pi$-almost every $x\in\R^{d}$. 
\end{enumerate}
\end{enumerate}
\item There exists a constant $J\in(0,\infty)$ satisfying, outside a $\pi$-null
set of $x\in\R^{d}$, for every $u\in\R^{d}$
\begin{equation}
\int\left[u\cdot\left(s_{x}(y)-\mathbb{E}_{S(x,\cdot)}[s_{x}]\right)\right]^{2}S(x,\dd y)\leq J|u|^{2}\,.\label{eq:directional-score}
\end{equation}
\end{enumerate}
Then,
\begin{enumerate}[label=(\alph*)]
\item \label{item:strong-transfer} If \eqref{eq:reference-strong} holds,
then 
\begin{equation}
\Var_{\pi}(f)\leq2D(1+JC_{{\rm P}})\cE_{P}(f),\qquad f\in L^{2}(\pi)\,.\label{eq:strong-transfer}
\end{equation}
\item \label{item:weak-transfer} If \eqref{eq:reference-weak} holds, then
\begin{equation}
\Var_{\pi}(f)\leq2D\bigl[1+\max\{1,J\beta(t/2)\}\bigr]\cE_{P}(f)+t\osc_{\pi}(f)^{2},\quad f\in L^{\infty}(\pi),\quad t>0\,.\label{eq:weak-transfer}
\end{equation}
\end{enumerate}
\end{thm}

\begin{proof}
We first prove both inequalities for actual test functions $f\in C_{c}^{\infty}(\R^{d})$
and conclude using density of $C_{c}^{\infty}(\R^{d})$ in $L^{2}(\pi)$.
We start with the strong Poincaré transfer, the weak transfer will
reuse some of the results already established.

\emph{Decomposition of $\Var_{\pi}(f)$.} Fix $f\in C_{c}^{\infty}(\R^{d})$,
then $Sf$ is bounded and hence $Sf\in L^{2}(\pi)$. Then the triangle
inequality and $\Var_{\pi}(f-Sf)\leq\|f-Sf\|_{L^{2}(\pi)}^{2}$ give
\begin{equation}
\sqrt{\Var_{\pi}(f)}\leq\sqrt{\Var_{\pi}(Sf)}+\|f-Sf\|_{L^{2}(\pi)}\,.\label{eq:centered-triangle}
\end{equation}
Provided $Sf\in H^{1}(\pi)$, as the next step establishes, applying
\eqref{eq:reference-strong} to $Sf$ and then using the Cauchy--Schwarz
inequality yields 
\begin{align}
\Var_{\pi}(f) & \leq\left[\sqrt{JC_{{\rm P}}}\left(\frac{1}{J}\int|\nabla Sf|^{2}\,\dd\pi\right)^{1/2}+\|f-Sf\|_{L^{2}(\pi)}\right]^{2}\nonumber \\
 & \leq(1+JC_{{\rm P}})\left[\frac{1}{J}\int|\nabla Sf|^{2}\,\dd\pi+\|f-Sf\|_{L^{2}(\pi)}^{2}\right].\label{eq:centered-triangle-plus}
\end{align}
We now justify that $Sf\in H^{1}(\pi)$ and estimate the gradient
term in the expression above.

\emph{Bound on $|\nabla Sf|$.} Continue to fix $f\in C_{c}^{\infty}(\R^{d})$.
With $\Var_{S(x,\cdot)}(f)=\int(f(y)-Sf(x))^{2}S(x,\dd y)$, using
the covariance identity \eqref{eq:covariance-identity}, Cauchy--Schwarz
and the bound \eqref{eq:directional-score} give, for $\pi$-almost
every $x\in\R^{d}$ and every unit vector $u\in\R^{d}$, 
\begin{align*}
|u\cdot\nabla Sf(x)|^{2} & =\left|\int(f(y)-Sf(x))\,u\cdot\left(s_{x}(y)-\mathbb{E}_{S(x,\cdot)}(s_{x})\right)S(x,\dd y)\right|^{2}\\
 & \leq\Var_{S(x,\cdot)}(f)\,\Var_{S(x,\cdot)}(u\cdot s_{x})\leq J\Var_{S(x,\cdot)}(f)\,.
\end{align*}
Taking the supremum over $|u|=1$ gives the same bound for $|\nabla Sf(x)|^{2}$,
as $|a|=\sup_{|u|=1}u\cdot a$ from Cauchy--Schwarz. Integration
now yields 
\begin{equation}
\int|\nabla Sf(x)|^{2}\pi(\dd x)\leq J\int\Var_{S(x,\cdot)}(f)\pi(\dd x)\,.\label{eq:gradient-budget}
\end{equation}
The right-hand side is finite, since $\Var_{S(x,\cdot)}(f)\leq\|f\|_{\infty}^{2}$.
The assumptions on $f$ and $S$ imply $Sf\in W_{{\rm loc}}^{1,1}(\R^{d})\cap L^{\infty}(\pi)$
and \eqref{eq:gradient-budget} implies $Sf\in H^{1}(\pi)$. The preceding
variance bound \eqref{eq:centered-triangle-plus} therefore holds
and together with \eqref{eq:gradient-budget} gives
\[
\Var_{\pi}(f)\leq(1+JC_{{\rm P}})\left[\int\Var_{S(x,\cdot)}(f)\pi(\dd x)+\|f-Sf\|_{L^{2}(\pi)}^{2}\right].
\]
It remains to identify the sum in brackets with $2\cQ_{\pi,S}(f)$
and use the quadratic forms comparison.

\emph{Decomposition of $\cQ_{\pi,S}(f)$.} For the same $f\in C_{c}^{\infty}(\R^{d})$,
expanding around the conditional mean $Sf(x)$ gives, for every $x\in\R^{d}$,
\begin{align*}
\int(f(y)-f(x))^{2}S(x,\dd y) & =\int\bigl[(f(y)-Sf(x))+(Sf(x)-f(x))\bigr]^{2}S(x,\dd y)\\
 & =\Var_{S(x,\cdot)}(f)+(Sf(x)-f(x))^{2}.
\end{align*}
The cross term vanishes because $\int(f(y)-Sf(x))S(x,\dd y)=0$. Integrating
and applying \eqref{eq:form-comparison} directly to this smooth test
function gives 
\begin{equation}
\int\Var_{S(x,\cdot)}(f)\pi(\dd x)+\|f-Sf\|_{L^{2}(\pi)}^{2}=2\cQ_{\pi,S}(f)\leq2D\cE_{P}(f).\label{eq:joint-budget}
\end{equation}
Combining \eqref{eq:gradient-budget} with \eqref{eq:joint-budget}
therefore establishes that for $f\in C_{c}^{\infty}(\R^{d})$,
\begin{equation}
\|f-Sf\|_{L^{2}(\pi)}^{2}+\frac{1}{J}\int|\nabla Sf(x)|^{2}\pi(\dd x)\leq2\cQ_{\pi,S}(f)\leq2D\,\cE_{P}(f)\,.\label{eq:combined-budget}
\end{equation}
The inequality \eqref{eq:centered-triangle-plus} now completes the
strong Poincaré transfer on $C_{c}^{\infty}(\R^{d})$
\[
\Var_{\pi}(f)\leq2(1+JC_{{\rm P}})\cQ_{\pi,S}(f)\leq2D(1+JC_{{\rm P}})\cE_{P}(f).
\]
We now turn to the weak Poincaré transfer.

\emph{Weak Poincaré transfer.} Fix $f\in C_{c}^{\infty}(\R^{d})$
and $t>0$, and set $b:=\max\{1,J\beta(t/2)\}$. Squaring \eqref{eq:centered-triangle},
using $(a+c)^{2}\leq(1+1/b)a^{2}+(1+b)c^{2}$ for $a,c\geq0$ (apply
Cauchy-Schwarz) and \eqref{eq:reference-weak} gives 
\begin{align*}
\Var_{\pi}(f) & \leq(1+1/b)\Var_{\pi}(Sf)+(1+b)\|f-Sf\|_{L^{2}(\pi)}^{2}\\
 & \leq(1+1/b)\left[\beta(t/2)\int|\nabla Sf|^{2}\,\dd\pi+\frac{t}{2}\osc_{\pi}(Sf)^{2}\right]+(1+b)\|f-Sf\|_{L^{2}(\pi)}^{2}\\
 & \leq(1+b)\left[\frac{1}{J}\int|\nabla Sf|^{2}\,\dd\pi+\|f-Sf\|_{L^{2}(\pi)}^{2}\right]+t\osc_{\pi}(Sf)^{2}\,,
\end{align*}
where on the last line we have used $J\beta(t/2)\leq b$ and $b\geq1$.
Using oscillation contraction $\osc_{\pi}(Sf)\leq\osc_{\pi}(f)$ and
combining with \eqref{eq:combined-budget} proves \eqref{eq:weak-transfer}
on $C_{c}^{\infty}(\R^{d})$. We indeed have $\osc_{\pi}(Sf)\leq\osc_{\pi}(f)$
as for any $x,y\in\R^{d}$, $-\infty<\inf f-\sup f\leq Sf(x)-Sf(y)\leq\sup f-\inf f<\infty$
and since $\pi$ has a positive density and $f$ is continuous, $\sup f=\mathop{{\rm ess\,sup}}_{\pi}f$
and $\inf f=\mathop{{\rm ess\,inf}}_{\pi}f$. 

\emph{Extension from $C_{c}^{\infty}(\R^{d})$ to $L^{2}(\pi)$. }For
the strong Poincaré transfer, let $f\in L^{2}(\pi)$. By Lemma~\ref{lem:smooth-approximation}\ref{enu:a},
choose $f_{n}\in C_{c}^{\infty}(\R^{d})$ with $f_{n}\to f$ in $L^{2}(\pi)$.
Continuity of $\Var_{\pi}$ and $\cE_{P}$ for this convergence allows
passage to the limit, proving \eqref{eq:strong-transfer} for every
$f\in L^{2}(\pi)$.  For the weak Poincaré transfer, let $f\in L^{\infty}(\pi)$.
If $\osc_{\pi}(f)=0$, the conclusion is immediate. Otherwise choose
a bounded Borel representative $g$ of $f-\mathop{{\rm ess\,inf}}_{\pi}f$
satisfying $0\leq g\leq\osc_{\pi}(f)$ everywhere.  By Lemma~\ref{lem:smooth-approximation}\ref{enu:a},
including its range-control assertion, there are $g_{n}\in C_{c}^{\infty}(\R^{d})$
such that 
\[
0\le g_{n}\le\osc_{\pi}(f),\qquad g_{n}\longrightarrow g\quad\text{in }L^{2}(\pi)\,.
\]
In particular, $\osc_{\pi}(g_{n})\le\osc_{\pi}(f)$. Apply the weak
inequality to $g_{n}$ for a fixed $t>0$, and pass to its limit using
continuity of variance and $\cE_{P}$, leading to 
\[
\Var_{\pi}(g)\leq2D\bigl[1+\max\{1,J\beta(t/2)\}\bigr]\cE_{P}(g)+t\osc_{\pi}(f)^{2}\,.
\]
Both variance and $\cE_{P}$ are unchanged by addition of a constant
to $g$, so this is \eqref{eq:weak-transfer} for $f\in L^{\infty}(\pi)$.
\end{proof}
\begin{rem}
The identity \eqref{eq:gradient-budget} in Theorem~\ref{thm:transfer}
is the consequence of a reverse local Poincaré inequality for $S$.
As discussed in Appendix~\ref{subsec:The-De-Ponti}, under the assumption
of lower-boundedness of the Hessian of $V$, the diffusion semigroup
$(P_{t},t\geq0)$ satisfies such an inequality, suggesting that $P_{t}$,
$t>0$, could be use as smoother. A deeper connection with the associated
diffusion semigroup is via its resolvent. We do not assume a lower
bound on the Hessian in what follows. For $t>0$, let $R_{t}:=({\rm Id}-t\mathcal{L})^{-1}$
be the normalised resolvent, where $\mathcal{L}$ is the generator
of the diffusion (Subsection~\ref{subsec:notation}). For any $f\in L^{2}(\pi)$
and $t>0$, the resolvent variational representation is \citep[§1.3, equation (1.3.7), (1.4.1) and (1.4.2)]{FukushimaOshimaTakeda2011}
\begin{equation}
\langle f,({\rm Id}-R_{t})f\rangle_{\pi}=\inf_{g\in H^{1}(\pi)}\left\{ \|f-g\|_{L^{2}(\pi)}^{2}+t\cD(g)\right\} \,,\label{eq:variational}
\end{equation}
and \eqref{eq:combined-budget} effectively establishes that for $f\in C_{c}^{\infty}(\R^{d})$
\[
\langle f,({\rm Id}-R_{J^{-1}})f\rangle_{\pi}\leq\|f-Sf\|_{L^{2}(\pi)}^{2}+\frac{1}{J}\cD(Sf)\leq2\cQ_{\pi,S}(f)\leq2D\,\cE_{P}(f)\,,
\]
that is $Sf$ is a device to establish the existence of $t=J^{-1}$
such that, now for $f\in L^{2}(\pi)$ by density, 
\[
(1+C_{{\rm P}}J)^{-1}\Var_{\pi}(f)\leq\cE_{R_{J^{-1}}}(f)\leq2D\,\cE_{P}(f)\,,
\]
where the first inequality follows from the diffusion Poincaré inequality
and standard results on the resolvent. $R_{J^{-1}}$, seen as a Markov
kernel, therefore bridges discrete and continuous time processes.
The quantity $J^{-1}$ has a mean time interpretation. For a range
of values of $J^{-1}$ for which the right hand side inequality holds,
the larger the time $J^{-1}$ is , the larger the lower bound on the
right spectral gap is, as expected.
\end{rem}

\begin{rem}[Projection interpretation of the Fisher bound]
 The projection interpretation of the information inequality is standard;
see \citet[Sections~2.4 and~3.4]{Tsiatis2006}. For $\pi$-almost
every $x\in\R^{d}$, set 
\[
\bar{s}_{x}:=s_{x}-\mathbb{E}_{S(x,\cdot)}[s_{x}],\qquad\mathcal{I}_{x}:=\mathbb{E}_{S(x,\cdot)}\bigl[\bar{s}_{x}\bar{s}_{x}^{\top}\bigr].
\]
Fix $f\in B_{b}(\R^{d})$, then the assumed covariance identity reads
\[
\nabla Sf(x)=\mathbb{E}_{S(x,\cdot)}\bigl[(f-Sf(x))\bar{s}_{x}\bigr]\,,
\]
that is the components of $\nabla Sf(x)$ are the inner products of
$f-Sf(x)$ with the centred score components in $L^{2}\big(S(x,\cdot)\big)$.
Let $\mathcal{I}_{x}^{+}$ denote the Moore--Penrose pseudoinverse
of $\mathcal{I}_{x}$. The orthogonal projection of $y\mapsto f(y)-Sf(x)$
onto the span of the centred score components is 
\[
y\longmapsto\nabla Sf(x)^{\top}\mathcal{I}_{x}^{+}\bar{s}_{x}(y)\,.
\]
Pythagoras' theorem therefore gives 
\[
\begin{aligned}\Var_{S(x,\cdot)}(f)= & \nabla Sf(x)^{\top}\mathcal{I}_{x}^{+}\nabla Sf(x)\\
 & +\left\Vert f-Sf(x)-\nabla Sf(x)^{\top}\mathcal{I}_{x}^{+}\bar{s}_{x}\right\Vert _{L^{2}\big(S(x,\cdot)\big)}^{2}\,.
\end{aligned}
\]
The Cramér--Rao inequality is obtained by discarding the residual
term. This decomposition of $\Var_{S(x,\cdot)}(f)$ can be combined
with \eqref{eq:joint-budget} to obtain an exact decomposition of
the variations of $\cQ_{\pi,S}(f)$ along the decomposition
\begin{align*}
f(y) & -f(x)=f(y)-Sf(x)+Sf(x)-f(x)\\
 & =\underset{{\rm residual}\;r(x,y)}{\underbrace{f(y)-Sf(x)-\nabla Sf(x)^{\top}\mathcal{I}_{x}^{+}\bar{s}_{x}(y)}}+\underset{{\rm projection}}{\underbrace{\nabla Sf(x)^{\top}\mathcal{I}_{x}^{+}\bar{s}_{x}(y)}}+\underset{{\rm centering}}{\underbrace{Sf(x)-f(x)}}\,.
\end{align*}
The three terms are orthogonal in $L^{2}(S(x,\cdot))$ leading to
the exact decomposition
\[
2\cQ_{\pi,S}(f)=\int\Big\{\|r(x,\cdot)\|_{L^{2}(S(x,\cdot))}^{2}+\nabla Sf^{\top}\mathcal{I}_{x}^{+}\nabla Sf+(Sf-f)^{2}\Big\}\dd\pi\,,
\]
highlighting where losses are incurred in the proof. Indeed the directional
score assumption \eqref{eq:directional-score} equivalently means
$\mathcal{I}_{x}\preceq J\,I_{d}$, which together with $\nabla Sf(x)\in{\rm Ran}(\mathcal{I}_{x})$
(if $v\in\ker\mathcal{I}_{x}$, then $v\cdot\bar{s}_{x}=0$, $S(x,\cdot)$-almost
surely, and hence $v\cdot\nabla Sf(x)=0$), implies
\[
|\nabla Sf(x)|^{2}\le J\,\nabla Sf(x)^{\top}\mathcal{I}_{x}^{+}\nabla Sf(x)\le J\,\Var_{S(x,\cdot)}(f)\,.
\]
Replacing $\mathcal{I}_{x}$ with the uniform scalar bound $J\,I_{d}$
in Assumption \eqref{eq:directional-score} can therefore lose information. 
\end{rem}

\begin{rem}[Regularity of smoothed functions]
 It should be clear that the diffusion Poincaré inequality is only
required for functions $h=Sf$, $f\in C_{c}^{\infty}(\R^{d})$. More
is true. For $f\in C_{c}^{\infty}(\R^{d})$, the proof gives weak
differentiability of $Sf$ and 
\[
|\nabla Sf|^{2}\le J\cdot\|f\|_{\infty}^{2}\,,
\]
Lebesgue-almost everywhere, since $\pi$ has a strictly positive density.
Hence $Sf$ has a bounded globally Lipschitz representative $h$.
Lemma~\ref{lem:smooth-approximation}\ref{enu:b} gives smooth compactly
supported approximations to $h$ converging together with their gradients
in $L^{2}(\pi)$. Consequently, a diffusion Poincaré inequality established
on $C_{c}^{\infty}(\R^{d})$ also holds for $Sf$. For a weak Poincaré
inequality, apply the range control of the same lemma to $h-\inf_{\R^{d}}h$.
The approximants then have oscillation at most $\osc_{\pi}(Sf)$,
since the continuous representative $h$ has the same ordinary and
essential oscillations. Passing to the limit and using invariance
under addition of constants gives the weak inequality for $Sf$ as
well.
\end{rem}

\begin{rem}
Remark that if $\pi S=\pi$ then the variance decomposition is exact
and the proof is more direct
\begin{align*}
\Var_{\pi}(f) & =\Var_{\pi}(Sf)+\mathbb{E}_{\pi}\big({\rm \Var}_{S(X,\cdot)}(f)\big)\\
 & \leq(JC_{{\rm P}}+1)\mathbb{E}_{\pi}\big({\rm \Var}_{S(X,\cdot)}(f)\big)\\
 & \leq2D(1+JC_{{\rm P}})\cE_{P}(f)\,.
\end{align*}
\end{rem}

\section{Verifying the score identity with weak derivatives}\label{sec:weak-differentiation}

The next lemma establishes the expression \eqref{eq:covariance-identity}
for $\nabla Sf(x)$ without requiring the kernel density to be strictly
positive everywhere. It is stated for actual bounded Borel functions:
without a form-comparison hypothesis, an arbitrary kernel need not
act on $L^{\infty}(\pi)$ equivalence classes.
\begin{lem}[Differentiation of a normalised averaging density]
\label{lem:differentiation} Assume that 
\begin{enumerate}[label=(\roman*)]
\item  there is a function $w:\R^{d}\times\R^{d}\to[0,\infty)$ and a $\sigma$-finite
measure $\lambda$ on $(\R^{d},\mathcal{B}(\R^{d}))$ such that
\begin{enumerate}[label=(\Alph*)]
\item $0\leq m(x):=\int w_{x}(y)\lambda(\dd y)<\infty$ for Lebesgue almost
all $x\in\R^{d}$,
\item the smoothing kernel is of the form, for $m(x)\in(0,\infty)$ and
writing $w_{x}(y):=w(x,y)$
\begin{equation}
S(x,\dd y):=\frac{w_{x}(y)}{m(x)}\lambda(\dd y)\,,\label{eq:normalized-kernel}
\end{equation}
and $S(x,\cdot):=\delta_{0}$ otherwise.
\end{enumerate}
\item $w$ is Borel measurable,
\begin{enumerate}[label=(\Alph*)]
\item for $\lambda$-almost every $y\in\R^{d}$, the function $x\mapsto w_{x}(y)$
belongs to $W_{{\rm loc}}^{1,1}(\R^{d})$ and its weak gradient satisfies
\begin{equation}
\nabla_{x}w_{x}(y)=w_{x}(y)s_{x}(y)\quad\text{for Lebesgue-almost every }x\in\R^{d}\,,\label{eq:unnormalized-derivative}
\end{equation}
where $s:\R^{d}\times\R^{d}\to\R^{d}$ is a Borel measurable field.
This equality is required also on the zero set of $w$. 
\item $s_{x}\in L^{2}(S(x,\cdot);\R^{d})$ for Lebesgue-almost every $x\in\R^{d}$.
\item for every compact set $C\subset\R^{d}$, 
\begin{equation}
\int_{C}\int_{\R^{d}}w_{x}(y)(1+|s_{x}(y)|)\,\lambda(\dd y)\dd x<\infty\,.\label{eq:local-integrability}
\end{equation}
\end{enumerate}
\item The measurable normalising function $m(x)$ is locally essentially
bounded above and away from zero, i.e. for each compact $C\subset\R^{d}$
there are $0<c_{C}\leq M_{C}<\infty$ such that $c_{C}\leq m(x)\leq M_{C}$
for Lebesgue-almost every $x\in C$. 
\end{enumerate}
Then 
\begin{enumerate}[label=(\alph*)]
\item $m\in W_{{\rm loc}}^{1,1}(\R^{d})$ and 
\[
\nabla m(x)=\int w_{x}(y)s_{x}(y)\lambda(\dd y)\quad\text{for Lebesgue-almost every }x.
\]
\item For every $f\in\Bb$, the average $Sf(x)=\int f(y)S(x,\dd y)$ belongs
to $W_{{\rm loc}}^{1,1}(\R^{d})\cap L^{\infty}(\dd x)$ and 
\begin{equation}
\nabla Sf(x)=\int(f(y)-Sf(x))s_{x}(y)S(x,\dd y)\quad\text{for Lebesgue-almost every }x.\label{eq:derived-covariance}
\end{equation}
\item The centred score for $x,y\in\R^{d}$ such that $\mathbb{E}_{S(x,\cdot)}[|s_{x}|]<\infty$
\begin{equation}
\bar{s}_{x}(y):=s_{x}(y)-\mathbb{E}_{S(x,\cdot)}[s_{x}]\label{eq:centered-score}
\end{equation}
and $\bar{s}_{x}(y)=0$ otherwise,
\begin{enumerate}[label=(\arabic*)]
\item belongs to $L^{2}(S(x,\cdot);\R^{d})$ and has conditional mean zero
for almost every $x\in\R^{d}$. 
\item is the score of the normalised density in the sense that 
\begin{equation}
\nabla_{x}\left(\frac{w_{x}(y)}{m(x)}\right)=\frac{w_{x}(y)}{m(x)}\bar{s}_{x}(y)\label{eq:normalized-derivative}
\end{equation}
holds for $\lambda$-almost every $y\in\R^{d}$ and Lebesgue-almost
every $x\in\R^{d}$, with $x\mapsto w_{x}(y)/m(x)$ belonging to $W_{{\rm loc}}^{1,1}(\R^{d})$.
For this Sobolev statement, assign the quotient the value zero on
the exceptional null set where $m\notin(0,\infty)$.
\end{enumerate}
\end{enumerate}
\end{lem}

\begin{proof}
Fix $f\in\Bb$ and set $N_{f}(x):=\int f(y)w_{x}(y)\lambda(\dd y)$
when $m(x)<\infty$. The bound $|N_{f}(x)|\leq\|f\|_{\infty}m(x)$
shows that $N_{f}$ is locally essentially bounded. For any $\varphi\in C_{c}^{\infty}(\R^{d})$
and $i\in\{1,\ldots,d\}$, Fubini's theorem, justified by \eqref{eq:local-integrability},
and the weak derivative identity \eqref{eq:unnormalized-derivative}
give 
\begin{align*}
\int N_{f}(x)\partial_{i}\varphi(x)\,\dd x & =\int f(y)\left[\int w_{x}(y)\partial_{i}\varphi(x)\,\dd x\right]\lambda(\dd y)\\
 & =-\int f(y)\left[\int w_{x}(y)s_{x,i}(y)\varphi(x)\,\dd x\right]\lambda(\dd y)\\
 & =-\int\left[\int f(y)w_{x}(y)s_{x,i}(y)\lambda(\dd y)\right]\varphi(x)\,\dd x.
\end{align*}
The last bracket is locally integrable. Thus $N_{f}\in W_{{\rm loc}}^{1,1}(\R^{d})$
with $\nabla N_{f}=\int fw_{x}s_{x}\,\dd\lambda$. Taking $f\equiv1\in\Bb$
proves the assertion for $m$. On a compact neighbourhood, $m$ and
$N_{f}$ are essentially bounded and $m$ is bounded away from zero
by assumption. The Sobolev chain and product rules therefore apply
to $N_{f}/m$ \citep[Section~4.2.2, Theorem~4.4(i)--(ii)]{EvansGariepy2015}
and give 
\begin{align*}
\nabla Sf(x) & =\frac{\nabla N_{f}(x)}{m(x)}-\frac{N_{f}(x)\nabla m(x)}{m(x)^{2}}\\
 & =\int f(y)s_{x}(y)S(x,\dd y)-Sf(x)\mathbb{E}_{S(x,\cdot)}[s_{x}]\\
 & =\int(f(y)-Sf(x))s_{x}(y)S(x,\dd y)\,.
\end{align*}
This proves \eqref{eq:derived-covariance}. The bound $|Sf(x)|\leq\|f\|_{\infty}$
follows directly from the probability kernel. The conditional $L^{2}\big(S(x,\cdot)\big)$
hypothesis implies that $\bar{s}_{x}\in L^{2}(S(x,\cdot);\R^{d})$
and is centred. To justify \eqref{eq:normalized-derivative}, one
must also check the product term $w_{x}(y)\nabla m(x)$ when differentiating
$w_{x}(y)/m(x)$. For any compact $C$, Tonelli's theorem gives 
\[
\int_{C}\int w_{x}(y)|\nabla m(x)|\lambda(\dd y)\dd x=\int_{C}m(x)|\nabla m(x)|\,\dd x<\infty\,.
\]
The last integral is finite because $m$ is locally essentially bounded
and $\nabla m$ is locally integrable. Using a countable compact exhaustion
and \eqref{eq:local-integrability}, it follows that, for $\lambda$-almost
every $y\in\R^{d}$, both $\nabla_{x}w_{x}(y)$ and $w_{x}(y)\nabla m(x)$
are integrable on every compact subset in $x$. For such a $y\in\R^{d}$,
apply the bounded Sobolev product rule locally to $\min\{w_{x}(y),n\}/m(x)$,
$n\geq1$. As $n\to\infty$, these functions and their weak gradients
converge locally in $L^{1}(\dd x)$. For the derivative terms, dominated
convergence uses respectively $|\nabla_{x}w_{x}(y)|/m(x)$ and $w_{x}(y)|\nabla m(x)|/m(x)^{2}$,
whose local integrability follows from the bounds just proved. Thus
$x\mapsto w_{x}(y)/m(x)$ belongs to $W_{{\rm loc}}^{1,1}(\R^{d})$
and 
\[
\nabla_{x}\!\left(\frac{w_{x}(y)}{m(x)}\right)=\frac{\nabla_{x}w_{x}(y)}{m(x)}-\frac{w_{x}(y)\nabla m(x)}{m(x)^{2}}\,.
\]
Substituting \eqref{eq:unnormalized-derivative} and $\nabla m(x)/m(x)=\mathbb{E}_{S(x,\cdot)}[s_{x}]$
proves \eqref{eq:normalized-derivative}. 
\end{proof}
\begin{rem}[Zeros and changing supports]
\label{rem:zeros} Writing a logarithmic derivative only where a
density is positive is not by itself enough. Hypothesis~\eqref{eq:unnormalized-derivative}
requires a genuine weak derivative on the whole starting-point space.
An indicator of a moving domain may have a distributional boundary
term and fail this hypothesis. A cutoff that goes to zero with zero
first derivative avoids this particular difficulty. Subsection~\ref{sec:cutoff}
provides one such construction.
\end{rem}

\section{Application: Metropolis algorithms }\label{met:sec:metropolis}

We apply Theorem~\ref{thm:transfer} to the Gaussian random walk
Metropolis. The bounded-gradient construction and the construction
for a globally Lipschitz gradient are treated separately. Their application-specific
work consists of choosing $S$, comparing its quadratic form with
the Metropolis Dirichlet form, and controlling its directional score.
Products, strong convexity, and several extensions then follow.

\subsection{Common setup and application of the transfer theorem }\label{met:subsec:metropolis-setup}

In this section we assume $\pi(\dd x)=\pi(x)\dd x$, where $\pi=Z^{-1}e^{-V}$.
For $\sigma>0$, write 
\[
q_{\sigma}(z):=(2\pi\sigma^{2})^{-d/2}e^{-|z|^{2}/(2\sigma^{2})},\qquad\alpha(x,y):=1\wedge\exp\big(V(x)-V(y)\big),
\]
and 
\begin{align*}
A_{\sigma}(x,\dd y) & :=q_{\sigma}(y-x)\alpha(x,y)\dd y, & a_{\sigma}(x) & =\int A_{\sigma}(x,\dd y),
\end{align*}
The corresponding Metropolis kernel is
\begin{equation}
P_{\sigma}(x,\dd y):=A_{\sigma}(x,\dd y)+(1-a_{\sigma}(x))\delta_{x}(\dd y),\label{met:eq:flow}
\end{equation}
It is standard to show that $P_{\sigma}$ is $\pi$-reversible for
any $\sigma>0$. In particular, for $f\in L^{2}(\pi)$, 
\begin{equation}
\cE_{P_{\sigma}}(f)=\frac{1}{2}\int\pi(\dd x)\int A_{\sigma}(x,\dd y)(f(y)-f(x))^{2}.\label{met:eq:energy}
\end{equation}
In this section we aim to construct smoothing kernels such that for
some $D>0$ and any $(x,B)\in\R^{d}\times\mathcal{B}(\R^{d})$ $S(x,B)\le D\cdot A_{\sigma}(x,B)$.
This automatically implies $\cQ_{\pi,S}(f)\le D\cE_{P_{\sigma}}(f)$
for every $f\in C_{c}^{\infty}(\R^{d})$. We consider two scenarios
separately: the globally bounded gradient scenario where $\sup_{x\in\R^{d}}|\nabla V(x)|<\infty$
(Subsection~\ref{met:sec:simple}) and the globally Lipschitz gradient
scenario where it is assumed that $\sup_{x\in\R^{d}}\|\nabla^{2}V(x)\|_{{\rm op}}<\infty$
(Subsection~\ref{met:sec:general}). The proof in the former scenario
is particularly simple and motivates the more involved approach developed
in the latter scenario, which requires the construction of a smooth
cutoff for boundary conditions (Subsection~\ref{sec:cutoff}).

\subsection{The bounded-gradient scenario }\label{met:sec:simple}

This subsection is independent of the more elaborate construction
in Subsection~\ref{met:sec:general}. The smoothing kernel is the
proposal conditioned on acceptance, $S(x,\dd y)=A_{\sigma}(x,\dd y)/a_{\sigma}(x)$,
namely the Metropolis jump kernel which does not leave $\pi$ invariant.
\begin{thm}
\label{met:thm:simple} Assume that $V\in C^{1}(\R^{d})$ and that
for any $\sigma>0$
\[
\sup_{x\in\R^{d}}|\nabla V(x)|\le M<\infty,\qquad\mathop{{\rm ess\,inf}}_{\pi}a_{\sigma}(x)\ge a_{0}(\sigma)>0.
\]
Then 
\begin{enumerate}[label=(\alph*)]
\item If the strong reference inequality \eqref{eq:reference-strong} holds,
then for every $\sigma>0$ and $f\in L^{2}(\pi)$,
\begin{equation}
\Var_{\pi}(f)\leq\frac{2}{a_{0}(\sigma)}\left[1+C_{{\rm P}}\left(\frac{1}{\sigma\sqrt{a_{0}(\sigma)}}+M\right)^{2}\right]\cE_{P_{\sigma}}(f)\,.\label{met:eq:simplegap}
\end{equation}
\item If the weak reference inequality \eqref{eq:reference-weak} holds,
then, for every $\sigma>0$,  $f\in L^{\infty}(\pi)$ and $t>0$,
\begin{gather}
\begin{aligned}\Var_{\pi}(f) & \le\beta_{P_{\sigma}}(t)\cE_{P_{\sigma}}(f)+t\osc_{\pi}(f)^{2},\\
\beta_{P_{\sigma}}(t)=\frac{2}{a_{0}(\sigma)} & \left[1+\max\left\{ 1,\left(\frac{1}{\sigma\sqrt{a_{0}(\sigma)}}+M\right)^{2}\beta(t/2)\right\} \right].
\end{aligned}
\label{met:eq:simpleweak}
\end{gather}
\end{enumerate}
For every $x\in\R^{d}$, $a_{\sigma}(x)\geq\mathbb{E}\left(\exp(-M\sigma|Z_{d}|)\right)\geq\exp(-M\sigma\sqrt{d})>0$,
where $Z_{d}\sim\mathcal{N}(0,I_{d})$, in both scenarios we may take
$a_{0}(\sigma)=\exp(-M\sigma\sqrt{d})$.

\end{thm}

\begin{proof}
We apply Theorem~\ref{thm:transfer} to $S(x,\dd y)=A_{\sigma}(x,\dd y)/a_{\sigma}(x)$
for some $\sigma>0$. Continuity of $V$ and dominated convergence
in the proposal variable imply that $x\mapsto a_{\sigma}(x)$ is continuous.
Since $\pi$ has a positive density everywhere, the essential lower
bound $a_{\sigma}\ge a_{0}$ therefore holds pointwise. The domination
condition \eqref{eq:form-comparison} therefore holds with $D=a_{0}^{-1}$.
We now focus on the covariance condition \eqref{eq:covariance-identity}
by applying Lemma~\ref{lem:differentiation} with $\lambda$ the
Lebesgue measure, $w_{x}(y)=q_{\sigma}(y-x)\alpha(x,y)$ and $m(x)=a_{\sigma}(x)$.
The function $r\mapsto1\wedge r$ is Lipschitz, its weak derivative
is $\ind_{\{r<1\}}(r)$ and $V\in C^{1}(\mathbb{R}^{d})$. Therefore
the Sobolev chain rule \citet[Theorem 4.4(ii)–(iv)]{EvansGariepy2015}
yields, for almost all $x\in\R^{d}$,
\[
\nabla_{x}\alpha(x,y)=\mathbf{1}_{\{V(y)>V(x)\}}e^{V(x)-V(y)}\nabla V(x)=\alpha(x,y)\mathbf{1}_{\{V(y)>V(x)\}}\nabla V(x)\,.
\]
The weak product rule therefore gives for almost all $x\in\R^{d}$,
$\nabla_{x}w_{x}(y)=w_{x}(y)s_{x}(y)$ with
\begin{equation}
s_{x}(y)=\frac{y-x}{\sigma^{2}}+\ind_{\{V(y)>V(x)\}}\nabla V(x)\,.\label{met:eq:simplescore}
\end{equation}
The equality set $\{x\in\R^{d}:V(x)=V(y)\}$ causes no additional
term. For each fixed $y$, the gradient $\nabla V$ vanishes almost
everywhere on that set, in the sense that ${\rm Leb}_{d}\{x\in\R^{d}:V(x)=V(y),\nabla V(x)\neq0\}=0$.
In particular, $x\mapsto w_{x}(y)$ belongs to $W_{\mathrm{loc}}^{1,1}(\mathbb{R}^{d})$.
Since $\alpha\le1$ and $|\nabla V|\le M$, we have, uniformly in
$x\in\R^{d}$, 
\[
\int_{\mathbb{R}^{d}}w_{x}(y)\bigl(1+|s_{x}(y)|\bigr)\,\mathrm{d}y\le\int_{\mathbb{R}^{d}}q_{\sigma}(z)\left(1+\frac{|z|}{\sigma^{2}}+M\right)\,\mathrm{d}z=1+\frac{\mathbb{E}|Z_{d}|}{\sigma}+M<\infty\,,
\]
with $Z_{d}\sim\mathcal{N}(0,I_{d})$. This verifies the local integrability
hypothesis \eqref{eq:local-integrability} of Lemma~\ref{lem:differentiation}.
Moreover, 
\[
a_{0}\le m(x)=a_{\sigma}(x)\le1\,,
\]
so the normalising function is locally essentially bounded above and
away from zero. Now for a unit vector $u\in\R^{d}$, Minkowski's inequality
in $L^{2}\big(S(x,\cdot)\big)$ and 
\[
\mathbb{E}_{S(x,\cdot)}[(u\cdot(y-x))^{2}]\le\frac{1}{a_{0}}\int q_{\sigma}(z)(u\cdot z)^{2}\dd z=\frac{\sigma^{2}}{a_{0}}\,,
\]
give 
\[
\mathbb{E}_{S(x,\cdot)}[(u\cdot s_{x})^{2}]^{1/2}\le\frac{1}{\sigma\sqrt{a_{0}}}+M\,.
\]
Applying this for $u\in\{e_{1},\ldots,e_{d}\}$, the coordinate directions,
and summing yields $s_{x}\in L^{2}(S(x,\cdot);\mathbb{R}^{d})$. Further,
from the above we deduce $J=(\sigma^{-1}a_{0}^{-1/2}+M)^{2}$. All
the hypotheses of Lemma~\ref{lem:differentiation} therefore hold.
The latter inequality also establishes assumption \eqref{eq:directional-score}
in Theorem~\ref{thm:transfer}. It follows directly that, for every
$f\in B_{b}(\R^{d})$, and almost every $x\in\R^{d}$,
\[
Sf\in W_{\mathrm{loc}}^{1,1}(\mathbb{R}^{d}),\qquad\nabla Sf(x)=\mathbb{E}_{S(x,\cdot)}\!\left[(f-Sf(x))s_{x}\right]\quad.
\]
The strong and weak Poincaré transfer conclusions of Theorem~\ref{thm:transfer}
therefore follows with $J=(\sigma^{-1}a_{0}^{-1/2}+M)^{2}$ and $D=a_{0}^{-1}$.
Finally, global Lipschitz continuity of $V$ gives $\alpha(x,x+z)\ge\exp(-M|z|)$,
yielding
\[
\mathbb{E}\left[\exp(-M\sigma|Z_{d}|)\right]\ge\exp(-M\sigma\sqrt{d})\,,
\]
from Jensen's inequality and $\mathbb{E}\left[|Z_{d}|\right]\leq\sqrt{d}$.
\end{proof}
\begin{rem}[Tail restrictions of the strong conclusion]
\label{met:rem:bounded-tails} The two hypotheses in the strong part
of Theorem~\ref{met:thm:simple} impose opposing tail restrictions.
A strong Poincaré inequality for a diffusion implies exponential integrability
of Lipschitz functions, and hence $\int\exp(a|x|)\pi(\dd x)<\infty$
for some $a>0$; see \citet[Section~4]{BL97}. On the other hand,
$|\nabla V|\le M$ gives for all $x\in\R^{d}$
\[
V(x)\le V(0)+M|x|\iff\pi(x)\ge\pi(0)e^{-M|x|}\,.
\]
Integrating this lower bound outside a ball $B(0,R)$ and using exponential
integrability for the upper bound shows that there are constants $c_{0},C_{0}>0$
such that 
\[
c_{0}e^{-MR}\le\pi\big(B^{\complement}(0,R)\big)\le C_{0}e^{-aR},\qquad R\ge1\,.
\]
Thus the strong result concerns tails of exponential order, in this
sense. The bounded gradient hypothesis therefore excludes Gaussian
and faster-decaying tails, whereas the diffusion strong Poincaré inequality
excludes polynomial tails. Despite their divergence, these requirements
are however compatible. For example, with $d=1$, $V(x)=\sqrt{1+x^{2}}$,
we have $|V'|\le1$ and $V(x)$ differs from the Laplace potential
$|x|$ by a bounded function, so a strong Poincaré inequality follows
by bounded perturbation~\citet{BGL}. Importantly, exponential tail
bounds alone do not guarantee a diffusion strong Poincaré inequality,
since low-density bottlenecks may still prevent it. The weak Poincaré
transfer accommodates bounded-gradient targets for a broader class
of potentials. For example, again for $d=1$, $V(x)=\tfrac{1+b}{2}\log(1+x^{2})$,
$b>0$, has $|V'(x)|\le(1+b)/2$ and polynomial tails. A diffusion
weak Poincaré profile can therefore be transferred using \eqref{met:eq:simpleweak}.
Indeed one can show that for fixed $\sigma,M,a_{0}$ there exist $C,\gamma>0$
such that $\beta(t)\le Ct^{-\gamma}$ for small $t>0$, implying $\beta_{P_{\sigma}}(t)\le C't^{-\gamma}$
for some $C'>0$.
\end{rem}

\begin{rem}
One can replace $q_{\sigma}$ with other positive symmetric $C^{1}$
proposal densities $q$ in the Metropolis kernel. Let
\[
\mathcal{I}_{q}:=\int\nabla\log q(z)\nabla^{\top}\log q(z)\,q(z)\dd z\,,
\]
and assume $0<\|\mathcal{I}_{q}\|_{\mathrm{op}}<\infty,$ then, with
suitable additional conditions, one could establish that e.g. \eqref{met:eq:simplegap}
holds with $\sigma$ replaced by $\|\mathcal{I}_{q}\|_{\mathrm{op}}^{-1/2}$,
that is $J=(\sqrt{\|\mathcal{I}_{q}\|_{\mathrm{op}}/a_{0}}+M)^{2}$.
\end{rem}

\begin{rem}[Globally Lipschitz potentials]
\label{met:rem:bounded-regularity} Theorem~\ref{met:thm:simple}
remains valid if $V:\R^{d}\to\R$ is merely globally Lipschitz with
Lipschitz constant $M$, retaining all other hypotheses. This relaxes
the $C^{1}$ assumption. The density remains positive and continuous,
hence locally bounded above and below, as required by the Sobolev
and approximation arguments in Theorem~\ref{thm:transfer}. Indeed,
$V$ is differentiable almost everywhere and its weak gradient has
norm at most $M$. The weak chain rule for $x\mapsto1\wedge\exp\big(V(x)-V(y)\big)$
gives \eqref{met:eq:simplescore} almost everywhere. The same local
Gaussian envelope justifies weak differentiation under the integral
for every $f\in\Bb$, and the lower bound $a_{\sigma}\ge a_{0}$ permits
the weak quotient rule. Thus the covariance identity, directional
score estimate, and resulting constants are unchanged. 
\end{rem}

The acceptance bound suggested in Theorem~\ref{met:thm:simple} can
deteriorate unnecessarily with dimension. An upper quadratic bound
on the potential gives a more useful estimate.
\begin{lem}[Acceptance from an upper quadratic bound]
\label{met:lem:acceptance} Assume that for some $L\ge0$ and all
$x,z\in\R^{d}$, 
\begin{equation}
V(x+z)-V(x)\le\nabla V(x)\cdot z+\frac{L}{2}|z|^{2}\,.\label{met:eq:taylor}
\end{equation}
Then for every $x\in\R^{d}$,
\begin{equation}
a_{\sigma}(x)\ge\frac{1}{2}(1+L\sigma^{2})^{-d/2}\,.\label{met:eq:acceptance}
\end{equation}
\end{lem}

\begin{proof}
On the half-space $\{z\in\R^{d}:\nabla V(x)\cdot z\le0\}$, $\alpha(x,x+z)\ge\exp(-L|z|^{2}/2)$.
The density $q_{\sigma}(z)\exp(-L|z|^{2}/2)$ is radially symmetric,
so its integral over this half-space is half its total integral when
$\nabla V(x)\ne0$. When the gradient is zero, the half-space is replaced
with $\R^{d}$ and the same lower bound still holds. The total integral
is $(1+L\sigma^{2})^{-d/2}$. 
\end{proof}
\begin{cor}[Product targets in the simple scenario]
\label{met:cor:simpleproduct} Assume that
\begin{enumerate}[label=(\roman*)]
\item $\mu(\dd t)\propto e^{-v(t)}\dd t$ on $\R$ satisfies a Poincaré
inequality on $H^{1}(\mu)$ with constant $C_{\mu}$.
\item $v\in C^{2}$, $|v'|\le B$, and $v''\le L$, where $L\ge0$.
\end{enumerate}
Then, for $\pi=\mu^{\otimes d}$ and $\sigma^{2}=[d(L+B^{2})]^{-1}$,
\begin{equation}
\gap(P_{\sigma})\ge\frac{\exp(-1/2)}{4\bigl[1+C_{\mu}\big(1+\sqrt{2}\exp(1/4)\big)^{2}(L+B^{2})d\bigr]}\,.\label{met:eq:simpleproduct}
\end{equation}
Tensorisation of the Poincaré inequality gives $C_{{\rm P}}=C_{\mu}$
as a valid constant; see Lemma~\ref{met:lem:tensor} for example.
Moreover $|\nabla V|^{2}\le d\cdot B^{2}$ and $\nabla^{2}V\preceq LI_{d}$.
Lemma~\ref{met:lem:acceptance} and $\log(1+r)\le r$ give the uniform
acceptance lower bound $a_{0}=\tfrac{1}{2}\exp(-1/2)$. We now apply
Theorem~\ref{met:thm:simple}. Since $\sigma^{-1}=\sqrt{d(L+B^{2})}$
and $M=\sqrt{d}B\le\sqrt{d(L+B^{2})}$, 
\[
(\sigma^{-1}a_{0}^{-1/2}+M)^{2}\le(1+a_{0}^{-1/2})^{2}d(L+B^{2}).
\]
Substitution into \eqref{met:eq:simplegap}, with $a_{0}^{-1/2}=\sqrt{2}e^{1/4}$,
gives the claim.
\end{cor}

The scaling on $\sigma^{2}$ and resulting dependence on $d$ are
consistent with existing results; see Subsection~\ref{met:sec:isoperimetric-comparison}
for a discussion and comparison with the literature. The role of the
bounded-gradient assumption is not merely to control the expected
acceptance probability. It is also required to control the derivative
of the accepted-move distribution in \eqref{met:eq:simplescore}.
This suggests that removing the bounded-gradient assumptions requires
changing $S(x,\cdot)$ to avoid such a dependence while still capturing
the dynamics of $P_{\sigma}$. The construction in Subsection~\ref{met:sec:general}
achieves this, thanks to the smooth cutoff we now introduce.

\subsection{A general smoothing kernel construction}\label{sec:cutoff}

The main result of this subsection, Proposition~\ref{prop:cutoff},
is motivated by the choice of smoothing kernels of the form $S(x,\dd y)=w_{x}(y)\lambda(\dd y)/m(x)$
with $w_{x}(y)=q(x,y)\cdot\psi\circ T(x,y)$ for $q(x,\cdot)$ a probability
density, $T\colon\R^{d}\times\R^{d}\rightarrow\R$ and $\psi:\R\to[0,1]$.
We then aim to apply Lemma~\ref{lem:differentiation} in order to
establish the properties of $\nabla Sf(x)$ in Theorem~\ref{thm:transfer}.
The role of $T$ is to encode the local geometry (e.g. moving boundaries)
of $P$ not captured by the approximation $q(x,\cdot)$, in a smooth
way, while the cutoff function $\psi$ can be thought of as a smooth
approximation of $\ind_{\{T(x,\cdot)<c\}}$ for some constant $c$.
In the Metropolis scenario $q=q_{\tau}$ remains its proposal distribution,
but rescaled, while $\psi\circ T$ provides a smooth and tractable
approximation of the troublesome acceptance probability. We will see
that this construction is also useful for the simpler scenario where
$P$ dominates a ball random walk i.e. for any $(x,A)\in\R^{d}\times\mathcal{B}(\R^{d})$,
$P(x,A)\geq C\cdot|A\cap B(x,r)|$ for some $r,C>0$. Here one may
define the smooth function
\[
T(x,y)=\frac{|y-x|^{2}-r^{2}}{\varepsilon}\,,
\]
and choose $\psi$ such that
\[
\psi\circ T(x,y)=\begin{cases}
1, & |y-x|^{2}\leq r^{2}-\varepsilon,\\
\text{a value in \ensuremath{(0,1)}}, & r^{2}-\varepsilon<|y-x|^{2}<r^{2}\,\\
0, & |y-x|^{2}\geq r^{2}.
\end{cases}
\]
that is we introduce a smooth approximation of the indicator function
$\ind_{\{|y-x|\leq r\}}$ in a normalised form, in the sense that
$\psi\circ T(x,y)>0\iff T(x,y)<0$. This implies in particular that
for any $(x,A)\in\R^{d}\times\mathcal{B}(\R^{d})$, $S(x,A\cap\{y\in\R^{d}\colon T(x,y)\geq0\})=0$,
even though we may have $P(x,A\cap\{y\in\R^{d}\colon T(x,y)\geq0\})>0$.
The width $0<\varepsilon<r^{2}$ guarantees a nonempty plateau.

With this construction Lemma~\ref{lem:differentiation} applies provided
its local integrability and normalisation bounds hold and $s_{x}\in L^{2}(S(x,\cdot);\R^{d})$
for Lebesgue-almost every $x\in\R^{d}$. This leads to \eqref{eq:cutoff-score},
which should be compared to \eqref{met:eq:simplescore} for which
boundedness of $\nabla V$ played an essential role in checking integrability.
The resulting bound \eqref{eq:cutoff-integrability} gives a direct
way to check this property. Uniform bounds on the score directional
second moments also bound the directional variances in \eqref{eq:directional-score}.
In what follows $T\colon\R^{d}\rightarrow\R$ should be thought of
as $x\mapsto T(x,y)$ for $y\in\R^{d}$ fixed.
\begin{prop}[A reusable cutoff]
\label{prop:cutoff} Define $\psi:\R\to[0,1]$ by 
\begin{equation}
\psi(t)=\begin{cases}
1, & t\leq-1,\\
\sin^{2}(\pi t/2), & -1<t<0,\\
0, & t\geq0\,,
\end{cases}\label{eq:psi}
\end{equation}
and assume that for $U\subset\R^{d}$ an open set, $T\in C^{1}(U;\R)$
and $q\in C^{1}(U;(0,\infty))$. Then,
\begin{enumerate}[label=(\alph*)]
\item $\psi\in C^{1}(\R)$ is nonincreasing, and, with the quotient defined
to be zero wherever $\psi=0$, 
\begin{equation}
\frac{\psi'(t)^{2}}{\psi(t)}=\pi^{2}\cos^{2}(\pi t/2)\ind_{\{-1<t<0\}}\leq\pi^{2},\qquad t\in\R\,.\label{eq:psi-score}
\end{equation}
\item The function $\chi:=\psi\circ T$ belongs to $C^{1}(U;[0,1])$, and
for every unit vector $u\in\R^{d}$, 
\begin{equation}
\partial_{u}\chi=\psi'(T)\partial_{u}T,\qquad\frac{|\partial_{u}\chi|^{2}}{\chi}\leq\pi^{2}|\partial_{u}T|^{2}\,,\label{eq:composed-score}
\end{equation}
where the quotient and $\nabla\chi$ are set to zero on the zero set
$\{\chi=0\}$. The analogous gradient bound is $|\nabla\chi|^{2}/\chi\leq\pi^{2}|\nabla T|^{2}$.
\item The function $w=q\cdot\chi$ belongs to $C^{1}(U;[0,\infty))$ and
satisfies $\nabla w=w\cdot s$ on $U$, including on the zero set,
with $s:U\to\R^{d}$ the Borel field 
\begin{equation}
s(x)=\begin{cases}
{\displaystyle \nabla\log q(x)+\frac{\psi'\circ T(x)}{\psi\circ T(x)}\nabla T(x),} & \chi(x)>0\,,\\[5pt]
0, & \chi(x)=0\,.
\end{cases}\label{eq:cutoff-score}
\end{equation}
 Moreover, for every unit vector $u\in\R^{d}$, 
\begin{equation}
w\cdot|u\cdot s|^{2}\leq2q\chi|u\cdot\nabla\log q|^{2}+2\pi^{2}q|u\cdot\nabla T|^{2}.\label{eq:cutoff-integrability}
\end{equation}
\end{enumerate}
\end{prop}

\begin{proof}
For $-1<t<0$, $\psi'(t)=\pi\sin(\pi t/2)\cos(\pi t/2)$. This derivative
is nonpositive and tends to zero at both endpoints. It therefore joins
continuously to the zero derivative of the constant pieces. On the
open transition interval, $\psi'(t)^{2}/\psi(t)=\pi^{2}\cos^{2}(\pi t/2)$;
outside it the quotient is zero under the stated convention. This
proves \eqref{eq:psi-score}. The quotient need not be continuous
at $t=0$; only its pointwise bound is used. The ordinary chain rule
gives $\nabla\chi=\psi'(T)\cdot\nabla T$. If $\chi(x)=0$, then $T(x)\geq0$
and $\psi'\circ T(x)=0$, so $\nabla\chi(x)=0$. Multiplying \eqref{eq:psi-score}
by $|\partial_{u}T|^{2}$ or $|\nabla T|^{2}$ proves the bounds for
$\chi$. Where $\chi>0$, the product rule gives $\nabla w=w\cdot[\nabla\log q+(\psi'(T)/\psi(T))\nabla T]$.
Where $\chi=0$, both terms of $\nabla w=\chi\cdot\nabla q+q\cdot\nabla\chi$
vanish. Thus the field \eqref{eq:cutoff-score} gives $\nabla w=w\cdot s$
everywhere. Finally, on $\{\chi>0\}$, the elementary inequality $(a+b)^{2}\leq2a^{2}+2b^{2}$
for real $a,b$ gives for $u\in\R^{d}$ 
\[
w\cdot|u\cdot s|^{2}\leq2q\cdot\chi\cdot|u\cdot\nabla\log q|^{2}+2q\frac{\psi'(T)^{2}}{\psi(T)}|u\cdot\nabla T|^{2}\,,
\]
and \eqref{eq:cutoff-integrability} on $\{\chi>0\}$ follows from
\eqref{eq:psi-score}. On $\{\chi=0\}$ the left-hand side of this
inequality is zero and the proposed upper bound is nonnegative, completing
the proof. 
\end{proof}
\begin{rem}
The chain-rule conclusions for $\chi$ remain valid almost everywhere
if $T:U\to\R$ is only locally Lipschitz. Then $\chi$ is locally
Lipschitz, and all derivatives are weak derivatives. With $q\in C^{1}\big(U;(0,\infty)\big)$,
the corresponding product and score bounds also hold almost everywhere,
using a Borel version of $\nabla T$.
\end{rem}

\subsection{Globally Lipschitz gradient scenario }\label{met:sec:general}

In this subsection we apply our results to the scenario where $\nabla V$
may be unbounded and satisfies a global Lipschitz constraint. As we
shall see this extends the scope of existing results on scaling properties
of Metropolis beyond the log-concave scenario. We frame our results
assuming $V\in C^{2}(\R^{d})$ for presentational simplicity, but
this assumption can be weakened, see Remark~\ref{met:rem:lipschitz-regularity}.
\begin{thm}
\label{met:thm:general} Assume that \eqref{eq:reference-strong}
holds and assume $V\in C^{2}(\R^{d})$ satisfies 
\begin{equation}
\underline{L}I_{d}\preceq\nabla^{2}V(x)\preceq\bar{L}I_{d},\qquad x\in\R^{d}\,,\label{met:eq:hessian}
\end{equation}
where $\underline{L}\le\bar{L}$ are finite constants. With $L:=|\underline{L}|\vee|\bar{L}|>0$
we therefore have $\sup_{x\in\R^{d}}\|\nabla^{2}V(x)\|_{{\rm op}}\le L$.
With $\varphi$ as in Subsection~\ref{subsec:notation} and $\psi$
the cutoff \eqref{eq:psi}, define \textup{for $u\ge0$}
\[
m_{*}:=\int_{\R}\psi(t)\varphi(t)\dd t\,,\quad\Upsilon(u):=u^{2}+\left(1+\frac{2u}{3\sqrt{3}}\right)^{2}\,,\quad C_{u}:=\bigl(1+\pi\sqrt{\Upsilon(u)}\bigr)^{2}\,,
\]
and set for any $\sigma^{2}>0$, 
\begin{equation}
\tau^{2}:=\frac{\sigma^{2}}{1+L\sigma^{2}}\,,\qquad s:=L\tau^{2}\in(0,1)\,,\qquad c_{*}:=\frac{m_{*}^{2}}{2eC_{1}}\,.\label{eq:met-def-tau}
\end{equation}
Then, for any $\sigma^{2}>0$,
\begin{enumerate}[label=(\alph*)]
\item 
\begin{align}
\gap(P_{\sigma}) & \ge\frac{m_{*}^{2}}{2e}\left(\frac{\tau}{\sigma}\right)^{d}\frac{\tau^{2}}{m_{*}\tau^{2}+C_{s}C_{{\rm P}}}\ge c_{*}(1+L\sigma^{2})^{-d/2}\frac{\sigma^{2}}{C_{{\rm P}}(1+L\sigma^{2})+\sigma^{2}}\,,\label{met:eq:exactgeneral}
\end{align}
\item in particular, with $\sigma^{2}=(Ld)^{-1}$, 
\begin{equation}
\gap(P_{\sigma})\ge\frac{c_{*}e^{-1/2}}{1+C_{{\rm P}}L(d+1)}\,.\label{met:eq:dimension}
\end{equation}
\end{enumerate}
\end{thm}

We remark that the lower bound in \eqref{met:eq:hessian} is required
in Lemma~\ref{met:lem:mass} but that the upper bound is sufficient
to control the acceptance ratio (Lemma~\ref{met:lem:acceptance}).
The constant $c_{*}$ is independent of the proposal scale as we use
$C_{s}\leq C_{1}$ as a uniform bound. Retaining $C_{s}$ instead
of $C_{1}$ can improve the last inequality in \eqref{met:eq:exactgeneral}
by replacing $c_{*}$ with $m_{*}^{2}/(2eC_{s})$. In Subsection~\ref{met:sec:isoperimetric-comparison},
where we compare our results with the literature, we consider $\sigma^{2}=t/(Ld)$
for fixed $t>0$, so that $s=t/(d+t)$, and retain $C_{s}$ when evaluating
the scale-dependent bound. Appendix~\ref{app:metropolis-comparison}
records a slight improvement on the constants obtained in the theorem,
brought by the introduction of symmetry in the quadratic form comparison;
see the discussion in Subsection~\ref{met:subsubsec:auxiliary-construction}.
We prove the theorem above in three steps, but first explain the motivation
for the choice of smoothing kernel within the framework of Subsection~\ref{sec:cutoff}.

\subsubsection{Construction of the smoothing kernel}\label{met:subsubsec:auxiliary-construction}

Our smoothing auxiliary kernel follows the strategy outlined in Subsection~\ref{sec:cutoff}
with the constraint that it should be sufficiently informative about
where the sub-stochastic kernel $A_{\sigma}(x,\dd y)=q_{\sigma}(y-x)\alpha(x,y)\dd y$
in \eqref{met:eq:flow} puts mass. In the bounded gradient scenario
of Subsection~\ref{met:sec:simple} it was sufficient to take the
normalised version of $A_{\sigma}(x,\dd y)$, the jump chain kernel.
Here, with the cutoff $\psi$ from Proposition~\ref{prop:cutoff}
and $\tau>0$ as in \eqref{eq:met-def-tau} for each $x,y\in\R^{d}$,
define $w_{x}(y)=q_{\tau}(y-x)\cdot\psi\circ T(x,y)$ with
\begin{gather}
\begin{aligned}T(x,y) & =\frac{\nabla V(x)\cdot(y-x)-1}{(1+\tau^{2}|\nabla V(x)|^{2})^{1/2}}\,,\end{aligned}
\label{met:eq:definitions}
\end{gather}
and the averaging kernel $S(x,\dd y)=w_{x}(y)\dd y/m(x)$. Sampling
from $S(x,\cdot)$ can be interpreted as a rejection sampling algorithm
of proposal $q_{\tau}(\cdot)$ and acceptance probability $\psi\circ T(x,y)$.
To interpret the construction, recall that Metropolis always accepts
proposals in $\mathcal{A}(x):=\{y\in\R^{d}:V(y)-V(x)\le0\}$ and may
accept proposals in $\mathcal{A}(x)^{\complement}$, where rejection
is possible, but the acceptance probability $\exp\big(-[V(y)-V(x)]\big)$
remains positive. The half-space $\mathcal{A}'(x):=\{y\in\R^{d}:\nabla V(x)\cdot(y-x)\leq0\}$
provides a first-order approximation of $\mathcal{A}(x)$, in the
sense that $V(y)-V(x)=\nabla V(x)\cdot(y-x)+O(|x-y|^{2})$. With its
rejection sampling interpretation in mind, $S(x,\cdot)$ may return
the proposals from $q_{\tau}(\cdot)$ falling in $\mathcal{A}''(x):=\{y\in\R^{d}:\nabla V(x)\cdot(y-x)<1\}$
with positive probability and null probability otherwise. The smaller
Gaussian variance $\tau^{2}$ accounts for the second order term omitted
in the expansion of $V(y)-V(x)$, as quantified in Lemma~\ref{met:lem:mass}.
The choice of $\mathcal{A}''(x)$ may be surprising for two reasons.
First it is heavily skewed towards decreasing the linearised potential,
ignoring proposals falling in $\mathcal{A}''(x)^{\complement}$ even
though we have $\alpha(x,y)>0$ for $y\in\mathcal{A}''(x)^{\complement}$.
The smoother $S(x,\cdot)$ may therefore miss important features of
$P_{\sigma}$. However, intuitively, reversibility of $P_{\sigma}$
limits the loss since
\begin{align*}
\int\ind\{V(y)-V(x)<0\}\big[f(y)-f(x)\big]^{2}\alpha(x,y)\pi(\dd x)q_{\sigma}(y-x)\dd y\\
=\int\ind\{V(y)-V(x)>0\}\big[f(y)-f(x)\big]^{2} & \alpha(x,y)\pi(\dd x)q_{\sigma}(y-x)\dd y\,.
\end{align*}
We have checked this in Proposition~\ref{met:prop:sharper-comparison}
in Appendix~\ref{app:metropolis-comparison} where we show how symmetry
can be introduced in the quadratic form and marginal gains quantified
(Remark~\ref{met:rem:comparison-gain}), at the expense of a longer
argument. In addition, in numerous scenarios $A_{\sigma}\big(x,\mathcal{A}''(x)^{\complement}\big)$
may simply vanish as $|x|\rightarrow\infty$ due to the divergence
of the gradient. This leads to the second surprising fact as one may
therefore wonder why choosing $\mathcal{A}''(x)$ instead of $\mathcal{A}'(x)$
as support of $S(x,\cdot)$. The role of this margin is to prevent
degeneracies near critical points where $\nabla V(x)=0$ would otherwise
imply, with $T_{0}(x,y):=\nabla V(x)\cdot(y-x)/(1+\tau^{2}|\nabla V(x)|^{2})^{1/2}$,
$\psi\circ T_{0}(x,y)=0$, hence $m(x)=0$ and $S(x,\cdot)$ would
not be defined. In addition domination of $S(x,\cdot)$ by $P_{\sigma}(x,\cdot)$
may not be possible in a neighbourhood of such points. With the choice
made above, $\nabla V(x)=0$ implies $\psi\circ T(x,y)=\psi(-1)=1$
and the issue disappears. For any $\varsigma>0$, $\psi(-\varsigma)>0$
and the choice $\varsigma=1$ is arbitrary.

Application of Proposition~\ref{prop:cutoff} requires control of
$x\mapsto\nabla_{x}T(x,y)$, and continuity on $\R^{d}$ suggests
possible issues at infinity. Fix $\tau>0$ and an increment $v\in\R^{d}\setminus\{0\}$,
it is then interesting to note that, as $\tau|\nabla V(x)|\rightarrow\infty$,
\[
T(x,x+\tau v)\approx\frac{\nabla V(x)}{|\nabla V(x)|}\cdot v\,.
\]
$T$ is therefore a smoothed version of the purely directional decision
rule $\tilde{T}(x,x+\tau v)=n(x)\cdot v$, $n(x)=\nabla V(x)/|\nabla V(x)|$,
which is linear in $v$. Apart from issues with regions where $\nabla V(x)$
vanishes, which the smoothing addresses, classical differentiation
of unit length fields yields
\[
\nabla_{x}\!\left(\frac{\nabla V}{|\nabla V|}\right)(x)=\big(I_{d}-n(x)n(x)^{\top}\big)\frac{\nabla^{2}V(x)}{|\nabla V(x)|}\,,\qquad\nabla V(x)\ne0\,.
\]
Together with the Hessian bound, the dependence on the gradient direction
suggests that the score estimate may remain uniform even when $|\nabla V(x)|$
is unbounded. Lemma~\ref{met:lem:scoregeneral} establishes that
this is indeed the case.

\subsubsection{Quadratic form-comparison}

We now establish the mass and domination estimates used in the theorem.
\begin{lem}[Uniform mass and domination]
\label{met:lem:mass} Under the assumptions of Theorem~\ref{met:thm:general},
consider the kernel constructed in \eqref{met:eq:definitions}. Then,
for every $x\in\R^{d}$, 
\begin{equation}
m(x)\ge m_{*},\qquad S(x,\dd y)\le D\cdot A_{\sigma}(x,\dd y),\qquad D=\frac{e}{m_{*}}\left(\frac{\sigma}{\tau}\right)^{d}.\label{met:eq:massdom}
\end{equation}
\end{lem}

\begin{proof}
Write $r=\tau|\nabla V(x)|$ and $b=\sqrt{1+r^{2}}$. For $Y-x\sim\mathcal{N}(0,\tau^{2}I_{d})$,
the variable $T(x,Y)$ has the distribution of $(r\xi-1)/b$, where
$\xi\sim\mathcal{N}(0,1)$; this also holds when $r=0$. We claim
that 
\[
\psi\!\left(\frac{r\xi-1}{b}\right)\ge\psi(\xi)\qquad\text{for every }\xi\in\R.
\]
If $\xi\le-1$, then $(r\xi-1)/b\le-(r+1)/b\le-1$, and both cutoff
values equal one. If $\xi\ge-1$, then 
\[
\frac{r\xi-1}{b}-\xi=\frac{(r-b)\xi-1}{b}\le\frac{b-r-1}{b}\le0,
\]
because $b-r=(b+r)^{-1}\le1$. Since $\psi$ is nonincreasing, the
claim follows. Taking expectations gives $m(x)\ge m_{*}$. Moreover
$(r\xi-1)/\sqrt{1+r^{2}}\to\xi$ as $r\to\infty$, so bounded convergence
shows that $m_{*}$ is the infimum of the normalizing mass over all
$r\ge0$. For a particular target, the infimum over $x\in\R^{d}$
can be larger if its gradient is bounded. Whenever $w_{x}(y)>0$,
putting $z=y-x$ gives $\nabla V(x)\cdot z<1$. The upper Taylor bound
implied by \eqref{met:eq:hessian} yields 
\[
V(y)-V(x)\le1+\tfrac{L}{2}|z|^{2},\qquad\alpha(x,y)\ge e^{-1}e^{-L|z|^{2}/2}.
\]
By the definition of $\tau$, 
\begin{equation}
q_{\sigma}(z)e^{-L|z|^{2}/2}=\left(\frac{\tau}{\sigma}\right)^{d}q_{\tau}(z).\label{met:eq:gaussianidentity}
\end{equation}
Consequently, on the support of $w_{x}$, $q_{\tau}(z)\le e(\sigma/\tau)^{d}q_{\sigma}(z)\alpha(x,y)$.
Now use Proposition~\ref{prop:cutoff} and $m(x)\ge m_{*}$. 
\end{proof}

\subsubsection{Directional derivative estimate}
\begin{lem}[Score bound without a bound on the gradient]
\label{met:lem:scoregeneral} Under the assumptions of Theorem~\ref{met:thm:general},
consider the kernel constructed in \eqref{met:eq:definitions}. Then
the hypotheses \eqref{eq:covariance-identity}--\eqref{eq:directional-score}
hold with 
\begin{equation}
J=\frac{C_{s}}{m_{*}\tau^{2}},\qquad s=L\tau^{2}\,.\label{met:eq:Jgeneral}
\end{equation}
\end{lem}

\begin{proof}
Fix $y\in\R^{d}$ and for any $x\in\R^{d}$ let $z=y-x$. All derivatives
in this proof are taken with respect to $x$. For $u\in\R^{d}$ a
unit vector and $b:=(1+\tau^{2}|\nabla V(x)|^{2})^{1/2}$, the corresponding
directional derivative of $x\mapsto T(x,y)$ is
\begin{equation}
\begin{aligned}\partial_{u,x}T(x,y) & =\frac{\big(\nabla^{2}V(x)u\big)\cdot z-\nabla V(x)\cdot u}{b}\\
 & \quad-\frac{\tau^{2}\big(\nabla V(x)\cdot\nabla^{2}V(x)u\big)\big(\nabla V(x)\cdot z-1\big)}{b^{3}}=\zeta\cdot z+\eta\,,
\end{aligned}
\label{met:eq:dt}
\end{equation}
where 
\begin{align*}
\zeta & =\frac{1}{b}\left(I_{d}-\frac{\tau^{2}\nabla V(x)(\nabla V(x))^{\mathsf{T}}}{b^{2}}\right)\nabla^{2}V(x)u\,,\\
\eta & =-\frac{\nabla V(x)\cdot u}{b}+\frac{\tau^{2}\nabla V(x)\cdot\nabla^{2}V(x)u}{b^{3}}\,.
\end{align*}
The matrix in parentheses has operator norm at most one. Since $b\ge1$,
we have $|\zeta|\le L$. Also, since $r\mapsto r(1+r^{2})^{-3/2}$
attains its maximum $2/(3\sqrt{3})$ at $r=2^{-1/2}$, and by identifying
$r=\tau|\nabla V(x)|$,
\[
\frac{|\nabla V(x)|}{b}\le\frac{1}{\tau},\qquad\frac{\tau^{2}|\nabla V(x)\cdot\nabla^{2}V(x)u|}{b^{3}}\le\tau L\frac{r}{(1+r^{2})^{3/2}}\le\frac{2\tau L}{3\sqrt{3}}\,.
\]
Hence $|\eta|\le(1+2s/(3\sqrt{3}))/\tau$. Since $\tau^{2}L^{2}=s^{2}/\tau^{2}$,
for $Z\sim\mathcal{N}(0,\tau^{2}I_{d})$, 
\begin{equation}
\mathbb{E}\left[\left(\left.\partial_{u,x}T(x,y)\right|_{y=x+Z}\right)^{2}\right]=\tau^{2}|\zeta|^{2}+\eta^{2}\le\frac{\Upsilon(s)}{\tau^{2}}\,.\label{met:eq:dtmoment}
\end{equation}
On $\{w_{x}(y)>0\}$ the unnormalised score is 
\[
s_{x}(y)=\frac{z}{\tau^{2}}+\frac{\psi'}{\psi}\circ T(x,y)\nabla_{x}T(x,y)\,.
\]
Define it to be zero on the zero set of $w_{x}$. Minkowski's inequality
in $L^{2}(w_{x}(y)\dd y)$, Proposition~\ref{prop:cutoff}, \eqref{met:eq:dtmoment},
and $m(x)\ge m_{*}$ give 
\begin{align*}
\mathbb{E}_{S(x,\cdot)}[(u\cdot s_{x})^{2}]^{1/2} & \le m(x)^{-1/2}\left\{ \left(\int q_{\tau}(z)\psi\circ T(x,x+z)\frac{(u\cdot z)^{2}}{\tau^{4}}\dd z\right)^{1/2}\right.\\
 & \hspace{4em}\left.+\left(\int q_{\tau}(z)\frac{(\psi')^{2}}{\psi}\circ T(x,x+z)\cdot\big((\partial_{u,x}T)(x,x+z)\big)^{2}\dd z\right)^{1/2}\right\} \\
 & \le m_{*}^{-1/2}\,\frac{1+\pi\Upsilon(s)^{1/2}}{\tau}\,.
\end{align*}
Squaring gives $\mathbb{E}_{S(x,\cdot)}[(u\cdot s_{x})^{2}]\le C_{s}/(m_{*}\tau^{2})$.

It remains to justify differentiation. By Proposition~\ref{prop:cutoff},
the map $(x,y)\mapsto w_{x}(y)$ is $C^{1}$ and satisfies $\nabla_{x}w_{x}=w_{x}s_{x}$,
including on its zero set. On compact sets of $x$, $\nabla V(x)$
and $\nabla^{2}V(x)$ are bounded, $b\ge1$, and the derivatives of
$w_{x}$ are dominated by an integrable Gaussian envelope times a
polynomial of degree at most one in $|y|$. Thus for $f\in\Bb$, both
$\int f(y)w_{x}(y)\dd y$ and $m(x)$ can be differentiated under
the integral. The quotient rule is valid since $m(x)\ge m_{*}$. Lemma~\ref{lem:differentiation}
therefore proves the required covariance identity. 
\end{proof}

\subsubsection{Proof of Theorem~\ref{met:thm:general}}
\begin{proof}[Proof of Theorem~\ref{met:thm:general}]
 Apply Theorem~\ref{thm:transfer} with the values of $D$ and $J$
in Lemmas~\ref{met:lem:mass} and \ref{met:lem:scoregeneral}. This
gives 
\[
\gap(P_{\sigma})\ge\left\{ \frac{2e}{m_{*}}\left(\frac{\sigma}{\tau}\right)^{d}\left(1+\frac{C_{{\rm P}}C_{s}}{m_{*}\tau^{2}}\right)\right\} ^{-1},
\]
which is \eqref{met:eq:exactgeneral}. Since $\Upsilon$ is increasing
on $[0,1]$, we have $m_{*}\le1\le C_{s}\le C_{1}$. Therefore 
\[
m_{*}\tau^{2}+C_{s}C_{{\rm P}}\le C_{s}(\tau^{2}+C_{{\rm P}})\le C_{1}(\tau^{2}+C_{{\rm P}})\,,
\]
which gives \eqref{met:eq:exactgeneral} and its scale-dependent refinement.
At $\sigma^{2}=1/(Ld)$, 
\[
\tau^{2}=\frac{1}{L(d+1)},\qquad\left(\frac{\tau}{\sigma}\right)^{d}=(1+1/d)^{-d/2}\ge e^{-1/2}\,.
\]
Substitution proves \eqref{met:eq:dimension}. 
\end{proof}
\begin{rem}[Globally Lipschitz gradients]
\label{met:rem:lipschitz-regularity} Theorem~\ref{met:thm:general}
remains valid for $V\in C^{1}(\R^{d})$ with globally $L$-Lipschitz
gradient, without assuming $V\in C^{2}$. Such a potential belongs
to $C_{{\rm loc}}^{1,1}(\R^{d})$, the space of continuously differentiable
functions whose gradient is locally Lipschitz. All other hypotheses
and constants are unchanged. To see this, the weak derivative $H$
of $\nabla V$ is symmetric almost everywhere and satisfies $\|H\|_{{\rm op}}\le L$.
The bound 
\[
V(x+z)-V(x)-\nabla V(x)\cdot z=\int_{0}^{1}(\nabla V(x+tz)-\nabla V(x))\cdot z\,\dd t\le\tfrac{L}{2}|z|^{2}
\]
holds for every $x,z\in\R^{d}$, so Lemma~\ref{met:lem:mass} still
holds pointwise. For each fixed $y$, the constructed $w_{x}(y)$
is locally Lipschitz in $x$. The weak chain and product rules give
\eqref{met:eq:dt} almost everywhere, with the same local Gaussian
integrability. Lemma~\ref{lem:differentiation} therefore applies
to $f\in\Bb$, since $m(x)\ge m_{*}$. The score calculation in Lemma~\ref{met:lem:scoregeneral}
and the transfer argument remain valid. 
\end{rem}

\subsection{Product densities, strong convexity, and small-step bounds }\label{met:sec:products}
\begin{lem}[Poincaré tensorisation]
\label{met:lem:tensor} Assume that $\mu$ on $\R$ has a continuous,
strictly positive density and satisfies a Poincaré inequality with
constant $C_{\mu}$. Then
\begin{enumerate}[label=(\roman*)]
\item $\mu^{\otimes d}$ satisfies \eqref{eq:reference-strong} with $C_{{\rm P}}=C_{\mu}$.
\item If $C_{\mu}$ is optimal, so is this product constant.
\end{enumerate}
\end{lem}

\begin{proof}
In this proof write $\pi=\mu^{\otimes d}$. Let $f\in C_{c}^{\infty}(\R^{d})$,
then tensorisation implies $\Var_{\pi}(f)\leq C_{\mu}\int|\nabla f|^{2}\dd\pi$
\citep[Section 4.3, Proposition 4.3.1]{BGL}. Since the product density
is continuous and strictly positive, Lemma~\ref{lem:smooth-approximation}(c)
gives density of $C_{c}^{\infty}(\R^{d})$ in $H^{1}(\pi)$. Passing
to the limit in variance and diffusion energy extends the inequality
to every $f\in H^{1}(\pi)$. Testing functions of a single coordinate
proves optimality when $C_{\mu}$ is the optimal one-dimensional constant. 
\end{proof}
\begin{cor}[Products with unbounded gradients]
\label{met:cor:product} Assume that $\mu(\dd t)\propto e^{-v(t)}\dd t$
has Poincaré constant $C_{\mu}$, with $v\in C^{2}(\R)$ and $\underline{L}\le v''\le\bar{L}$,
and $L:=\max\{|\underline{L}|,|\bar{L}|\}>0$. Then for the product
target $\mu^{\otimes d}$ and proposal variance $\sigma^{2}=1/(Ld)$,
\[
\gap(P_{\sigma})\ge\frac{c_{*}e^{-1/2}}{1+C_{\mu}L(d+1)}\,.
\]
Thus for a fixed marginal the gap is bounded below by a positive constant
times $d^{-1}$, without the need for $v'$ to be bounded.
\end{cor}

\begin{proof}
For $V(x)=\sum_{i}v(x_{i})$, the Hessian is diagonal with operator
norm at most $L$. Apply Lemma~\ref{met:lem:tensor} and Theorem~\ref{met:thm:general}. 
\end{proof}
\begin{cor}[Strongly convex targets]
\label{met:cor:convex} Assume that $V\in C^{2}(\R^{d})$ and $\underline{L}I_{d}\preceq\nabla^{2}V\preceq\bar{L}I_{d}$
for $0<\underline{L}\le\bar{L}$. Then, with $\sigma^{2}=1/(\bar{L}d)$,
\[
\gap(P_{\sigma})\ge\frac{c_{*}e^{-1/2}}{1+(\bar{L}/\underline{L})(d+1)}\,.
\]
\end{cor}

\begin{proof}
From curvature criterion for the diffusion Poincaré inequality one
may take $C_{{\rm P}}=1/\underline{L}$; see \citet{BGL}. Theorem~\ref{met:thm:general}
applies. 
\end{proof}
\begin{rem}[Matching upper bound]
\label{met:rem:dimension-order} In \citet[Lemma~47]{ALPW} it is
proved that, for a $C^{2}(\R^{d})$ potential with globally $L$-Lipschitz
gradient and Gaussian proposal variance $\sigma^{2}$, one has 
\[
\gap(P_{\sigma})\le\frac{L\sigma^{2}}{2}\,.
\]
This result does not require strong convexity as it relies on linear
test functions, the variational characterisation of the gap and a
Cramér--Rao lower bound on their variance. Therefore, setting $\sigma^{2}=1/(Ld)$
in this upper bound and combining with \eqref{met:eq:dimension} we
obtain
\[
\frac{c_{*}e^{-1/2}}{1+C_{{\rm P}}L(d+1)}\le\gap(P_{\sigma})\le\frac{1}{2d}\,.
\]
In the product scenario, when the marginal $\mu$ is fixed, $C_{{\rm P}}=C_{\mu}$
and $L$ do not depend on $d$. Since $1+C_{\mu}L(d+1)\le(1+2C_{\mu}L)d$
for $d\ge1$, we conclude that the spectral gap vanishes at a rate
$d^{-1}$ with the dimension. Appendix~\ref{met:sec:twosided} gives
a reverse comparison, again not requiring convexity, in terms of the
optimal diffusion Poincaré constant and obtains two-sided bounds beyond
the product setting. 
\end{rem}

\begin{rem}[Small steps]
 For fixed $d,L,C_{{\rm P}}$, \eqref{met:eq:exactgeneral} has order
$\sigma^{2}/C_{{\rm P}}$ as $\sigma\downarrow0$, which corresponds
to the diffusion timescale as follows. Assuming that for $\sigma^{2}>0$,
and a smooth function $f$, the expansion $P_{\sigma}f-f=\nicefrac{\sigma^{2}}{2}\cdot\mathcal{L}f+o(\sigma^{2})$
holds then we may obtain $\mathcal{E}_{P_{\sigma}}(f)\approx\nicefrac{\sigma^{2}}{2}\cdot\cD(f)$,
with $\cD(f)$ the Dirichlet form of the Langevin diffusion. A Poissonised
Metropolis should therefore have rate $\nicefrac{2}{\sigma^{2}}$
to approximate its associated diffusion (see also Section~\ref{sec:discussion}
for a discussion of the diffusion timescale). 
\end{rem}

The following consequence records a range in which the dimension-dependent
factor in the gap bound remains uniformly controlled.
\begin{cor}[A uniform small-step formulation]
\label{met:cor:comparison} Assume that the hypotheses of Theorem~\ref{met:thm:general}
hold and $b>0$ is fixed. Then whenever $Ld\sigma^{2}\le b$, 
\begin{equation}
\gap(P_{\sigma})\ge c_{b}\frac{\sigma^{2}}{C_{{\rm P}}+\sigma^{2}},\qquad c_{b}=\frac{c_{*}e^{-b/2}}{1+b}\,.\label{met:eq:discussionours}
\end{equation}
\end{cor}

\begin{proof}
In \eqref{met:eq:exactgeneral}, $(1+L\sigma^{2})^{-d/2}\ge e^{-Ld\sigma^{2}/2}\ge e^{-b/2}$
and $C_{{\rm P}}(1+L\sigma^{2})+\sigma^{2}\le(1+b)(C_{{\rm P}}+\sigma^{2})$.
Substitute these estimates. 
\end{proof}
The constant is explicit and depends only on the fixed bound $b$;
the dependence on $C_{{\rm P}},L,d$ is retained in the displayed
expressions.

\subsection{Comparison with earlier work }\label{met:sec:isoperimetric-comparison}

In what follows we use that, numerically, $m_{*}\approx0.312609$,
$C_{1}\approx40.532$ and $c_{*}\approx4.43486\times10^{-4}$. For
$\underline{L}I_{d}\preceq\nabla^{2}V\preceq\bar{L}I_{d}$ with $0<\underline{L}\le\bar{L}$,
put $\kappa=\bar{L}/\underline{L}$. \citet[Theorem~1]{ALPW} and
\eqref{met:eq:exactgeneral}, using the choice $C_{{\rm P}}=\underline{L}^{-1}$,
respectively give the right spectral gap lower bounds
\begin{align*}
B_{{\rm ALPW}}(\sigma) & =C_{{\rm ALPW}}\underline{L}\sigma^{2}e^{-2\bar{L}d\sigma^{2}}\,, & C_{{\rm ALPW}} & =1.972\times10^{-4}\,,\\
B_{{\rm trf}}(\sigma) & =c_{*}\underline{L}\sigma^{2}\frac{(1+\bar{L}\sigma^{2})^{-d/2}}{1+(\bar{L}+\underline{L})\sigma^{2}}\,, & c_{*} & \simeq4.43486\times10^{-4}\,.
\end{align*}
The transfer bound exceeds the displayed bound in \citet{ALPW} uniformly,
\[
\frac{B_{{\rm trf}}(\sigma)}{B_{{\rm ALPW}}(\sigma)}\ge\frac{c_{*}}{C_{{\rm ALPW}}}\frac{e^{3du/2}}{1+2u}\ge\frac{3e^{1/4}}{4}\frac{c_{*}}{C_{{\rm ALPW}}}>2.16\,,
\]
where we have used that, with $u=\bar{L}\sigma^{2}$, $(1+u)^{-d/2}\ge e^{-du/2}$,
$\bar{L}\geq\underline{L}$ and the minimum of $e^{3u/2}/(1+2u)$
is $3e^{1/4}/4$ at $u=1/6$. For the sharper scale dependent version
of $B_{{\rm trf}}$, replace $c_{*}$ by $m_{*}^{2}/(2eC_{s})$ as
explained after Theorem~\ref{met:thm:general}. As $d\to\infty$
with $t=\bar{L}d\sigma^{2}>0$ and $\kappa$ fixed, $s=t/(d+t)\to0$
and the leading coefficient multiplying $(\kappa d)^{-1}$ is $c_{\infty}te^{-t/2}$,
where 
\[
c_{\infty}=\frac{m_{*}^{2}}{2e(1+\pi)^{2}}\simeq1.04795\times10^{-3}\,.
\]
The coefficient corresponding to the bound in \citet{ALPW} is $C_{{\rm ALPW}}te^{-2t}$.
Optimising gives $7.71\times10^{-4}$ at $t=2$ for direct transfer
and $3.63\times10^{-5}$ at $t=1/2$ for \citet{ALPW}, a ratio of
about $21.3$. We only consider the displayed results in \citet{ALPW},
whose constants were not optimised and we have not attempted to improve
them here. Our aim is only to check that the transfer approach provides
constants of the same order of magnitude as earlier approaches, in
scenarios where they can be applied and evaluated.

We now compare the maxima of these lower bounds in a particular scenario
and compare the optimal tuning parameters obtained to their counterparts
obtained by diffusion limits arguments. For the standard Gaussian
product scenario, i.e. $\mu=\mathcal{N}(0,1)$ and $\pi=\mu^{\otimes d}$,
write $\sigma=\ell/\sqrt{d}$. The values of $t$ maximising the lower
bound leading terms imply $\ell=1/\sqrt{2}$ for ${\rm ALPW}$ and
$\ell=\sqrt{2}$ for our transfer and their corresponding stationary
expected acceptance probabilities tend to $0.724$ and $0.480$ respectively
as $d\rightarrow\infty$. By contrast, the classical result of \citet[Theorem~1.1 and Corollary~1.2]{RGG},
obtained via diffusion limits \citep{RGG,ZBK}, maximises $2\ell^{2}\Phi(-\ell/2)$,
where $\Phi$ is the standard normal distribution function, at $\ell\simeq2.381$,
with expected acceptance approximately $0.234$. At this stage, it
remains unclear whether these numerical findings reflect the smoothing
kernel's structural fidelity or are mere coincidence.

Beyond strong convexity, \citet{ALPW}'s general framework uses isoperimetry
and lower bounded acceptance and is not restricted to convex targets.
Its Example~23 and Theorem~34 already recover quadratic step-size
dependence from a Poincaré inequality under log-concavity. With the
same acceptance lower bound $0<a_{0}\le\inf_{x}a_{\sigma}(x)$, \citep[Example 3]{ALPW}
leads to the isoperimetric profile lower bound at $1/4$ $\widetilde{I}_{\pi}(1/4)=(24\sqrt{C_{\mathrm{P}}})^{-1},$which
together with Theorem~\ref{met:rem:comparison-gain} leads to
\[
\gap(P_{\sigma})\geq2^{-7}a_{0}^{2}\cdot\min\left\{ 1,3^{-2}2^{-4}a_{0}^{2}\sigma^{2}/C_{{\rm P}}\right\} .
\]
On the common bounded gradient subclass, if $M\sigma\le1$ and $a_{0}\sigma^{2}\le C_{{\rm P}}$,
Theorem~\ref{met:thm:simple} gives at least $a_{0}^{2}\sigma^{2}/(10C_{{\rm P}})$:
indeed $J\le4/(a_{0}\sigma^{2})$ and $1\le C_{{\rm P}}/(a_{0}\sigma^{2})$.
The displayed expression in \citet{ALPW} then equals $a_{0}^{4}\sigma^{2}/(2^{11}3^{2}C_{{\rm P}})$,
so the ratio of these guarantees is at least $1843.2/a_{0}^{2}$.
In \citet[Proposition~4.1]{GDK} three-set inequalities are obtained
from a Poincaré inequality alone; their small-separation factor is
quadratic, and the ordinary conductance--Cheeger step squares it
again; see the discussion in Appendix~\ref{subsec:conductance-loss-summary}
for details. They did not apply their result to Metropolis-Hastings
but to the Gibbs sampler.

Using similar techniques, \citet[Theorem~4.3]{LT} establish a bound
$\gap(P_{\sigma})\gtrsim\sigma^{4}/(C_{{\rm P}}^{2}+\sigma^{4})$
for a broader class of potentials, comprising a smooth potential plus
a Lipschitz perturbation. On the shared smooth subclass considered
here, their step restriction is $\sigma\le(2\sqrt{Ld})^{-1}$. At
$\sigma^{2}=1/(4Ld)$, Corollary~\ref{met:cor:comparison} with $b=1/4$
and their theorem give, respectively, the parameter dependences 
\[
\gap(P_{\sigma})\gtrsim(1+4C_{{\rm P}}Ld)^{-1}\qquad\text{and}\qquad\gap(P_{\sigma})\gtrsim(1+16C_{{\rm P}}^{2}L^{2}d^{2})^{-1}\,.
\]
This addresses the quadratic scaling remark and conjecture in \citep[Remark 4.3]{LT}
for the smooth subclass of potentials, as our theorem does not cover
their entire nonsmooth class. An additional lower Hessian bound however
permits an isoperimetric argument recovering quadratic step-size dependence.
Under the same smoothness and Poincaré assumptions, with lower Hessian
bound $\nabla^{2}V\succeq\underline{L}I_{d}$ ($\underline{L}$ may
be negative here), combining the Buser inequality of \citet[Corollary~1.2]{DPM},
the local coupling in \citet[Lemma~4.1]{LT}, and Cheeger's inequality
yields (see Section~\ref{subsec:conductance-loss-summary} for a
detailed discussion) for $\sigma\le(2\sqrt{Ld})^{-1}$, 
\[
\gap(P_{\sigma})\gtrsim\min\left\{ 1,\frac{\sigma^{2}}{C_{{\rm P}}(1+(-\underline{L})_{+}C_{{\rm P}})}\right\} \,,
\]
and the $d^{-1}$ scaling holds for fixed $L,C_{{\rm P}},\underline{L}$.
The direct transfer approach leads to the $\sigma^{2}/C_{{\rm P}}$
dependence when $Ld\sigma^{2}$ is bounded and $\sigma^{2}\le C_{{\rm P}}$,
without the additional factor $1+(-\underline{L})_{+}C_{{\rm P}}$
above. Appendix~\ref{met:sec:twosided} complements these estimates
with two-sided bounds in terms of the diffusion Poincaré constant
at $\sigma^{2}=1/(Ld)$.

\section{Application: Markov chains dominating a random walk }\label{sec:local-random-walk}

A uniform local-move bound supplies a smoothing kernel without requiring
bounds on derivatives of the target. Throughout this section, it is
enough that $\pi$ have a continuous, strictly positive density. The
space $H^{1}(\pi)$ and the energy $\cD$ are defined by Subsection~\ref{subsec:notation};
no differentiable potential or formal diffusion generator is needed.

\subsection{Uniform local movement}\label{subsec:Uniform-local-movement}

Write $v_{d}$ for the volume of the unit Euclidean ball and define
\[
U_{r}(x,A)=\frac{|A\cap B(x,r)|}{v_{d}r^{d}},\qquad r>0,
\]
where $|A|$ denotes Lebesgue measure and $r$ is the radius, not
the diameter. The hypothesis $P(x,A)\ge C|A\cap B(x,r)|$ is equivalent
to the minorisation below with $\varepsilon=Cv_{d}r^{d}$.
\begin{thm}
\label{thm:local-ball-transfer} Assume that 
\begin{enumerate}[label=(\roman*)]
\item $\pi$ has a continuous, strictly positive density on $\R^{d}$,
and $P$ is a $\pi$-invariant Markov kernel.
\item For some $r>0$ and $0<\varepsilon\le1$, outside one $\pi$-null
set of starting points $x$, 
\[
P(x,A)\ge\varepsilon U_{r}(x,A)\qquad\text{for every Borel }A\subset\R^{d}\,.
\]
\end{enumerate}
Set 
\[
D_{{\rm ball}}=\frac{\sqrt{e}}{\varepsilon},\qquad J_{{\rm ball}}=\frac{4\pi^{2}\sqrt{e}\,(d+1)^{2}}{(d+2)r^{2}}\,.
\]
Then
\begin{enumerate}[label=(\alph*)]
\item If the diffusion Poincaré inequality \eqref{eq:reference-strong}
holds, then 
\[
\Var_{\pi}(f)\le2D_{{\rm ball}}(1+J_{{\rm ball}}C_{{\rm P}})\cE_{P}(f),\qquad f\in L^{2}(\pi),
\]
and, in particular, 
\[
\gap(P)\ge\frac{\varepsilon}{16\pi^{2}e}\frac{r^{2}}{r^{2}+dC_{{\rm P}}}.
\]
\item If the weak diffusion inequality \eqref{eq:reference-weak} holds,
then, for $f\in L^{\infty}(\pi)$ and $t>0$, 
\[
\Var_{\pi}(f)\le2D_{{\rm ball}}[1+\max\{1,J_{{\rm ball}}\beta(t/2)\}]\cE_{P}(f)+t\osc_{\pi}(f)^{2}.
\]
\end{enumerate}
\end{thm}

\begin{proof}
Use the cutoff $\psi$ of Subsection~\ref{sec:cutoff}. For $Z\sim U_{r}(0,\cdot)$,
put 
\[
t(z)=(d+1)(|z|^{2}/r^{2}-1),\qquad m=\mathbb{E}[\psi\circ t(Z)],\qquad S_{x}(\dd y)=\frac{\psi\circ t(y-x)}{mv_{d}r^{d}}\,\dd y.
\]
Since $\psi=1$ on $(-\infty,-1]$, 
\[
m\ge\left(\frac{d}{d+1}\right)^{d/2}\ge e^{-1/2}.
\]
Consequently $S(x,\cdot)\le\sqrt{e}\,U_{r}(x,\cdot)\le D_{{\rm ball}}P(x,\cdot)$,
which implies \eqref{eq:form-comparison}. Its density is $C^{1}$
with compact support, so convolution with a bounded Borel function
can be differentiated without a boundary term. The normalizing constant
is independent of $x$. With $z=y-x$, its score is 
\[
s_{x}(y)=-\frac{2(d+1)}{r^{2}}z\,\frac{\psi'}{\psi}\circ t(z)
\]
on the positive-density set, and is set to zero elsewhere. It has
mean zero, and differentiating $Sf(x)$ gives \eqref{eq:covariance-identity}.
For every unit vector $u\in\R^{d}$, rotational symmetry gives $\mathbb{E}[(u\cdot Z)^{2}]=r^{2}/(d+2)$.
Therefore 
\[
\mathbb{E}_{S_{x}}[(u\cdot s_{x})^{2}]=\frac{4(d+1)^{2}}{mr^{4}}\mathbb{E}\left[(u\cdot Z)^{2}\frac{(\psi')^{2}}{\psi}\circ t(Z)\right]\le\frac{4\pi^{2}(d+1)^{2}}{m(d+2)r^{2}}\le J_{{\rm ball}}.
\]
Theorem~\ref{thm:transfer} proves both conclusions. The simpler
gap bound follows from $(d+1)^{2}/(d+2)\le2d$. 
\end{proof}
The scale $r^{2}/d$ is the variance scale of one coordinate of a
uniform-ball increment: taking $r=\sigma\sqrt{d}$ makes the lower
bound a constant times $\varepsilon\sigma^{2}/(C_{{\rm P}}+\sigma^{2})$.
Both $r$ and $\varepsilon$ must be uniform in the starting point.
Bounds only on compact sets, or whose radius vanishes in part of the
state space, need additional arguments. Intersecting a ball with a
constrained domain also changes the normalisation and boundary analysis;
the Gibbs example below treats its half-line boundary explicitly.
\begin{example}[Local movement without a spectral gap]
\label{ex:local-heavy-tail} Let $b>1/2$ and $\pi_{b}(\dd x)=c_{b}(1+x^{2})^{-b}\dd x$
on $\R$, where $c_{b}$ is the normalizing constant. Uniform-$[-r,r]$
random walk Metropolis satisfies $P\ge e^{-br}U_{r}$, since $V(x)=b\log(1+x^{2})$
has $|V'|\le b$. Nevertheless its gap is zero: for $A_{R}=[R,\infty)$,
\[
\cE_{P}(\mathbf{1}_{A_{R}})\le\pi_{b}([R,R+r])=O(rR^{-2b}),\qquad\Var_{\pi_{b}}(\mathbf{1}_{A_{R}})\asymp R^{1-2b},
\]
so the Rayleigh quotient tends to zero as $R\to\infty$.

The diffusion has a weak, but not strong, Poincaré inequality. Indeed,
comparison with the uniform law on $[-R,R]$ gives the conditional
Poincaré constant $C_{R}=4R^{2}(1+R^{2})^{b}/\pi^{2}$. Centering
at the conditional mean gives, for $h\in H^{1}(\pi_{b})\cap L^{\infty}(\pi_{b})$,
\[
\Var_{\pi_{b}}(h)\le C_{R}\int|h'|^{2}\,\dd\pi_{b}+\pi_{b}([-R,R]^{c})\osc_{\pi_{b}}(h)^{2}.
\]
Choosing $R$ so that the tail mass is at most $s$ yields a finite
weak profile. Conversely, the function that is zero before $R$, linear
on $[R,2R]$, and one after $2R$ has variance of order $R^{1-2b}$
and energy of order $R^{-1-2b}$, ruling out a strong inequality.
The general weak functional-inequality framework is discussed in \citet{RW,ALPWweak,ALPWtheory}. 
\end{example}

\subsection{A Gibbs sampler with vanishing local steps }\label{subsec:local-gibbs}

We apply our result to a two-stage Gibbs sampler example introduced
in \citet{RRuniform} to illustrate scenarios where the algorithm
may behave like a random walk and hence converge slowly. In particular
the authors establish that the algorithm cannot be geometrically ergodic
using a conductance argument. The important feature of this example
is that as the Gibbs sampler approaches an endpoint the size of its
increments vanishes very rapidly compared to the variations of the
target distribution, leading to a random walk like behaviour. Here,
a change of variables transforms the original algorithm into an equivalent
Gibbs sampler targeting an invariant density with polynomially decaying
tails while the transformed kernel dominates a local ball random walk.
We obtain an optimal weak-Poincaré power corresponding to the polynomial
exponent established by \citet{JRheavy} through drift and minorisation.
Throughout this subsection $\iota>1$ is fixed, and $c_{\iota},C_{\iota}$
denote positive finite constants depending only on $\iota$, whose
values may change between occurrences. 

Consider the probability distribution $\mu$ on $\big([0,1]\times[0,2],\mathcal{B}\big([0,1]\times[0,2]\big)\big)$
and its marginal $\pi$,
\[
\mu(\dd x\,\dd y)=(1+\iota)\ind\{0<x\leq1,\ x\leq y\leq x+x^{\iota}\}\,\dd x\,\dd y,\qquad\pi(\dd x)=(1+\iota)x^{\iota}\ind_{(0,1]}(x)\,\dd x.
\]
With $\phi\colon[0,1]\rightarrow[0,2]$ such that $\phi(x):=x+x^{\iota}$
a marginal Gibbs step $P$ targeting $\pi$ is 
\begin{equation}
Y\mid X=x\sim\mathcal{U}\big(x,\phi(x)\big),\qquad X'\mid Y=y\sim\mathcal{U}\big(\phi^{-1}(y),\min\{y,1\}\big)\,.\label{eq:local-gibbs-update}
\end{equation}
This kernel is $\pi$-reversible. The aim of this section is to establish
the following results. Again it is known from \citet{RRuniform} that
$P$ does not have a right spectral gap.
\begin{thm}
\label{thm:local-gibbs} For the Gibbs kernel \eqref{eq:local-gibbs-update}, 
\begin{enumerate}[label=(\roman*)]
\item There is $C_{\iota}<\infty$ such that 
\begin{equation}
\Var_{\pi}(f)\leq C_{\iota}s^{-\frac{2(\iota-1)}{\iota+1}}\cE_{P}(f)+s\osc_{\pi}(f)^{2},\qquad f\in L^{\infty}(\pi),\quad0<s\leq1/4\,.\label{eq:local-gibbs-wpi}
\end{equation}
\item This power is optimal: every coefficient $b(s)$ for which \eqref{eq:local-gibbs-wpi}
holds with $b(s)$ in place of $C_{\iota}s^{-2(\iota-1)/(\iota+1)}$
satisfies $b(s)\geq c_{\iota}s^{-2(\iota-1)/(\iota+1)}$ for all sufficiently
small $s$. 
\end{enumerate}
\end{thm}

\begin{proof}
Although it is possible to extend the theory of Subsection~\ref{subsec:Uniform-local-movement}
to scenarios where the radius of the ball is position dependent (see
Section~\ref{sec:discussion}) we take advantage of the fact that
$\pi$ lives on $\R$ to reparametrise the problem in such a way that
Theorem~\ref{thm:local-ball-transfer} applies directly, using a
transformation akin to the Lamperti transformation. Define the decreasing
bijection $h:(0,1]\to[0,\infty)$ by 
\[
h(x)=\int_{x}^{1}u^{-\iota}\,\dd u=\frac{x^{1-\iota}-1}{\iota-1},\qquad h^{-1}(z)=[1+(\iota-1)z]^{-1/(\iota-1)}.
\]
The derivative $(h^{-1})'(z)=-[h^{-1}(z)]^{\iota}$ gives the law
$\nu$ of $h(X)$ when $X\sim\pi$, and its tail. For $z\geq0$ and
$R>0$,
\begin{equation}
\nu(\dd z)=(1+\iota)[1+(\iota-1)z]^{-\frac{2\iota}{\iota-1}}\,\dd z,\qquad\nu([R,\infty))=[1+(\iota-1)R]^{-\frac{\iota+1}{\iota-1}}\,.\label{eq:local-gibbs-intrinsic-law}
\end{equation}
We also use the notation $\nu$ for the density. Let $T$ be the transition
kernel of $h(X)$, so $T(z,A)=P(h^{-1}(z),h^{-1}(A))$ for any $(z,A)\in[0,\infty)\times\mathcal{B}\big([0,\infty)\big)$.
For $f\in L^{2}(\pi)\cap L^{\infty}(\pi)$, set $g=f\circ h^{-1}\in L^{\infty}(\nu)$.
One can show that,
\begin{equation}
\Var_{\nu}(g)=\Var_{\pi}(f),\qquad\osc_{\nu}(g)=\osc_{\pi}(f),\qquad\cE_{T}(g)=\cE_{P}(f)\,,\label{eq:local-gibbs-coordinate-identities}
\end{equation}
and that the kernel $T$ is $\nu$-reversible. Set $\delta=1/[8(1+\iota)]$,
then for any $z,z'\in(0,\infty)$, 
\begin{equation}
T(z,\dd z')\geq\frac{e^{-1/8}}{2}\ind\{z'\geq0,\ |z'-z|\leq\delta\}\dd z'\,.\label{eq:local-gibbs-minorization}
\end{equation}
To see this, write $Y=x+x^{\iota}(1-U)$ with $U\sim\mathcal{U}([0,1])$.
Since $\phi^{-1}$ is concave, for $z\in[0,2]$ $\big(\phi^{-1}(z)\big)'=[1+\iota(\phi^{-1}(z))^{\iota-1}]^{-1}\geq1/(1+\iota)$,
and $\phi^{-1}\big(\phi(x)-x^{\iota}U\big)\leq x-x^{\iota}U\cdot\inf_{z\in[0,2]}\big(\phi^{-1}(z)\big)'$.
On the event where $U\in[1/4,3/4]$ the support of $X'$ contains
$[x-2\delta x^{\iota},\min\{1,x+2\delta x^{\iota}\}]$ from \eqref{eq:local-gibbs-update}.
Its length is at most $Y-\phi^{-1}(Y)=\phi^{-1}(Y)^{\iota}\leq x^{\iota}$
and the probability of the corresponding event is $1/2$. Therefore
\[
P(x,\dd x')\geq\frac{1}{2x^{\iota}}\ind\{0<x'\leq1,\ |x'-x|\leq2\delta x^{\iota}\}\,\dd x'\,.
\]
Now, from above calculations and since $h^{-1}(z)>0$, $|(\log h^{-1})'(z)|=[h^{-1}(z)]^{\iota-1}\leq1$
since $h^{-1}(z)\in(0,1]$. Consequently, if $|z'-z|\leq\delta$,
$x=h^{-1}(z)$ and $x'=h^{-1}(z')$, then 
\[
e^{-\delta}\leq x'/x\leq e^{\delta},\qquad|x'-x|\leq\delta e^{\iota\delta}x^{\iota}\leq2\delta x^{\iota}\,.
\]
Asssuming first $z'\geq z$, the last inequality follows from
\begin{align*}
|h^{-1}(z)-h^{-1}(z')| & \leq\int_{z}^{z'}[h^{-1}(u)]^{\iota}\dd u\\
 & \leq|z'-z|\cdot h^{-1}(z)^{\iota}\,.
\end{align*}
The scenario $z'\leq z$ is identical but in addition uses that $(x'/x)^{\iota}\leq e^{\iota\delta}$.
From above, the Jacobian $|\dd x'/\dd z'|=(x')^{\iota}$ therefore
gives \eqref{eq:local-gibbs-minorization}, since $e^{-1/8}\leq e^{-\iota\delta}\leq(x'/x)^{\iota}$.
The local ball theorem, Theorem \ref{thm:local-ball-transfer}, is
stated for distributions supported on the whole of $\R$ and cannot
handle boundaries in its current form. The support of $\nu$ is $[0,\infty)$,
and to address this issue we symmetrise $\nu$ and $T$ and show that
the resulting quantities share the same variances and Dirichlet forms
for specific functions. Define $\widehat{\nu}$ on $\R$ such that
$\hat{\nu}(\dd z):=\nu(|z|)/2\dd z$ and let 
\[
\widehat{T}g(z):=\int_{0}^{\infty}\frac{g(z')+g(-z')}{2}\,T(|z|,\dd z')\,,\qquad g\in B_{b}(\R)\,.
\]
The kernel $\widehat{T}$ independently randomises the sign of each
magnitude sampled from $T(|z|,\cdot)$ and is $\widehat{\nu}$-reversible.
Since $\bigl||z'|-|z|\bigr|\leq|z'-z|$, \eqref{eq:local-gibbs-minorization}
implies 
\[
\widehat{T}(z,\dd z')\geq\frac{e^{-1/8}}{4}\ind\{|z'-z|\leq\delta\}\,\dd z'=\frac{e^{-1/8}\delta}{2}U_{\delta}(z,\dd z')\,.
\]
For $f\in L^{2}(\nu)$ the even extension $g(z)=f(|z|)$ belongs to
$L^{2}(\widehat{\nu})$, and we have $\Var_{\widehat{\nu}}(g)=\Var_{\nu}(f)$,
$\cE_{\widehat{T}}(g)=\cE_{T}(f)$ and $\osc_{\hat{\nu}}(g)=\osc_{\nu}(f)$
whenever $f\in L^{\infty}(\nu)\cap L^{2}(\nu)$.

We now establish the weak Poincaré inequality for the diffusion. The
argument relies on a local weighted Hardy inequality, but we make
the argument self-contained. We remark that any $v\in H^{1}(\widehat{\nu})\cap L^{\infty}(\widehat{\nu})$
has a locally absolutely continuous representative. A weighted Cauchy--Schwarz
inequality, monotonicity of the density of $\hat{\nu}$ on $[0,\infty)$
and reflection give 
\begin{align*}
\int_{-R}^{R}|v(z)-v(0)|^{2}\,\widehat{\nu}(\dd z) & \leq\frac{R^{2}}{2}\int_{-R}^{R}|v'(z)|^{2}\,\widehat{\nu}(\dd z)\,,
\end{align*}
and the variational representation of the variance together with the
expression for the tail probability lead to
\[
\Var_{\widehat{\nu}}(v)\leq\frac{R^{2}}{2}\int_{\R}|v'|^{2}\,\dd\widehat{\nu}+[1+(\iota-1)R]^{-\frac{\iota+1}{\iota-1}}\osc_{\widehat{\nu}}(v)^{2}\,.
\]
For completeness, using $\widehat{\nu}$ for the continuous positive
density of the distribution $\widehat{\nu}$, the first estimate follows
on the positive half-line by writing $|v(z)-v(0)|^{2}\leq(\int_{0}^{z}|v'|^{2}\widehat{\nu})(\int_{0}^{z}\widehat{\nu}^{-1})$
and using $\int_{0}^{R}\int_{0}^{z}\widehat{\nu}(z)/\widehat{\nu}(u)\,\dd u\,\dd z\leq R^{2}/2$
as $\hat{\nu}$ is decreasing; the negative half is the same. On the
complement of $[-R,R]$, use $|v-v(0)|\leq\osc_{\widehat{\nu}}(v)$.
Taking $R=(s^{-(\iota-1)/(\iota+1)}-1)/(\iota-1)$ shows that the
diffusion weak Poincaré inequality holds with
\begin{equation}
\beta(s)=\frac{1}{2(\iota-1)^{2}}s^{-\frac{2(\iota-1)}{\iota+1}},\qquad0<s\leq1/4\,,\label{eq:local-gibbs-diffusion-profile}
\end{equation}
and $\beta(s)=0$ for $s>1/4$, since we always have $\Var(v)\leq\osc_{\widehat{\nu}}(v)^{2}/4$.
Now we apply Theorem~\ref{thm:local-ball-transfer} to $\widehat{T}$
with $d=1$, $r=\delta$ and $\varepsilon=e^{-1/8}\delta/2$, leading
to the WPI profile given by the right-hand side of
\[
\frac{4e^{5/8}}{\delta}\left[1+\max\left\{ 1,\frac{8\pi^{2}\sqrt{e}}{3\delta^{2}(\iota-1)^{2}}(s/2)^{-\frac{2(\iota-1)}{\iota+1}}\right\} \right]\leq C_{\iota}s^{-\frac{2(\iota-1)}{\iota+1}},\qquad0<s\leq1/4\,.
\]
Applying the result to even extensions and using \eqref{eq:local-gibbs-coordinate-identities}
proves \eqref{eq:local-gibbs-wpi}.  We now establish sharpness.
For $R\geq2$, let $g_{R}(z):=\min\{1,(z-R)_{+}/R\}$ on $[0,\infty)$,
where $a_{+}=\max\{a,0\}$. Using the Cauchy-Schwarz inequality one
obtains
\[
\left(\int g_{R}\dd\nu\right)^{2}\leq\left(\int_{R}^{\infty}g_{R}^{2}\dd\nu\right)\times\nu\big([R,\infty)\big)\,,
\]
which together with the expression for the tail distribution gives
the lower bound
\[
\Var_{\nu}(g_{R})\geq\nu([0,R])\nu([2R,\infty))\geq c_{\iota}R^{-\frac{\iota+1}{\iota-1}}\,.
\]
To upper bound the corresponding Dirichlet form we first establish
that the jumps of $T$ are at most one. For two points $x,x'$ compatible
with the same $Y=x+x^{\iota}(1-U)$ we have $x'\leq x+x^{\iota}$
and $x\leq x'+(x')^{\iota}$. The inequalities follow from the definition,
in particular $X'\geq\phi^{-1}(Y)$ and $\phi$ is increasing. For
$x'\geq x$, 
\[
|h(x')-h(x)|=\int_{x}^{x'}u^{-\iota}\,\dd u\leq(x'-x)x^{-\iota}\leq1\,,
\]
and the other ordering is identical. Since $g_{R}$ is $1/R$-Lipschitz
and the jumps of $T$ are at most one,
\begin{align*}
\cE_{T}(g_{R}) & =\frac{1}{2}\int\mathbf{1}\{|z-z'|\leq1\}\big[g_{R}(z')-g_{R}(z)\big]^{2}\nu(\dd z)T(z,\dd z')\\
 & \leq\frac{1}{2R^{2}}\int\mathbf{1}\{z\geq R-1\}\mathbf{1}\{|z-z'|\leq1\}\nu(\dd z)T(z,\dd z')\\
 & =\frac{\nu([R-1,\infty))}{2R^{2}}\leq C_{\iota}R^{-\frac{\iota+1}{\iota-1}-2}\,.
\end{align*}
This re-establishes the non-existence of a spectral gap since we have
established $\cE_{T}(g_{R})/\Var_{\nu}(g_{R})\leq C_{\iota}R^{-2}$
and can let $R\rightarrow\infty$. More importantly these estimates
establish sharpness. In any weak inequality of profile $b(s)$ choose
$R(s)$ such that the variance lower bound above is $2s$. Then
\[
2s\leq\Var_{\nu}(g_{R(s)})\leq b(s)\cE_{T}(g_{R(s)})+s\osc_{\nu}(g_{R(s)})^{2}\,,
\]
and since $\osc_{\nu}(g_{R(s)})=1$, the two estimates above imply
that $b(s)\geq c_{\iota}R(s)^{2}=c_{\iota}s^{-2(\iota-1)/(\iota+1)}$
for sufficiently small $s$, as we require $R(s)\geq2$. 
\end{proof}
\begin{rem}
Remark that with the change of variable $h$ used in the proof, with
$g=f\circ h^{-1}$ and $f$ sufficiently regular,
\[
\int|g'|^{2}\dd\nu=\int x^{2\iota}|f'(x)|^{2}\pi(\dd x)\,,
\]
and hence the weak diffusion Poincaré inequality established in the
transformed space is a weak weighted Poincaré inequality when using
the initial parametrisation. We discuss extensions of our work in
this direction in Section~\ref{sec:discussion}, noting that identifying
a convenient transformation $h$ in multivariate scenarios may be
difficult. Working directly with weighted Poincaré inequalities may
be more natural.
\end{rem}

\section{Discussion and relation to the literature }\label{sec:discussion}

The main contribution of this manuscript is an explicit Langevin diffusion
to Markov chain transfer criterion and its implementations in two
scenarios. The central idea is to decompose functions in a dense set
of $L^{2}(\pi)$ into a smooth component for which the Langevin Poincaré
inequality holds and a residual that is controlled. Smoothing is achieved
with a regular smoothing operator $S$ and control of the residual
achieved by a domination of the quadratic form of $S$ by the Dirichlet
form of the Markov chain of interest $P$.

Comparison of Dirichlet forms is classical~\citep{DSC93,ALPWweak}.
Decomposing a function into a regular part and a small remainder for
the type of comparison sought in this paper has precedents in the
analysis of local random walks and Metropolis operators~\citet{LM10,DLM11,GM11}.
In particular, \citet[Lemma 2.2]{DLM11} study small-step Metropolis
algorithms on bounded connected Lipschitz domains, with target densities
bounded above and away from zero and a uniform-ball proposal. Their
goal is to establish that the spectral gap of $P_{\sigma}$ is of
order $\sigma^{2}$, where $\sigma$ is the proposal ball-uniform
step size, and under additional assumptions establish 
\[
\frac{\gap(P_{\sigma})}{\sigma^{2}}\longrightarrow\frac{1}{2(d+2)}\gap(\mathcal{L})>0\,,\qquad\sigma\longrightarrow0\,,
\]
where here $\mathcal{L}$ is the reflecting diffusion generator on
a bounded domain considered in \citep[Theorem 1.2]{DLM11}. A key
ingredient of their analysis is the decomposition of functions into
a smooth component and a remainder, obtained by separating their Fourier
modes at frequency approximately $1/\sigma$. While similar in spirit,
our approach is more direct and flexible, but requires careful specification
of the probability kernel $S$ to satisfy the set of conditions of
Theorem~\ref{thm:transfer}.

An established approach to obtaining spectral gap lower bounds for
Metropolis and other reversible Markov chains an isoperimetric profile
into a three-set inequality from which, together with a close-coupling
condition, a conductance bound can be deduced. A Cheeger inequality
can then be used to lower-bound the right spectral gap. This is the
route followed by \citet{ALPW}, where they exploit the existence
of precise isoperimetric profile bounds for certain classes of distributions,
and obtain spectral gap bounds with the correct dimensional scaling.
Obtaining sufficiently precise isoperimetric bounds can nevertheless
be difficult outside well-understood classes of distributions such
as log-concave. The isoperimetric profile quantifies the geometry
of $\pi$ through weighted perimeter, obtained by relaxing the gradient
energy $\int|\nabla f|\,\dd\pi$ to indicator functions; see \eqref{eq:def-perimeter}.
It therefore uses the same metric and gradient structure as the associated
Langevin diffusion, whose Poincaré inequality involves $\int|\nabla f|^{2}\,d\pi$.
More recently, \citet[Proposition~4.1]{GDK} have derived three-set
inequalities directly from $L^{q}(\pi)$-Poincaré inequalities, without
requiring log-concavity. For $q=2$, their bound is quadratic in the
so-called separation distance, as opposed to linear in the scenarios
considered by \citet{ALPW}. Combining this dependence with the usual
conductance--Cheeger argument squares this dependence, which accounts
for the suboptimal quartic dependence on the proposal standard deviation
in \citet[Theorem~4.3 and Remark~4.3]{LT}. Appendix~\ref{subsec:conductance-loss-summary}
examines this loss and compares the resulting bounds under common
assumptions.

A practical advantage of the transfer approach introduced here is
that it directly exploits available quantitative diffusion Poincaré
inequalities, including weak and prospectively weighted variants (see
below), without requiring a sharp isoperimetric profile or passing
through conductance estimates. Such functional inequalities can often
be established using analytic criteria even when comparably precise
isoperimetric bounds are difficult to derive. The approach can therefore
simplify applications and avoid losses incurred by intermediate conversions
between functional, isoperimetric and conductance inequalities. These
losses are not intrinsic to every isoperimetric argument: under suitable
lower curvature bounds, the Buser-type inequalities of \citet[Corollary~1.2]{DPM}
convert diffusion Poincaré information into quantitative lower bounds
on the Cheeger isoperimetric constant. These can recover the correct
step-size scaling, with constants reflecting the curvature bound;
see Appendix~\ref{subsec:conductance-loss-summary}. On the common
class of potentials with globally bounded Hessian, direct transfer
recovers quadratic step-size dependence without the additional factor
$1+(-\underline{L})_{+}C_{\mathrm{P}}$. The double-well example in
Appendix~\ref{subsec:Three-set-inequality} illustrates the significance
of this difference in some scenarios.

The flexibility of the direct transfer approach is both a strength
and a challenge. Freedom in the choice of the smoothing kernel $S$
leaves room for creativity and geometric intuition, but each construction
requires verification of the corresponding domination and score bounds.

Possible extensions of this work include applying our strategy to
scenarios where more general $L^{q}(\pi)$ Langevin Poincaré inequalities
for $1\le q<\infty$ hold, therefore avoiding the lossy three-set-conductance-Cheeger
route followed by \citet{GDK}. We are also currently working on extensions
to position-dependent proposals and local radii. On an open state
space $\Omega\subset\R^{d}$, with $\pi(\Omega)=1$, the relevant
inequalities use a measurable symmetric positive-definite matrix field
$G:\Omega\to\R^{d\times d}$
\[
\begin{aligned}\Var_{\pi}(h) & \le C_{G}\int_{\Omega}\nabla h(x)^{\top}G(x)\nabla h(x)\,\pi(\dd x),\\
\Var_{\pi}(h) & \le\beta_{G}(s)\int_{\Omega}\nabla h(x)^{\top}G(x)\nabla h(x)\,\pi(\dd x)+s\osc_{\pi}(h)^{2},\qquad0<s\le1.
\end{aligned}
\]
For random walk Metropolis, $G(x)$ is naturally related to the local
proposal covariance~\citet{Livingstone}. For domination by balls
of radius $r(x)>0$, the corresponding weight is $G(x)=r(x)^{2}I_{d}$,
subject to control of the spatial variation of $r$; related variable-radius
smoothing appears in~\citet{SD}. Weighted inequalities with boundary-degenerate
or tail-growing weights are established tools~\citet{DD,Huguet}.
These extensions must also control spatial variation of proposal geometry
and Metropolis acceptance. An application of particular interest is
to Dikin walks~\citet{KNdikin,SVdikin,KVdikin}, whose local ellipsoids
are determined by a self-concordant barrier $F$ with positive-definite
Hessian: the natural weight is $G(x)=[\nabla^{2}F(x)]^{-1}$, up to
proposal-scale and dimension factors. Finally another question is
whether these ideas can be successfully extended to other divergences
e.g. establish log-Sobolev inequalities.

\section{AI methods declaration}\label{sec:AI-methods-declaration}

OpenAI's ChatGPT and Codex, and Anthropic's Claude, were used during
this research. The foundational ideas and research direction originated
with the authors. The tools assisted with calculations, proofs of
technical lemmas, suggestions for further developments, drafting,
language refinement and copyediting. Their use substantially accelerated
the development of the work and helped us expand its scope.

The central idea arose while the authors were working on what is now
a companion project concerning two-stage Gibbs samplers. In that setting,
conditional expectation naturally provides a smoothing operator through
the law of total variance; see also the discussion in Subsection~\ref{subsec:A-direct-transfer}.
The overlap between conditional distributions as the conditioning
variable varies is particularly transparent in this framework. The
Cramér--Rao inequality, combined with Fisher information control,
provides one way to quantify the sensitivity of conditional averages
and thereby obtain overlap estimates.

The observation that the Metropolis jump chain gives rise to such
a Gibbs construction prompted the present work. More precisely, with
the notation of Subsection~\ref{met:subsec:metropolis-setup}, suppose
that $a_{\sigma}(x)\geq a_{0}>0$ for $\pi$-almost every $x\in\mathbb{R}^{d}$,
and define 
\[
\bar{a}:=\int a_{\sigma}\,\mathrm{d}\pi,\qquad\tilde{\pi}(\mathrm{d}x):=\frac{a_{\sigma}(x)}{\bar{a}}\,\pi(\mathrm{d}x),\qquad S_{\sigma}(x,\mathrm{d}y):=\frac{A_{\sigma}(x,\mathrm{d}y)}{a_{\sigma}(x)}\,.
\]
The jump kernel $S_{\sigma}$ is reversible with respect to $\tilde{\pi}$.
Consequently, the joint distribution $\tilde{\pi}(\mathrm{d}x)S_{\sigma}(x,\mathrm{d}y)$
is symmetric, both conditional kernels are $S_{\sigma}$, and the
marginal kernel of the associated two-stage Gibbs sampler is $S_{\sigma}^{2}$.
For every $f\in L^{2}(\pi)$, the resulting variance decomposition
is 
\[
\Var{}_{\tilde{\pi}}(f)=\int\Var{}_{S_{\sigma}(x,\cdot)}(f)\,\tilde{\pi}(\mathrm{d}x)+\Var{}_{\tilde{\pi}}(S_{\sigma}f).
\]
This identifies $S_{\sigma}$ as a natural smoothing operator and
is the direct precursor of the argument developed in Subsection~\ref{met:sec:simple}.

The connection with the original Metropolis kernel is explicit,
\[
P_{\sigma}(x,\cdot)\geq a_{0}S_{\sigma}(x,\cdot)\quad\text{for \ensuremath{\pi}-almost every }x\in\R^{d},\qquad\mathcal{E}_{\pi,P_{\sigma}}(f)=\bar{a}\,\mathcal{E}_{\tilde{\pi},S_{\sigma}}(f).
\]
However, the Gibbs variance decomposition is expressed under $\tilde{\pi}$,
whereas the available diffusion inequality is typically expressed
under $\pi$. Passing between these measures uses comparisons such
as 
\[
\Var_{\pi}(f)\leq\frac{\bar{a}}{a_{0}}\,\Var_{\tilde{\pi}}(f)\,,
\]
and transferring the diffusion inequality may introduce further losses
in constants. This motivated a formulation working directly under
$\pi$, while also allowing smoothing kernels other than the jump
kernel. The bounded-gradient argument retains the jump kernel; the
greater freedom in choosing the smoother becomes useful in the more
general setting.

The authors have thoroughly reviewed the mathematical arguments and
the text, and take full responsibility for the content and correctness
of the manuscript.

\clearpage{}

\appendix

\section{Technical results}
\begin{lem}[Smooth approximation with range control]
\label{lem:smooth-approximation} Let $\pi(\dd x)=\pi(x)\,\dd x$
be a probability measure on $\R^{d}$. Then the following statements
hold. 
\begin{enumerate}[label=(\alph*)]
\item \label{enu:a}For every $h\in L^{2}(\pi)$, there are $h_{n}\in C_{c}^{\infty}(\R^{d})$
such that 
\[
\|h_{n}-h\|_{L^{2}(\pi)}\longrightarrow0.
\]
\item \label{enu:b}If $h:\R^{d}\to\R$ is bounded and globally Lipschitz,
the approximants can additionally be chosen so that 
\[
\|h_{n}-h\|_{L^{2}(\pi)}+\|\nabla h_{n}-\nabla h\|_{L^{2}(\pi;\R^{d})}\longrightarrow0,
\]
where $\nabla h$ is its weak gradient.
\item \label{enu:c}Suppose, in addition, that for every compact $K\subset\R^{d}$
there are constants $0<c_{K}\le C_{K}<\infty$ such that 
\[
c_{K}\le\pi(x)\le C_{K}\qquad\text{for Lebesgue-almost every }x\in K.
\]
Then the approximation in part~(b) holds for every $h\in H^{1}(\pi)$.
In particular, $C_{c}^{\infty}(\R^{d})$ is dense in $H^{1}(\pi)$
for the norm 
\[
\|h\|_{H^{1}(\pi)}^{2}=\|h\|_{L^{2}(\pi)}^{2}+\|\nabla h\|_{L^{2}(\pi;\R^{d})}^{2}.
\]
\end{enumerate}
In each part, if the function being approximated has a representative
satisfying $0\le h\le M$ everywhere for some $M<\infty$, the approximants
can be chosen to satisfy $0\le h_{n}\le M$ everywhere.

\end{lem}

\begin{proof}
Choose $\chi\in C_{c}^{\infty}(\R^{d})$ such that 
\[
0\le\chi\le1,\qquad\chi=1\text{ on }B(0,1),\qquad{\rm supp}\chi\subset B(0,2),
\]
and set $\chi_{n}(x)=\chi(x/n)$. Thus 
\[
\chi_{n}=1\text{ on }B(0,n),\qquad{\rm supp}\chi_{n}\subset B(0,2n),\qquad|\nabla\chi_{n}|\le\frac{\|\nabla\chi\|_{\infty}}{n}.
\]
Also choose a nonnegative $\eta\in C_{c}^{\infty}(B(0,1))$ with $\int\eta\,\dd x=1$,
and write $\eta_{\varepsilon}(x)=\varepsilon^{-d}\eta(x/\varepsilon)$.

\emph{Approximation in $L^{2}(\pi)$.} Choose a finite Borel representative
of $h$ and define 
\[
u_{n}=\chi_{n}\bigl((-n)\vee(h\wedge n)\bigr).
\]
Then $u_{n}$ is bounded and compactly supported, and $u_{n}\to h$
in $L^{2}(\pi)$ by dominated convergence. For fixed $n$, the functions
$u_{n}*\eta_{\varepsilon}$ are smooth and compactly supported. They
converge to $u_{n}$ at its Lebesgue points as $\varepsilon\downarrow0$.
Since $\pi\ll\dd x$, this convergence also holds $\pi$-almost everywhere.
Moreover, 
\[
|u_{n}*\eta_{\varepsilon}|\le\|u_{n}\|_{\infty}.
\]
Dominated convergence therefore gives 
\[
\|u_{n}*\eta_{\varepsilon}-u_{n}\|_{L^{2}(\pi)}\longrightarrow0.
\]
Choose $\varepsilon_{n}\in(0,1/n]$ so that this norm is at most $1/n$,
and set $h_{n}=u_{n}*\eta_{\varepsilon_{n}}$. This proves part~(a).
If $0\le h\le M$, truncation, multiplication by $\chi_{n}$, and
convolution with $\eta_{\varepsilon_{n}}$ all preserve these bounds.

\emph{Cutoff approximation of functions and gradients.} For any $h\in H^{1}(\pi)$,
the weak product rule gives 
\[
\nabla(\chi_{n}h)=\chi_{n}\nabla h+h\nabla\chi_{n},
\]
and 
\[
\|h\nabla\chi_{n}\|_{L^{2}(\pi;\R^{d})}\le\frac{\|\nabla\chi\|_{\infty}}{n}\|h\|_{L^{2}(\pi)}.
\]
Together with dominated convergence, this proves 
\[
\|\chi_{n}h-h\|_{L^{2}(\pi)}+\|\nabla(\chi_{n}h)-\nabla h\|_{L^{2}(\pi;\R^{d})}\longrightarrow0.
\]

For part~(b), a bounded globally Lipschitz $h$ belongs to $H^{1}(\pi)$,
and each $\chi_{n}h$ is bounded and globally Lipschitz. For fixed
$n$, 
\[
\nabla\bigl((\chi_{n}h)*\eta_{\varepsilon}\bigr)=\nabla(\chi_{n}h)*\eta_{\varepsilon}.
\]
Both the functions and their gradients converge Lebesgue-almost everywhere
as $\varepsilon\downarrow0$. They are uniformly bounded for fixed
$n$, independently of $\varepsilon$. Absolute continuity of $\pi$
and dominated convergence therefore give convergence of both quantities
in their respective $L^{2}(\pi)$ spaces. A diagonal choice of $\varepsilon_{n}\downarrow0$
now proves part~(b).

For part~(c), the local lower bound on $\pi$ implies that $h$ and
its weak gradient belong to $L_{\mathrm{loc}}^{2}(\dd x)$. Hence
each compactly supported $\chi_{n}h$ belongs to $W^{1,2}(\R^{d})$.
Ordinary mollification approximates $\chi_{n}h$ and its gradient
in $L^{2}(\dd x)$. For $0<\varepsilon\le1$, all relevant supports
lie in a fixed compact neighbourhood of ${\rm supp}\chi_{n}$. The
upper bound on $\pi$ there converts this convergence into convergence
in the weighted $L^{2}(\pi)$ spaces. Another diagonal choice completes
the proof of part~(c).

Finally, if $0\le h\le M$, multiplication by $\chi_{n}$ and convolution
with a nonnegative probability density preserve the interval $[0,M]$.
Thus the approximations in parts~(b) and~(c) also have the asserted
range control. 
\end{proof}

\section{A sharper comparison for the Metropolis smoother }\label{app:metropolis-comparison}

The auxiliary kernel in \eqref{met:eq:definitions} favours negative
\emph{linearized} potential increments, rather than restricting itself
to the exact always-accepted region $\{y:V(y)\le V(x)\}$. This choice
provides a uniformly positive normalizing mass and a controlled directional
score when $\nabla V$ is unbounded. In contrast, the bounded-gradient
construction in Theorem~\ref{met:thm:simple} uses the full accepted-move
kernel $A_{\sigma}(x,\dd y)/a_{\sigma}(x)$. Reversibility permits
a sharper quadratic-form comparison for the same smoother $S$, as
the following proposition shows. 
\begin{prop}[Symmetric comparison for the Metropolis smoother]
 \label{met:prop:sharper-comparison} Assume the hypotheses of Theorem~\ref{met:thm:general}.
Fix $\sigma>0$ and use the same $\tau$, $s$, $C_{s}$ and averaging
kernel $S$ as in that theorem and \eqref{met:eq:definitions}. Define
\[
\begin{aligned}\kappa_{\psi} & :=\max_{0\le u\le1}e^{u}\sin^{2}\!\left(\frac{\pi(1-u)}{2}\right)\\
 & =\frac{\pi^{2}}{1+\pi^{2}}\exp\!\left(1-\frac{2}{\pi}\arctan\pi\right)\simeq1.104813.
\end{aligned}
\]
Then
\begin{enumerate}
\item The quadratic forms satisfy 
\begin{equation}
\cQ_{\pi,S}(f)\le D_{{\rm sym}}\cE_{P_{\sigma}}(f),\qquad D_{{\rm sym}}=\frac{1+\kappa_{\psi}}{2m_{*}}\left(\frac{\sigma}{\tau}\right)^{d},\qquad f\in C_{c}^{\infty}(\R^{d}).\label{met:eq:sharper-form}
\end{equation}
\item The spectral gap satisfies 
\begin{equation}
\gap(P_{\sigma})\ge\frac{m_{*}^{2}}{1+\kappa_{\psi}}\left(\frac{\tau}{\sigma}\right)^{d}\frac{\tau^{2}}{m_{*}\tau^{2}+C_{s}C_{{\rm P}}}.\label{met:eq:sharper-general}
\end{equation}
\end{enumerate}
\end{prop}

\begin{proof}
First, recall from \eqref{met:eq:flow} that $\pi(\dd x)A_{\sigma}(x,\dd y)$
is a finite symmetric measure on $\R^{d}\times\R^{d}$, and define
the Borel subsets 
\[
H_{-}=\{(x,y):V(y)<V(x)\},\qquad H_{0}=\{(x,y):V(y)=V(x)\}.
\]
For every $f\in C_{c}^{\infty}(\R^{d})$, symmetry of both $\pi(\dd x)A_{\sigma}(x,\dd y)$
and $(f(y)-f(x))^{2}$ gives 
\begin{align*}
\cE_{P_{\sigma}}(f) & =\int_{H_{-}}(f(y)-f(x))^{2}\,\pi(\dd x)A_{\sigma}(x,\dd y)\\
 & \quad+\frac{1}{2}\int_{H_{0}}(f(y)-f(x))^{2}\,\pi(\dd x)A_{\sigma}(x,\dd y).
\end{align*}
Thus the strict downhill orientation contributes exactly the same
energy as the strict uphill orientation; the equality region is accounted
for separately. Retaining only the former orientation, with half weight
on ties, therefore determines the entire energy. This observation
does not, by itself, supply a suitable probability smoother. Normalizing
the proposal restricted to the exact always-accepted region can have
vanishing mass near a strict minimum; for $V(x)=|x|^{2}/2$ it has
zero mass at $x=0$ and its mass tends to zero as $x\to0$. 

To exploit symmetry without changing $S$, define, for $x,y\in\R^{d}$,
\[
r_{\sigma}(x,y)=\frac{q_{\tau}(y-x)\,\psi\circ T(x,y)}{m(x)q_{\sigma}(y-x)\alpha(x,y)}.
\]
The denominator is strictly positive. For every $f\in C_{c}^{\infty}(\R^{d})$,
reversibility yields the exact identity 
\[
\cQ_{\pi,S}(f)=\frac{1}{4}\int\bigl[r_{\sigma}(x,y)+r_{\sigma}(y,x)\bigr](f(y)-f(x))^{2}\,\pi(\dd x)A_{\sigma}(x,\dd y).
\]
Consequently a uniform bound on the \emph{average} of the two density
ratios suffices for form comparison. Lemma~\ref{met:lem:mass} bounds
each ratio by $e(\sigma/\tau)^{d}/m_{*}$. However, if $V(y)\le V(x)$,
then $\alpha(x,y)=1$, so 
\[
r_{\sigma}(x,y)\le\frac{1}{m_{*}}\left(\frac{\sigma}{\tau}\right)^{d},
\]
because $\psi\le1$, $m(x)\ge m_{*}$, and $q_{\tau}(y-x)/q_{\sigma}(y-x)\le(\sigma/\tau)^{d}$.
For every pair, at least one of its two orientations has this property.
It follows already that 
\[
\cQ_{\pi,S}(f)\le\frac{e+1}{2m_{*}}\left(\frac{\sigma}{\tau}\right)^{d}\cE_{P_{\sigma}}(f),\qquad f\in C_{c}^{\infty}(\R^{d}).
\]

A further improvement comes from retaining the actual cutoff instead
of bounding it by one. Fix $x,y\in\R^{d}$, and write 
\[
z=y-x,\qquad k=\nabla V(x)\cdot z,\qquad a=\tfrac{L}{2}|z|^{2},\qquad b=\sqrt{1+\tau^{2}|\nabla V(x)|^{2}}.
\]
Here $a\ge0$ and $b\ge1$. The upper Taylor bound gives $V(y)-V(x)\le k+a$,
while \eqref{met:eq:gaussianidentity} gives $q_{\tau}(z)/q_{\sigma}(z)=(\sigma/\tau)^{d}e^{-a}$.
Hence 
\begin{align*}
r_{\sigma}(x,y) & \le\frac{1}{m_{*}}\left(\frac{\sigma}{\tau}\right)^{d}\psi((k-1)/b)e^{-a}\max\{1,e^{k+a}\}\\
 & =\frac{1}{m_{*}}\left(\frac{\sigma}{\tau}\right)^{d}\psi((k-1)/b)\max\{e^{-a},e^{k}\}.
\end{align*}
If $k\le0$, the last two factors have product at most one. If $k\ge1$,
the cutoff vanishes. If $0<k<1$, then $(k-1)/b\in(-1,0)$ and 
\[
\psi((k-1)/b)=\sin^{2}\!\left(\frac{\pi(1-k)}{2b}\right)\le\sin^{2}\!\left(\frac{\pi(1-k)}{2}\right).
\]
The maximum defining $\kappa_{\psi}$ has the value stated in the
proposition. Indeed, on $0<u<1$ the logarithmic derivative of the
maximand is $1-\pi\tan(\pi u/2)$, which is strictly decreasing and
vanishes at $u=1-(2/\pi)\arctan\pi$; the endpoint values are one
and zero. Thus, for every $x,y$, 
\[
r_{\sigma}(x,y)\le\frac{\kappa_{\psi}}{m_{*}}\left(\frac{\sigma}{\tau}\right)^{d}.
\]
Combining this improved ratio bound with the bound for the exact downhill
orientation proves \eqref{met:eq:sharper-form}. On $H_{0}$ both
orientations satisfy the stronger ratio bound without $\kappa_{\psi}$.
The constant $D_{{\rm sym}}$ is a \emph{quadratic-form} comparison
constant: this argument does not assert the pointwise kernel domination
$S_{x}\le D_{{\rm sym}}A_{\sigma}(x,\cdot)$.

Applying Theorem~\ref{thm:transfer} with \eqref{met:eq:sharper-form}
and the unchanged value $J=C_{s}/[m_{*}\tau^{2}]$ gives \eqref{met:eq:sharper-general}.
The transfer theorem supplies the inequality for all $f\in L^{2}(\pi)$;
the form comparison above was needed only for smooth compactly supported
functions. 
\end{proof}
\begin{rem}[Gain in the numerical constants ]
\label{met:rem:comparison-gain} The directional-score bound is unchanged.
Using symmetry alone with the pointwise ratio bound from Lemma~\ref{met:lem:mass}
gives $D=[(e+1)/(2m_{*})](\sigma/\tau)^{d}$, and hence a gain $2e/(e+1)\simeq1.462$
over \eqref{met:eq:exactgeneral}. Retaining the actual cutoff in
Proposition~\ref{met:prop:sharper-comparison} increases this multiplicative
gain to 
\[
\frac{2e}{1+\kappa_{\psi}}\simeq2.582920.
\]
In particular, since $m_{*}\le C_{s}\le C_{1}$, the proposition gives
\[
\begin{gathered}\gap(P_{\sigma})\ge c_{{\rm sym}}(1+L\sigma^{2})^{-d/2}\frac{\sigma^{2}}{C_{{\rm P}}(1+L\sigma^{2})+\sigma^{2}},\\
c_{{\rm sym}}=\frac{m_{*}^{2}}{(1+\kappa_{\psi})C_{1}}\simeq1.14549\times10^{-3}.
\end{gathered}
\]
Thus $c_{*}$ can be replaced by $c_{{\rm sym}}$ in \eqref{met:eq:dimension}
and their product, strongly convex and small-step consequences. Retaining
$C_{s}$ instead of $C_{1}$ gives the scale-dependent prefactor $m_{*}^{2}/[(1+\kappa_{\psi})C_{s}]$.
At $\sigma^{2}=t/(Ld)$, with $t>0$ fixed and $d\to\infty$, this
tends to 
\[
c_{{\rm sym},\infty}=\frac{m_{*}^{2}}{(1+\kappa_{\psi})(1+\pi)^{2}}\simeq2.70678\times10^{-3}.
\]
For the strongly convex comparison in Subsection~\ref{met:sec:isoperimetric-comparison},
the uniform factor $>2.16$ over the displayed ALPW bound consequently
becomes $>5.59$. The optimized leading coefficient becomes $2c_{{\rm sym},\infty}/e\simeq1.99154\times10^{-3}$,
about $54.9$ times the displayed ALPW coefficient. The optimizing
value remains $t=2$, with limiting mean acceptance $0.480$ for the
standard Gaussian product. The bounded-gradient comparison is unaffected,
since it uses a different smoother.
\end{rem}

The factor $2.583$ is modest and changes no dependence on $d$, $\sigma$,
$L$ or $C_{{\rm P}}$. For this reason, the main theorem and its
literature comparisons retain the simpler pointwise comparison, and
the extra gain is recorded separately here.

These estimates identify recoverable losses in the comparison step,
not the total loss relative to the true spectral gap. The mass and
score estimates may still be conservative. Enlarging the retained
region need not improve the final bound, since it may also increase
$J$: the relevant balance is $D(1+C_{{\rm P}}J)$. Neither optimality
of the smoother nor sharpness of the numerical constants is asserted. 

\section{A reverse comparison and two-sided bounds }\label{met:sec:twosided}

The lower bounds of Section~\ref{met:sec:metropolis} can be complemented
by an upper bound of the Metropolis Dirichlet form in terms of that
of the diffusion. The only requirement is a lower Hessian bound.

Throughout this appendix, the state space is $\R^{d}$, the target
and Gaussian Metropolis kernel are those of Subsection~\ref{met:subsec:metropolis-setup},
and $H^{1}(\pi)$ and $\cD$ defined in Subsection~\ref{subsec:notation}.
Unlike the arbitrary valid constant $C_{{\rm P}}$ used in the main
text, write 
\begin{equation}
C_{{\rm P}}^{\star}:=\sup_{\substack{h\in H^{1}(\pi)\\
\cD(h)>0
}
}\frac{\Var_{\pi}(h)}{\cD(h)}\in(0,\infty]\label{met:eq:optimal-diffusion-constant}
\end{equation}
for the optimal diffusion Poincaré constant, with $1/\infty=0$. Thus
$C_{{\rm P}}^{\star}<\infty$ precisely when the ordinary diffusion
Poincaré inequality holds. Since the density is continuous and strictly
positive, Lemma~\ref{lem:smooth-approximation}(c) gives density
of $C_{c}^{\infty}(\R^{d})$ in $H^{1}(\pi)$. Continuity of variance
and diffusion energy under this approximation yields  
\begin{equation}
\inf_{\substack{f\in C_{c}^{\infty}(\R^{d})\\
\Var_{\pi}(f)>0
}
}\frac{\cD(f)}{\Var_{\pi}(f)}=\frac{1}{C_{{\rm P}}^{\star}}\,.\label{met:eq:optimal-diffusion-infimum}
\end{equation}
Zero diffusion energy implies that the function is constant $\pi$-almost
everywhere, since the density is strictly positive on the connected
space $\R^{d}$.
\begin{thm}
\label{met:thm:reverse} Assume that
\begin{enumerate}[label=(\roman*)]
\item $V\in C^{2}(\R^{d})$, $0<Z<\infty$, and $\nabla^{2}V(x)\succeq\underline{L}I_{d}$
for every $x\in\R^{d}$, for some $\underline{L}\in\R$;
\item $\sigma>0$ and $(-\underline{L})_{+}\sigma^{2}<4$. 
\end{enumerate}
Then 
\begin{enumerate}[label=(\alph*)]
\item For every $f\in H^{1}(\pi)$, 
\begin{equation}
\cE_{P_{\sigma}}(f)\le\frac{\sigma^{2}}{2}\left(1-\frac{(-\underline{L})_{+}\sigma^{2}}{4}\right)^{-(d+2)/2}\cD(f).\label{met:eq:reverse}
\end{equation}
\item The right spectral gap satisfies 
\begin{equation}
\gap(P_{\sigma})\le\frac{\sigma^{2}}{2C_{{\rm P}}^{\star}}\left(1-\frac{(-\underline{L})_{+}\sigma^{2}}{4}\right)^{-(d+2)/2}.\label{met:eq:reverse-gap}
\end{equation}
In particular, it is zero if $C_{{\rm P}}^{\star}=\infty$. 
\end{enumerate}
\end{thm}

\begin{proof}
First take $f\in C_{c}^{\infty}(\R^{d})$. For fixed $x,z\in\R^{d}$,
the function $t\mapsto V(x+tz)-\underline{L}|z|^{2}t^{2}/2$ is convex
on $[0,1]$. Consequently, for every $t\in[0,1]$, 
\begin{align*}
V(x+tz) & \le(1-t)V(x)+tV(x+z)-\frac{\underline{L}}{2}t(1-t)|z|^{2}\\
 & \le\max\{V(x),V(x+z)\}+\frac{(-\underline{L})_{+}}{8}|z|^{2}.
\end{align*}
It follows that 
\[
\min\{\pi(x),\pi(x+z)\}\le\pi(x+tz)e^{(-\underline{L})_{+}|z|^{2}/8}\,.
\]
The fundamental theorem of calculus and Cauchy--Schwarz on $[0,1]$
also give 
\[
(f(x+z)-f(x))^{2}\le\int_{0}^{1}(\nabla f(x+tz)\cdot z)^{2}\dd t\,.
\]
Combining these estimates with \eqref{met:eq:flow} and \eqref{met:eq:energy},
\begin{align*}
\cE_{P_{\sigma}}(f) & =\frac{1}{2}\iint q_{\sigma}(z)\min\{\pi(x),\pi(x+z)\}(f(x+z)-f(x))^{2}\dd x\dd z\\
 & \le\frac{1}{2}\int_{0}^{1}\!\!\iint q_{\sigma}(z)e^{(-\underline{L})_{+}|z|^{2}/8}\pi(x+tz)(\nabla f(x+tz)\cdot z)^{2}\dd x\dd z\dd t\\
 & =\frac{1}{2}\int\pi(\dd w)\,\nabla f(w)^{\top}\left[\int q_{\sigma}(z)e^{(-\underline{L})_{+}|z|^{2}/8}zz^{\top}\dd z\right]\nabla f(w).
\end{align*}
Here all integrands are nonnegative, so Tonelli's theorem applies
and for each fixed $t,z$ we used the change of variable $w=x+tz$.
Set $\sigma'{}^{2}=\sigma^{2}/(1-(-\underline{L})_{+}\sigma^{2}/4)$.
The condition on $\sigma$ ensures that this variance is positive,
and 
\[
q_{\sigma}(z)e^{(-\underline{L})_{+}|z|^{2}/8}=(1-(-\underline{L})_{+}\sigma^{2}/4)^{-d/2}q_{\sigma'}(z).
\]
The matrix in brackets is therefore $\sigma^{2}(1-(-\underline{L})_{+}\sigma^{2}/4)^{-(d+2)/2}I_{d}$,
proving \eqref{met:eq:reverse} for smooth test functions. The density
argument above and continuity of $\cE_{P_{\sigma}}$ in $L^{2}(\pi)$
extend it to all $f\in H^{1}(\pi)$.

For each smooth test function with positive variance, the variational
definition of the right spectral gap bounds the gap by its Markov
Rayleigh quotient. Apply \eqref{met:eq:reverse} and then take the
infimum in \eqref{met:eq:optimal-diffusion-infimum} to obtain \eqref{met:eq:reverse-gap}.
This argument includes $C_{{\rm P}}^{\star}=\infty$, since the infimum
is then zero. 
\end{proof}
\begin{cor}[Two-sided bounds at the diffusive scale]
 \label{met:cor:twosided} Assume that $V\in C^{2}(\R^{d})$ satisfies
\eqref{met:eq:hessian} with $L>0$. Use the constant $c_{*}$ of
Theorem~\ref{met:thm:general}. Then 
\begin{enumerate}
\item If $C_{{\rm P}}^{\star}<\infty$, then $LC_{{\rm P}}^{\star}\ge1$.
For every $\sigma>0$ such that $L\sigma^{2}<4$, 
\begin{equation}
\begin{aligned}\gap(P_{\sigma}) & \ge c_{*}(1+L\sigma^{2})^{-d/2}\frac{\sigma^{2}}{C_{{\rm P}}^{\star}(1+L\sigma^{2})+\sigma^{2}},\\
\gap(P_{\sigma}) & \le\frac{\sigma^{2}}{2C_{{\rm P}}^{\star}}\left(1-\frac{L\sigma^{2}}{4}\right)^{-(d+2)/2}.
\end{aligned}
\label{met:eq:twosided}
\end{equation}
\item In particular, if $C_{{\rm P}}^{\star}<\infty$ and $\sigma^{2}=1/(Ld)$,
then 
\begin{equation}
\frac{c_{*}e^{-1/2}}{3}\,\frac{1}{LdC_{{\rm P}}^{\star}}\le\gap(P_{\sigma})\le\frac{4}{3\sqrt{3}}\,\frac{1}{LdC_{{\rm P}}^{\star}}.\label{met:eq:twosided-scale}
\end{equation}
\item If $C_{{\rm P}}^{\star}=\infty$, then $\gap(P_{\sigma})=0$ whenever
$L\sigma^{2}<4$. Thus, for every such proposal scale, a positive
right spectral gap is equivalent to the ordinary diffusion Poincaré
inequality.
\end{enumerate}
\end{cor}

\begin{proof}
First suppose that $C_{{\rm P}}^{\star}<\infty$. We justify the constraint
$LC_{{\rm P}}^{\star}\ge1$. Applying the Poincaré inequality to clipped
coordinate functions gives uniformly bounded variances. Their means
are bounded as well: on a fixed ball of positive $\pi$-mass the clipped
coordinates are uniformly bounded, so their squared deviations from
their means control any unbounded sequence of means. Fatou's lemma
therefore gives finite coordinate second moments. Passing to the limit
in the clipped functions yields $\Var_{\pi}(u\cdot x)\le C_{{\rm P}}^{\star}$
for every unit vector $u\in\R^{d}$.

The Hessian bound gives $|\nabla V(x)|\le|\nabla V(0)|+L|x|$. Integration
by parts with smooth cutoffs, using these second moments and the linear
growth of the score, gives, for $X\sim\pi$ and $|u|=1$, 
\[
\mathbb{E}[(u\cdot(X-\mathbb{E}X))(u\cdot\nabla V(X))]=1,\qquad\mathbb{E}[(u\cdot\nabla V(X))^{2}]=\mathbb{E}[u^{\top}\nabla^{2}V(X)u]\le\bar{L}\leq L\,.
\]
Cauchy--Schwarz now yields $1\le LC_{{\rm P}}^{\star}$. This is
the Cramér--Rao argument also used in \citet[Lemma~47]{ALPW}.

The lower bounds in \eqref{met:eq:twosided} follow from \eqref{met:eq:exactgeneral}
with $C_{{\rm P}}=C_{{\rm P}}^{\star}$; the upper bound follows from
Theorem~\ref{met:thm:reverse}, using the lower Hessian bound $\nabla^{2}V\succeq-LI_{d}$.
At $\sigma^{2}=1/(Ld)$, \eqref{met:eq:dimension} and 
\[
1+LC_{{\rm P}}^{\star}(d+1)\le LC_{{\rm P}}^{\star}(d+2)\le3LC_{{\rm P}}^{\star}d
\]
give the claimed lower bound. For the upper bound, Bernoulli's inequality
gives $(1-1/(4d))^{d}\ge3/4$, and $(1-1/(4d))^{2}\ge(3/4)^{2}$.
Hence 
\[
\frac{1}{2}\left(1-\frac{1}{4d}\right)^{-(d+2)/2}\le\frac{1}{2}\left(\frac{3}{4}\right)^{-3/2}=\frac{4}{3\sqrt{3}}.
\]
Finally, if $C_{{\rm P}}^{\star}=\infty$, the zero-gap assertion
follows directly from Theorem~\ref{met:thm:reverse}. Conversely,
when $C_{{\rm P}}^{\star}<\infty$, Theorem~\ref{met:thm:general}
gives a positive gap, proving the equivalence. 
\end{proof}
\begin{rem}[Consequences and comparison with existing upper bounds]
\label{met:rem:twosided} The bounds \eqref{met:eq:twosided-scale}
identify the gap at $\sigma^{2}=1/(Ld)$ with $1/(LdC_{{\rm P}}^{\star})$
up to universal constants. With the pointwise-comparison constant
$c_{*}$ used in the main text, the ratio of the two numerical coefficients
is less than $8.6\times10^{3}$. Proposition~\ref{met:prop:sharper-comparison}
can also be used to sharpen the lower coefficient. The following consequences
concern the dependence on parameters, rather than optimal numerical
constants.
\begin{enumerate}
\item The dimension statement of Remark~\ref{met:rem:dimension-order}
extends beyond product targets: for a family of potentials with bounded
Hessian, the gap is of order $d^{-1}$ whenever $LC_{{\rm P}}^{\star}$
stays bounded as $d$ varies. The lower bound $LC_{{\rm P}}^{\star}\ge1$
ensures the corresponding upper bound of order $d^{-1}$.
\item Suppose that $\underline{L}I_{d}\preceq\nabla^{2}V\preceq\bar{L}I_{d}$
with $0<\underline{L}\le\bar{L}$, and put $\kappa=\bar{L}/\underline{L}$.
Then $1/\bar{L}\le C_{{\rm P}}^{\star}\le1/\underline{L}$, so $1\le\bar{L}C_{{\rm P}}^{\star}\le\kappa$.
The gap at the prescribed scale is bounded below by a universal multiple
of $1/(\kappa d)$ and above by a universal multiple of $1/d$. For
$\pi=\mathcal{N}(0,\Sigma)$ with positive-definite covariance $\Sigma$,
take the sharp curvature bounds 
\[
\bar{L}=\lambda_{\max}(\Sigma^{-1}),\qquad\underline{L}=\lambda_{\min}(\Sigma^{-1}).
\]
Here $\lambda_{\max}$ and $\lambda_{\min}$ denote the largest and
smallest eigenvalues. Since $C_{{\rm P}}^{\star}=\lambda_{\max}(\Sigma)=1/\underline{L}$,
the gap is of order $1/(\kappa d)$. In this Gaussian case the upper
bound $\sigma^{2}/(2C_{{\rm P}}^{\star})$ also follows directly by
testing a linear function in a direction of largest variance. Thus
the $\kappa$-dependence of the lower bound in \citet[Theorem~1]{ALPW}
is attained, while its upper bound $\bar{L}\sigma^{2}/2$ does not
capture that dependence.
\item Taking $\underline{L}=\inf_{x\in\R^{d}}\lambda_{\min}(\nabla^{2}V(x))>0$
and $\bar{L}=\sup_{x\in\R^{d}}\lambda_{\max}(\nabla^{2}V(x))$, \citet[Assumption~31 and Theorem~33]{HL25}
obtain matching $1/(\kappa d)$ bounds under the additional condition
\[
\|\nabla^{2}V(x)-\nabla^{2}V(y)\|_{{\rm op}}\le\underline{L}\cdot\varepsilon\qquad x,y\in\R^{d}\,,
\]
where $\varepsilon>0$. At $\sigma^{2}=1/(\bar{L}d)$ their upper
bound is $(1+2\varepsilon)/(2\kappa d)$; in particular, their result
includes Gaussian targets. The present comparison requires no Hessian-variation
condition and also applies without convexity, but its parameter is
$LC_{{\rm P}}^{\star}$. It does not give an upper bound of order
$1/(\kappa d)$ for every strongly convex target, because $C_{{\rm P}}^{\star}$
need not be comparable to $1/\underline{L}$. For convex $V$, Theorem~\ref{met:thm:reverse}
applies taking the lower bound $\underline{L}=0$ and gives $\gap(P_{\sigma})\le\sigma^{2}/(2C_{{\rm P}}^{\star})$
for every $\sigma>0$. When the Hessian is also bounded above by $\bar{L}I_{d}$,
this is no larger than $\bar{L}\sigma^{2}/2$.
\item If $C_{{\rm P}}^{\star}<\infty$, the small-step behaviour is two-sided.
Using \eqref{met:eq:exactgeneral} with $\tau/\sigma\to1$ and $C_{s}\to(1+\pi)^{2}$,
together with \eqref{met:eq:reverse-gap}, gives 
\[
\liminf_{\sigma\downarrow0}\frac{\gap(P_{\sigma})}{\sigma^{2}}\ge\frac{m_{*}^{2}}{2e(1+\pi)^{2}C_{{\rm P}}^{\star}},\qquad\limsup_{\sigma\downarrow0}\frac{\gap(P_{\sigma})}{\sigma^{2}}\le\frac{1}{2C_{{\rm P}}^{\star}}\,.
\]
These estimates do not identify an exact small-step spectral limit
(we expect an equality in the last inequality, extrapolating from
\citep{LM10}). 
\item The equivalence in Corollary~\ref{met:cor:twosided} shows that under
\eqref{met:eq:hessian} and $L\sigma^{2}<4$, an ordinary Poincaré
inequality holds for the chain precisely when it holds for the diffusion.
If only a weak diffusion inequality is available and $C_{{\rm P}}^{\star}=\infty$,
the weak transfer theorem remains applicable, but the chain has no
positive right spectral gap at these scales. All statements here use
the right spectral gap defined in Subsection~\ref{subsec:notation};
no convergence estimate for iterates is needed.
\end{enumerate}
\end{rem}

\section{The quantitative loss in passing through conductance}\label{subsec:conductance-loss-summary}

In this section we explain, and quantify, the advantage of the direct
transfer proposed over current approaches. We are aware of two approaches
and our conclusions are based on currently available results. One
cannot exclude the possibility of future improvements of these techniques. 

\subsection{The Goyal et al. approach}

The approach relies on the diffusion Poincaré inequality, a close-coupling
condition, a three-set inequality and Cheeger's inequality. The conductance
of $P$ is
\[
\Phi^{*}(P)=\inf_{\substack{A\in\mathcal{B}(\R^{d})\\
0<\pi(A)\le1/2
}
}\frac{\int_{A}P(x,A^{\complement})\,\pi(\dd x)}{\pi(A)}\,,
\]
and the Cheeger inequality states that
\begin{equation}
{\rm gap}(P)\ge\frac{1}{2}\Phi^{*}(P)^{2}.\label{eq:loss-cheeger}
\end{equation}
The approach used in \citet{ALPW,GDK}, borrowed from \citet{lovasz1993random},
relies on the following result. 
\begin{thm}
Assume that, $\pi$ is a probability distribution on $\big(\R^{d},\mathcal{B}(\R^{d})\big)$
and $P$ a $\pi$-reversible kernel,
\begin{enumerate}[label=(\roman*)]
\item for some $\delta>0$ and $0<\varepsilon\le1$ the following close
coupling inequality holds, 
\begin{equation}
|x-y|\le\delta\quad\Longrightarrow\quad\|P(x,\cdot)-P(y,\cdot)\|_{\mathrm{TV}}\le1-\varepsilon\,.\label{eq:loss-overlap}
\end{equation}
\item a three set inequality holds i.e. for every measurable partition $A,B,C$
of $\R^{d}$ satisfying $d(A,B)\ge\delta$, we have
\[
\pi(C)\ge U(\delta)\min\{\pi(A),\pi(B)\}\,,
\]
for some $U\colon\R_{+}\rightarrow\R_{+}$.
\end{enumerate}
Then
\begin{enumerate}[label=(\alph*)]
\item the three-set argument of \citep[Proposition 3.2]{LT} gives 
\[
\Phi^{*}(P)\ge\frac{\varepsilon U(\delta)}{2(2+U(\delta))}\,,
\]
\item and Cheeger's inequality implies
\begin{equation}
{\rm gap}(P)\ge\frac{\varepsilon^{2}U(\delta)^{2}}{8(2+U(\delta))^{2}}\,.\label{eq:loss-general-bound}
\end{equation}
\end{enumerate}
\end{thm}

\begin{proof}
Take, with their notation, $F(u)=u$ in \citep[Proposition 3.2]{LT},
leading to 
\[
\Phi^{*}(P)\geq\frac{\varepsilon}{2}\sup_{\theta\in[0,1]}\min\{1-\theta,U(\delta)\cdot\theta/2\}\,.
\]
The supremum is attained at $\theta=2/\big(2+U(\delta)\big)$ and
the supremum is equal to $U(\delta)/\big(2+U(\delta)\big)$.
\end{proof}
When interested in scaling properties of the Gaussian random-walk
Metropolis algorithm of the type discussed in Subsection~\ref{met:sec:products},
the close-coupling conditions are used with $\delta=\frac{\sigma}{2}e^{-Ld\sigma^{2}/2}$
and $\varepsilon=\frac{\delta}{2\sigma}$ with $\sigma=\ell/\sqrt{Ld}$,
that is
\[
\delta=\frac{\ell e^{-\ell^{2}/2}}{2\sqrt{Ld}}\,.
\]
The form of $U(\delta)$ is therefore crucial to obtain correct dependence
on the parameters of the algorithm. The following comparison allows
us to establish that the result of \citet[Proposition~4.1]{GDK},
while fairly general, is weaker than direct transfer on a common class
of potentials considered for the Metropolis-Hastings application.
\begin{rem}
Two relevant scenarios.
\begin{enumerate}
\item Suppose that the available geometric information gives 
\begin{equation}
U_{\mathrm{lin}}(\delta)=c_{\mathrm{I}}\frac{\delta}{\sqrt{C_{{\rm P}}}},\label{eq:loss-linear-separation}
\end{equation}
where $c_{\mathrm{I}}>0$ is independent of $\delta$, then substitution
into \eqref{eq:loss-general-bound} yields
\begin{equation}
{\rm gap}(P)\geq\frac{\varepsilon^{2}c_{\mathrm{I}}^{2}\,\delta^{2}/C_{{\rm P}}}{8(2+c_{\mathrm{I}}\,\delta/\sqrt{C_{{\rm P}}})^{2}}\approx\frac{\varepsilon^{2}c_{\mathrm{I}}^{2}}{32}\frac{\delta^{2}}{C_{{\rm P}}}\qquad\left(\frac{\delta}{\sqrt{C_{{\rm P}}}}\downarrow0\right)\,.\label{eq:loss-linear-gap}
\end{equation}
Thus the conductance route recovers the diffusive spectral-gap scale
$\delta^{2}/C_{{\rm P}}$.
\item The general construction of \citet[Proposition~4.1]{GDK}, specialised
to $q=2$, leads to the quadratic estimate
\[
U_{\mathrm{GDK}}(\delta)=\frac{\delta^{2}}{8\bigl(C_{{\rm P}}+4\delta^{2}\bigr)}=\frac{1}{8\bigl(1+4\delta^{2}/C_{{\rm P}}\bigr)}\frac{\delta^{2}}{C_{{\rm P}}}\sim\frac{1}{8}\frac{\delta^{2}}{C_{{\rm P}}}\qquad\left(\frac{\delta}{\sqrt{C_{{\rm P}}}}\downarrow0\right)\,.
\]

Therefore substitution into \eqref{eq:loss-general-bound} yields
\begin{equation}
{\rm gap}(P)\geq\frac{\varepsilon^{2}}{8(16+65\delta^{2}/C_{{\rm P}})^{2}}\left(\frac{\delta^{2}}{C_{{\rm P}}}\right)^{2}\sim\frac{\varepsilon^{2}}{2^{11}}\left(\frac{\delta^{2}}{C_{{\rm P}}}\right)^{2}\qquad\left(\frac{\delta}{\sqrt{C_{{\rm P}}}}\downarrow0\right).\label{eq:loss-quadratic-gap}
\end{equation}

\end{enumerate}
\end{rem}

For a fixed target, $c_{I}$ may in general depend on the target,
and hence $C_{{\rm P}}$. A comparison uniform over a family therefore
requires care; the next subsection provides a double-well low temperature
example where $c_{{\rm I}}$ indeed does not depend on $C_{{\rm P}}$.
Scenario \eqref{eq:loss-linear-separation} corresponds to that covered
by \citet{ALPW} where they exploit known linear lower bounds on isoperimetric
profiles for certain classes of probability distributions. The resulting
quantitative bounds for Metropolis match qualitatively with those
obtained via our direct approach. We see however that the approach
proposed by \citet[Proposition~4.1]{GDK}, further developed and used
in \citet{LT}, incurs a significant loss as the bound obtained depends
quadratically on $\delta^{2}/C_{{\rm P}}$, even in a strongly log-concave
scenario where linear isoperimetric profile bounds are available.

\subsection{The De Ponti and Mondino route}\label{subsec:The-De-Ponti}

A lower curvature bound provides an alternative route from a diffusion
Poincaré inequality to a spectral gap for $P$. As we shall see, with
the addition of a lower bound on curvature, the results of \citet{DPM}
lead to the existence of a three set coefficient $U_{{\rm DPM}}(\delta)=\delta H_{\pi}\gtrsim\delta/\sqrt{C_{{\rm P}}(1+(-\underline{L})_{+}C_{{\rm P}})}$.
In this subsection we therefore assume that
\begin{equation}
\pi(\dd x)=Z^{-1}e^{-V(x)}\,\dd x,\qquad V\in C^{2}(\mathbb{R}^{d}),\qquad\nabla^{2}V(x)\succeq\underline{L}I_{d},\qquad\underline{L}\in\R\,,\label{eq:definition-pi-appendix-C}
\end{equation}
 One can check that under our assumptions the functional space considered
in \citep{DPM} coincides with our $H^{1}(\pi)$. Similarly, quantities
such as $C_{{\rm P}}^{\star}$ also coincide. 

\subsubsection{Three set inequality from a curvature lower bound}\label{subsec:Three-set-inequality}

Let 
\[
1/C_{{\rm P}}^{\star}:=\inf_{\substack{f\in H^{1}(\pi)\\
\Var_{\pi}(f)>0
}
}\frac{\int|\nabla f|^{2}\,\dd\pi}{\Var_{\pi}(f)}\geq1/C_{{\rm P}}\,,
\]
with $C_{{\rm P}}<\infty$ and the Cheeger constant of $\pi$
\[
H_{\pi}:=\inf_{\substack{A\in\mathcal{B}(\R^{d})\\
0<\pi(A)<1
}
}\frac{{\rm Per}_{\pi}(A)}{\min\{\pi(A),\pi\big(A^{\complement}\big)\}}=\inf_{\substack{A\in\mathcal{B}(\R^{d})\\
0<\pi(A)<1
}
}\frac{\pi^{+}(A)}{\min\{\pi(A),\pi\big(A^{\complement}\big)\}}\,,
\]
where $\pi^{+}(A)$ is the Minkowski content (used in the definition
in \citet{ALPW}) and ${\rm Per}_{\pi}(A)$ is the weighted perimeter
used by \citet{DPM}, defined for example as
\begin{equation}
{\rm Per}_{\pi}(A):=\inf\left\{ \liminf_{n\to\infty}\int|\nabla f_{n}|\,d\pi:\ f_{n}\in C_{c}^{\infty}(\mathbb{R}^{d}),\ f_{n}\longrightarrow\mathbf{1}_{A}\text{ in }L^{1}(\pi)\right\} \,,\label{eq:def-perimeter}
\end{equation}
 which for a set with smooth boundary is equal to the quantity $Z^{-1}\int_{\partial A}e^{-V}\,\dd\mathcal{H}^{d-1}$.
In general ${\rm Per}_{\pi}(A)\leq\pi^{+}(A)$, the Minkowski content
used to define isoperimetric profiles, and equality holds on bounded
smooth domains. An approximation result therefore justifies the equivalence
of the two definitions of $H_{\pi}$ \citet{DPM}. Knowledge of $H_{\pi}$,
or a lower bound, can lead to three sets inequalities \citet{BobkovHoudre1997}.
The Buser inequality of \citet[Corollary~1.2]{DPM}, specialised to
the present setting, gives 
\[
1/C_{{\rm P}}^{\star}\leq\max\left\{ \frac{21}{10}\sqrt{-\underline{L}}\,H_{\pi},\,\frac{22}{5}H_{\pi}^{2}\right\} ,\qquad\underline{L}<0,
\]
and consequently
\[
H_{\pi}\geq\min\left\{ \frac{10}{21\sqrt{-\underline{L}}\,C_{{\rm P}}},\,\sqrt{\frac{5}{22C_{{\rm P}}}}\right\} \geq\frac{10}{21\sqrt{C_{{\rm P}}(1+(-\underline{L})_{+}C_{{\rm P}})}}\,.
\]
For $\underline{L}\geq0$ one can show that $H_{\pi}\geq1/\sqrt{\pi C_{{\rm P}}}.$

Using \citet{BobkovHoudre1997} (see also \citet{ALPW}) for $A,B,C$
a Borel partition of $\mathbb{R}^{d}$ with $d(A,B)\geq\delta>0$
the coarea formula applied to the Lipschitz function $f(x)=\min\left\{ 1,d(x,A)/d(B,A)\right\} $
gives 
\[
\pi(C)\geq\delta H_{\pi}\min\{\pi(A),\pi(B)\}\geq\frac{10\delta}{21\sqrt{C_{{\rm P}}(1+(-\underline{L})_{+}C_{{\rm P}})}}\min\{\pi(A),\pi(B)\}\,.
\]
For a family of distributions for which $(-\underline{L})_{+}C_{{\rm P}}\leq\bar{C}$
uniformly, then $c_{{\rm I}}$ in \eqref{eq:loss-linear-separation}
can be taken independent of $C_{{\rm P}}$. Assuming a close-coupling
condition the preceding three-set inequality with the conductance
argument and Cheeger's inequality \citet{ALPW,GDK} yields, for a
universal constant $c>0$, 
\[
{\rm gap}(P)\geq c\,\varepsilon^{2}\min\left\{ 1,\,\frac{\delta^{2}}{C_{{\rm P}}(1+(-\underline{L})_{+}C_{{\rm P}})}\right\} .
\]
Thus, when $(-\underline{L})_{+}C_{{\rm P}}$ is uniformly bounded,
this route recovers the diffusive dependence $\delta^{2}/C_{{\rm P}}$.
For comparison, direct smoothing transfer gives this dependence when
its form comparison constant is uniformly bounded and its Fisher-information
bound is of order $\delta^{-2}$. 

When $(-\underline{L})_{+}C_{{\rm P}}$ is large, the Buser-based
conversion above can incur an additional factor $1+(-\underline{L})_{+}C_{{\rm P}}$.
The impact of this additional dependence can be concretely illustrated
with a low-temperature double well fixed potential $V\colon\R^{d}\rightarrow\R$
with $d$ fixed. Let $\pi_{\iota}\propto e^{-V/\iota}$ with $\underline{L}I_{d}\preceq\nabla^{2}V\preceq\bar{L}I_{d}$
for $\underline{L}<0<\bar{L}$. Then $\iota^{-1}\underline{L}I_{d}\preceq\nabla^{2}V/\iota\preceq\iota^{-1}\bar{L}I_{d}$
and with a scaled variance proposal $\sigma_{\iota}^{2}=\sigma^{2}\iota$,
we have $\sigma_{\iota}^{2}\sup_{x\in\R^{d}}\|\nabla^{2}V(x)/\iota\|_{{\rm op}}\leq L\sigma^{2}$
with $L=\bar{L}\vee(-\underline{L})$. Assuming we can establish $C_{{\rm P}}(\iota)=\exp\big(H/\iota+o(1/\iota)\big)$
for some $H>0$ then with $G_{{\rm DPM}}(\iota):=\sigma^{2}\iota/(C_{{\rm P}}(\iota)(1+(-\underline{L})_{+}C_{{\rm P}}(\iota)/\iota))$
the resulting Buser--conductance--Cheeger lower bound is $\iota\log G_{{\rm DPM}}(\iota)\rightarrow-2H$
as $\iota\downarrow0$ whereas the direct transfer expression $G_{{\rm transfer}}(\iota)=\sigma^{2}\iota/C_{{\rm P}}(\iota)$
gives $\iota\log G_{{\rm transfer}}(\iota)\rightarrow-H$ as $\iota\downarrow0$.

\subsubsection{A direct transfer using the De Ponti-Mondino Langevin diffusion semigroup
regularisation.}\label{subsec:A-direct-transfer}

Now suppose that $\pi$ satisfies \eqref{eq:definition-pi-appendix-C}.
For $t\geq0$, let $P_{t}$ be the $\pi$-reversible diffusion semigroup
with generator 
\[
\mathcal{L}=\Delta-\nabla V\cdot\nabla\,\,.
\]
The curvature condition implies the reverse Poincaré inequality 
\[
|\nabla P_{t}f(x)|^{2}\leq\kappa_{\underline{L}}(t)\left\{ P_{t}(f^{2})(x)-(P_{t}f(x))^{2}\right\} =\kappa_{\underline{L}}(t)\Var_{P_{t}(x,\cdot)}(f)\,,
\]
for $t>0$, $f\in L^{2}(\pi)$, and almost every $x\in\R^{d}$, where
\[
\kappa_{\underline{L}}(t)=\begin{cases}
{\displaystyle \frac{\underline{L}}{e^{2\underline{L}t}-1},} & \underline{L}\neq0,\\[6pt]
{\displaystyle \frac{1}{2t},} & \underline{L}=0.
\end{cases}
\]
See \citet{BGL}. In \citet{DPM} a refined version of this inequality
is used to transfer the diffusion spectral gap bound to the perimeter
inequality discussed in the previous subsection. Instead this reverse
Poincaré inequality could be used in our arguments with
\[
S=P_{t}\,,\qquad J=\kappa_{\underline{L}}(t)\,.
\]
This presents certain advantages since here $S=P_{t}$ preserves $\pi$,
and the variance decomposition identity yields 
\[
\Var_{\pi}(f)=\int\Var_{P_{t}(x,\cdot)}(f)\,\pi(dx)+\Var_{\pi}(P_{t}f)\,.
\]
Therefore, applying the diffusion Poincaré inequality to $P_{t}f$,
followed by the reverse Poincaré estimate, gives 
\[
\Var_{\pi}(f)\leq\bigl(1+C_{{\rm P}}\kappa_{\underline{L}}(t)\bigr)\int\Var_{P_{t}(x,\cdot)}(f)\,\pi(\dd x)\,.
\]
Finally, invariance, self-adjointness and the semigroup property imply
\[
\begin{aligned}\int\Var_{P_{t}(x,\cdot)}(f)\,\pi(\dd x) & =\|f\|_{L^{2}(\pi)}^{2}-\|P_{t}f\|_{L^{2}(\pi)}^{2}\\
 & =\langle f,({\rm Id}-P_{2t})f\rangle_{L^{2}(\pi)}=\mathcal{E}_{P_{2t}}(f).
\end{aligned}
\]
Consequently, 
\[
\Var_{\pi}(f)\leq\bigl(1+C_{{\rm P}}\kappa_{\underline{L}}(t)\bigr)\mathcal{E}_{P_{2t}}(f)\,,\qquad f\in L^{2}(\pi)\,.
\]
Using $P_{t}$ as a smoother therefore requires a comparison of $\cE_{P_{2t}}(f)$
by $\cE_{P}(f)$. However $P_{2t}$ is not tractable in general and
approximations are needed: our approach can be understood as providing
a framework to achieve this.
\begin{rem}
For the particular choice $P=P_{2t}=S^{*}S$ we observe a factor $2$
gain over the result of Theorem~\ref{thm:transfer}. This follows
from the exact variance decomposition and $\cE_{P_{t}}(f)\leq\cE_{P_{2t}}(f)$,
meaning that we can take $D=1$. This corresponds to the Gibbs sampler
scenario, briefly discussed in Section~\ref{sec:AI-methods-declaration}. 
\end{rem}

\begin{rem}
A related use of diffusion regularisation appears in \citet[Appendix~A.1.1--A.1.4]{pmlr-v178-chen22c}
where they study contraction of the proximal sampler for a range of
divergences. The proximal sampler can be understood as a Gibbs sampler
after introduction of a Gaussian auxiliary variable. The analysis
in \citet{pmlr-v178-chen22c} introduces a simultaneous Gaussian heat
flow of the current law and its twin started from equilibrium, followed
by a conditional return step, whose continuous time flow is analysed
through a Doob transform. Our argument applies here, and recovers
the same spectral gap bound. Let, for $\eta>0$,
\[
Q_{\eta}(x,\cdot):=\mathcal{N}(\cdot;x,\eta I_{d}),\qquad\pi_{\eta}=\pi Q_{\eta}\,,
\]
and let $Sf(y):=\mathbb{E}[f(X)\mid Y=y]$ under the joint law $\pi(\dd x)Q_{\eta}(x,\dd y)$.
Then $S^{*}=Q_{\eta}$, and the Gibbs kernels on the original and
auxiliary spaces are respectively $P=S^{*}S$ and $P_{{\rm aux}}=SS^{*}$.
Here the useful smoother is the simpler $Q_{\eta}=S^{*}$. For bounded
Borel $g:\R^{d}\to\R$, Gaussian Fisher-information control gives
\[
|\nabla Q_{\eta}g(x)|^{2}\le\eta^{-1}\Var_{Q_{\eta}(x,\cdot)}(g)\,.
\]
Consequently, if $\pi$ has diffusion Poincaré constant $C_{{\rm P}}$,
total variance decomposition yields 
\[
\begin{aligned}\Var_{\pi_{\eta}}(g) & =\int\Var_{Q_{\eta}(x,\cdot)}(g)\,\pi(\dd x)+\Var_{\pi}(Q_{\eta}g)\\
 & \le\left(1+\frac{C_{{\rm P}}}{\eta}\right)\int\Var_{Q_{\eta}(x,\cdot)}(g)\,\pi(\dd x)\\
 & =\left(1+\frac{C_{{\rm P}}}{\eta}\right)\mathcal{E}_{P_{{\rm aux}}}(g)\,.
\end{aligned}
\]
Lemma~\ref{lem:smooth-approximation} and boundedness of $\Var_{\pi_{\eta}}(g)$
and $\mathcal{E}_{P_{{\rm aux}}}(g)$ extend the results to $L^{2}(\pi_{\eta})$.
Application of our theory yields
\[
\gap(P_{{\rm aux}})\ge\frac{\eta}{C_{{\rm P}}+\eta}\,,
\]
and it is classical that $\gap(P)=\gap(P_{{\rm aux}})$. This coincides
with the result of \citep[Theorem 4]{pmlr-v178-chen22c}.
\end{rem}

\bibliographystyle{plainnat}
\bibliography{write_up_transfer_references}
 
\end{document}